%% file: main.tex
\documentclass[11pt]{article}
\usepackage{graphicx, amssymb,amsmath,amsthm,xcolor,enumitem,mathtools}
\usepackage[top=1in, bottom=1in, left=1in, right=1in]{geometry}
\usepackage{latexsym}
\usepackage{amsmath}
\usepackage{amssymb}
\usepackage{amsthm}
\usepackage{epsfig}
\usepackage{float}
\usepackage{tikz,amsfonts}
\usepackage{xcolor}
\usepackage{graphicx}
\usepackage{authblk}
\usepackage{bm}
\usepackage{accents}
\usepackage{enumitem}
\usepackage{mathtools}
\usepackage{graphicx, natbib}
\usepackage{tikz, mathrsfs}
\usepackage[toc,page]{appendix}
\usepackage{graphicx, booktabs}
\usepackage{bbm}
\usepackage{lineno}
\usepackage{caption}
\usepackage{subcaption}
\usepackage{makecell}
\newcommand{\cF}{\mathcal{F}}

\newcommand{\E}{\mathbb{E}}
\renewcommand{\P}{\mathbb{P}}

\newcommand{\R}{\mathbb{R}}
\newcommand{\Cov}{\mathrm{Cov}}
\newcommand{\Var}{\mathrm{Var}}

\newtheorem{theorem}{Theorem}[section]
\newtheorem{lemma}[theorem]{Lemma}
\newtheorem{proposition}[theorem]{Proposition}
\newtheorem{corollary}[theorem]{Corollary}
\theoremstyle{remark}
\newtheorem{remark}[theorem]{Remark}
\theoremstyle{plain}

\newcommand{\comment}[1]{}
\numberwithin{equation}{section}
\newcommand{\nts}{\hspace{-.03cm}}
\newcommand{\sumin}{\sum_{i=1}^n}

\newcommand{\tr}{\hspace{.08em}\mathrm{tr}\hspace{.15em}}
\usepackage{hyperref}
\hypersetup{
    colorlinks=true,
    linkcolor=blue,
    citecolor=blue
}

\newcommand{\shortoverline}[1]{\mkern2mu\overline{\mkern-2mu#1\mkern-2mu}\mkern2mu}
\title{A High-Dimensional Theory of PCA in\\  Spatial Population Genetics}
\author{Michael J.\ Feldman\footnote{Stern School of Business, New York University}, \,\,\,\,Saharon Rosset\footnote{Department of Statistics and Operations Research, Tel Aviv University}}
\date{}

\begin{document}

\maketitle

\begin{abstract}
Principal component analysis (PCA) is a central tool in genetics, used both to study population history and to adjust for population structure in genome-wide association studies. 
In a striking example, Novembre et al.\ (2008) obtained an approximate map of Europe by  plotting the first two PC scores,  although the data contained no explicit geographical information.  

The validity and interpretation of PCA in such applications depend on the statistical properties of the eigenvalues and eigenvectors of the sample covariance matrix. 
While the observed spectra in studies such as Novembre et al.\ (2008) resemble those of spiked covariance models, it remains unclear how this  structure emerges from migration and genetic drift. We investigate this question through a spatial Wright--Fisher model with migration and mutation, a classical model in both population genetics and probability. The high-dimensional behavior of the sample covariance matrix depends on the mutation rate:
\begin{enumerate}
    \item For a fixed mutation rate, the spectrum exhibits 
    characteristic behavior of the spiked covariance model. Under
    suitable mixing conditions, the empirical spectral distribution
    converges to the Marchenko--Pastur law. Above a critical
    threshold, outlier eigenvalues separate from the bulk, and the
    corresponding eigenvectors carry information about migration.
    For nearest-neighbor migration on a two-dimensional lattice, the leading principal components retain geographic information.
    \item As the mutation rate vanishes, the spectral bulk collapses to zero.
    After rescaling, two  distinct limiting non-Marchenko--Pastur laws arise, depending on the expected number of mutations per locus and generation.
\end{enumerate}
Shared ancestry and migration induce a complex dependence structure that is not captured by the standard spiked covariance model in random matrix theory. 
To our knowledge, this is the first high-dimensional analysis of the sample covariance matrix arising from a population-genetics model of genetic
drift, migration, and mutation.
\end{abstract}


\section{Introduction}\label{intro}

Principal component analysis (PCA) is a central tool in genetics, used to study population history---the origins, migrations, and mixing of populations over time---and to adjust for population structure in genome-wide association studies (GWAS).  Both applications  use a genotype matrix of allele counts (typically
$0$, $1$, or $2$), with individuals as rows and genetic loci as columns. Modern genetic studies may include hundreds of thousands or even millions of loci. The PCs are the right singular vectors of the centered genotype matrix, and projecting each row onto the PCs gives the corresponding individual’s PC scores.

In early applications of PCA to
genetics, \cite{menozzi1978synthetic} and \cite{cavalli1993demic} mapped
PC scores across Europe and the Near East. They interpreted southeast-to-northwest gradients in the first PC scores as reflecting a Neolithic population expansion that brought agriculture from the Fertile Crescent to Europe. In contrast, \cite{novembre2008interpreting} argued that such PC gradients generally
arise when genetic similarity decays with geographic distance and
need not reflect specific migration events.

\begin{figure}[t]
    \centering
    \includegraphics[width=0.45\linewidth]{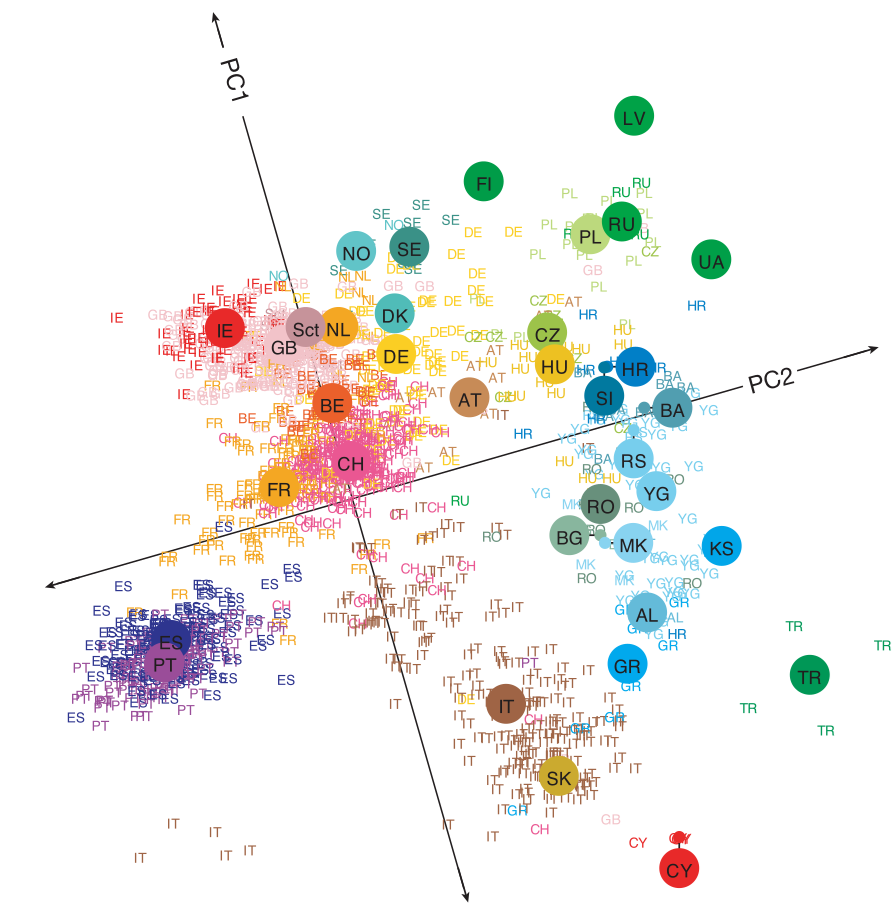}\hfill
    \includegraphics[width=0.5\linewidth]{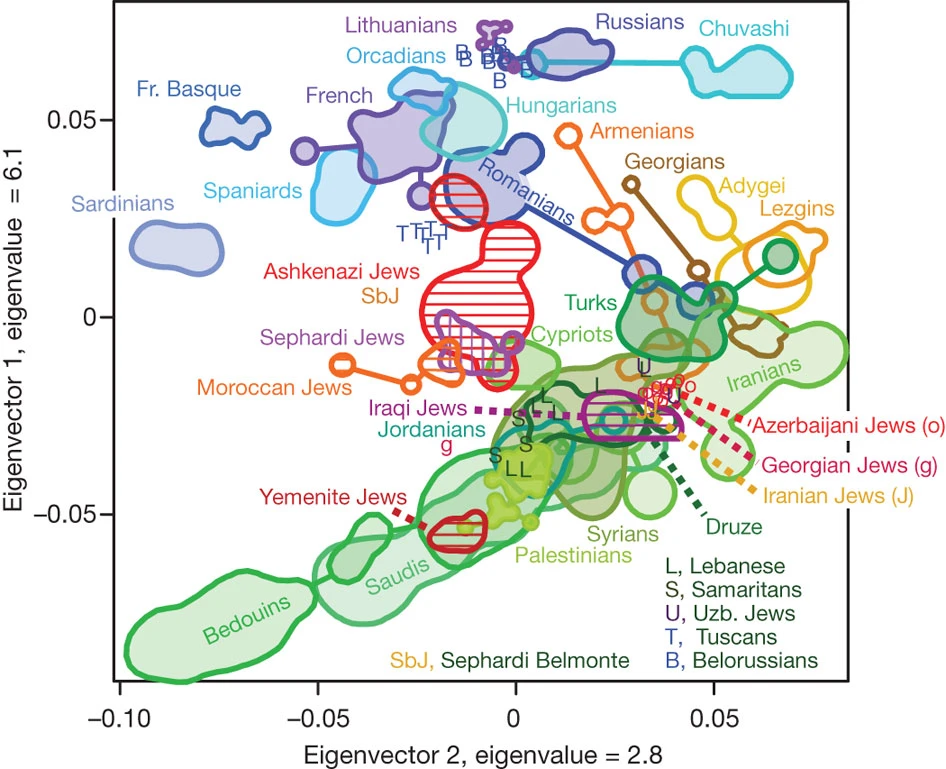}
    \caption{Population structure revealed by the first two PC scores in
two human genotype datasets.
    \textbf{Left.} The PC scores produce an approximate map of Europe, with
individuals from neighboring countries such as France, Germany, and
Switzerland lying near one another in PC space (Figure 1a of \cite{novembre2008genes}).
    \textbf{Right.} In a PCA of western Eurasian populations, the authors
    identify three subclusters among the Jewish samples. Ashkenazi,
    Sephardi, and Moroccan Jews form one group, Jewish communities from
    the Caucasus and the Middle East form a second, and Yemenite Jews
    form a third (Figure 2 of \cite{behar2010genome}).}
    \label{fig:genetic-pca}
\end{figure}

In ``Genes Mirror Geography within Europe,'' \cite{novembre2008genes}
found that plotting individual's first PC score against the second
produced an approximate map of Europe, although the data contained no explicit geographic information (Figure \ref{fig:genetic-pca}, left). \cite{behar2010genome} used leading PCs to investigate the ancestry
of Jewish diaspora communities. In their Figure 1b, Jewish samples clustered with samples from the Levant, a pattern
the authors interpreted as ``consistent with an ancestral Levantine
contribution to much of contemporary Jewry.'' When they restricted
the PCA to western Eurasian populations, three subclusters emerged among
the Jewish communities (Figure \ref{fig:genetic-pca}, right). The
authors suggested that this pattern may reflect ``a splintering of
Jewish populations in the early Diaspora period.'' These examples illustrate how the relative positions of individuals
in PC space are used to draw inferences about geographic origins
and population history.

GWAS search the genome for associations between genetic variants and a
trait of interest, such as disease risk. If participants with and without
a disease differ in ancestry, a variant that is more common in one
ancestral population may appear associated with the disease, despite having no effect on disease risk. In an influential paper,
\cite{price2006principal} used the leading PC scores as covariates to
adjust for ancestry, reducing false positives while maintaning power.  This raises the question of how many PCs to include as covariates. A standard approach is to identify leading eigenvalues that stand apart
from the main body of the spectrum, or ``bulk.'' To assess whether a
leading eigenvalue is an ``outlier,'' it is useful to characterize the
upper edge of the bulk and the fluctuations of the largest eigenvalue
under a null model with no population structure
(see \cite{Patterson2006}).


Both applications therefore depend on how reliably PCA captures
population structure. This motivates studying the bulk eigenvalue
distribution, the emergence and separation of outlier eigenvalues,
and the spatial patterns exhibited by the leading PCs.

\begin{figure}[t]
    \centering
    \includegraphics[width=0.49\linewidth]{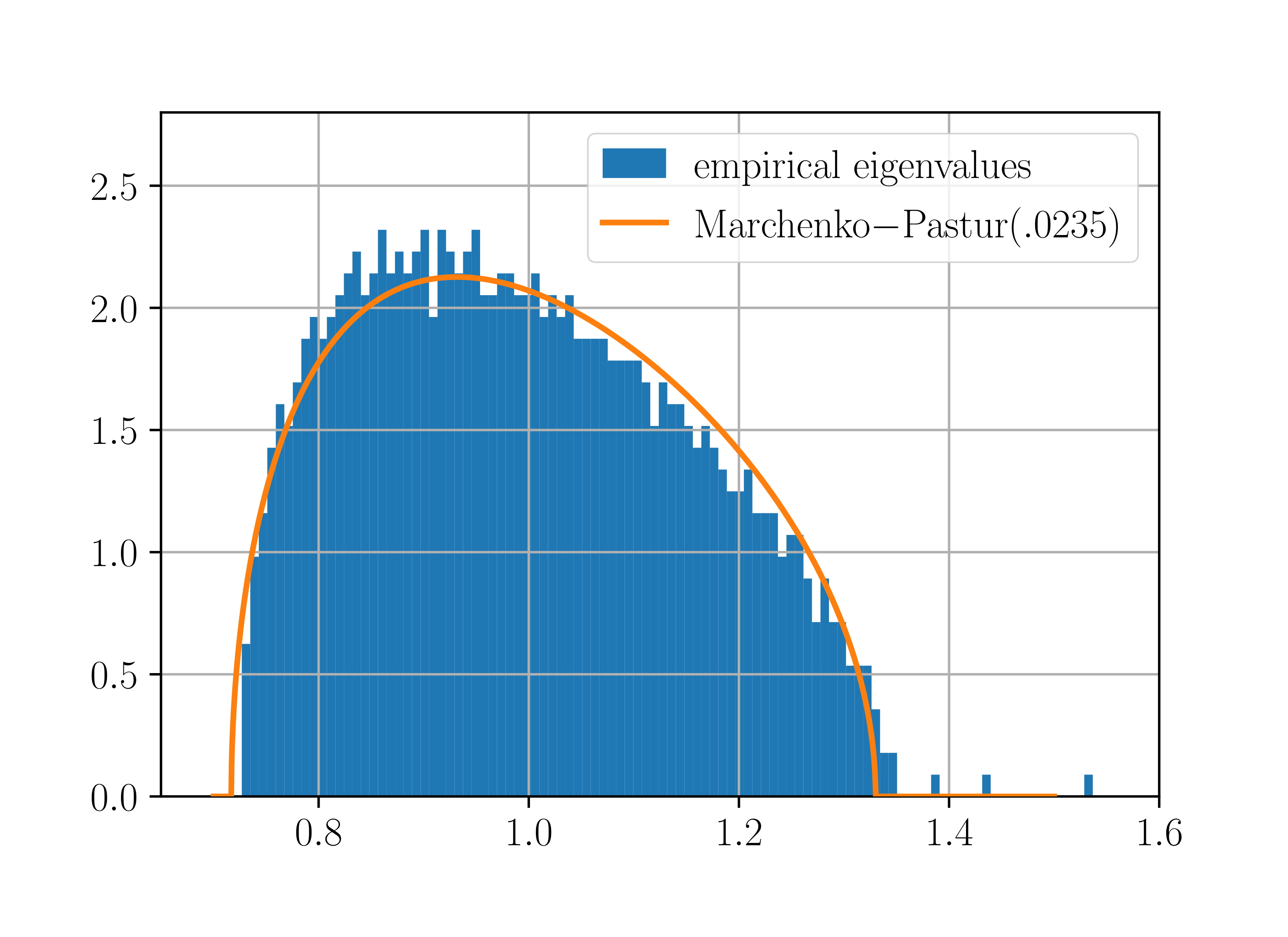}
    \includegraphics[width=0.49\linewidth]{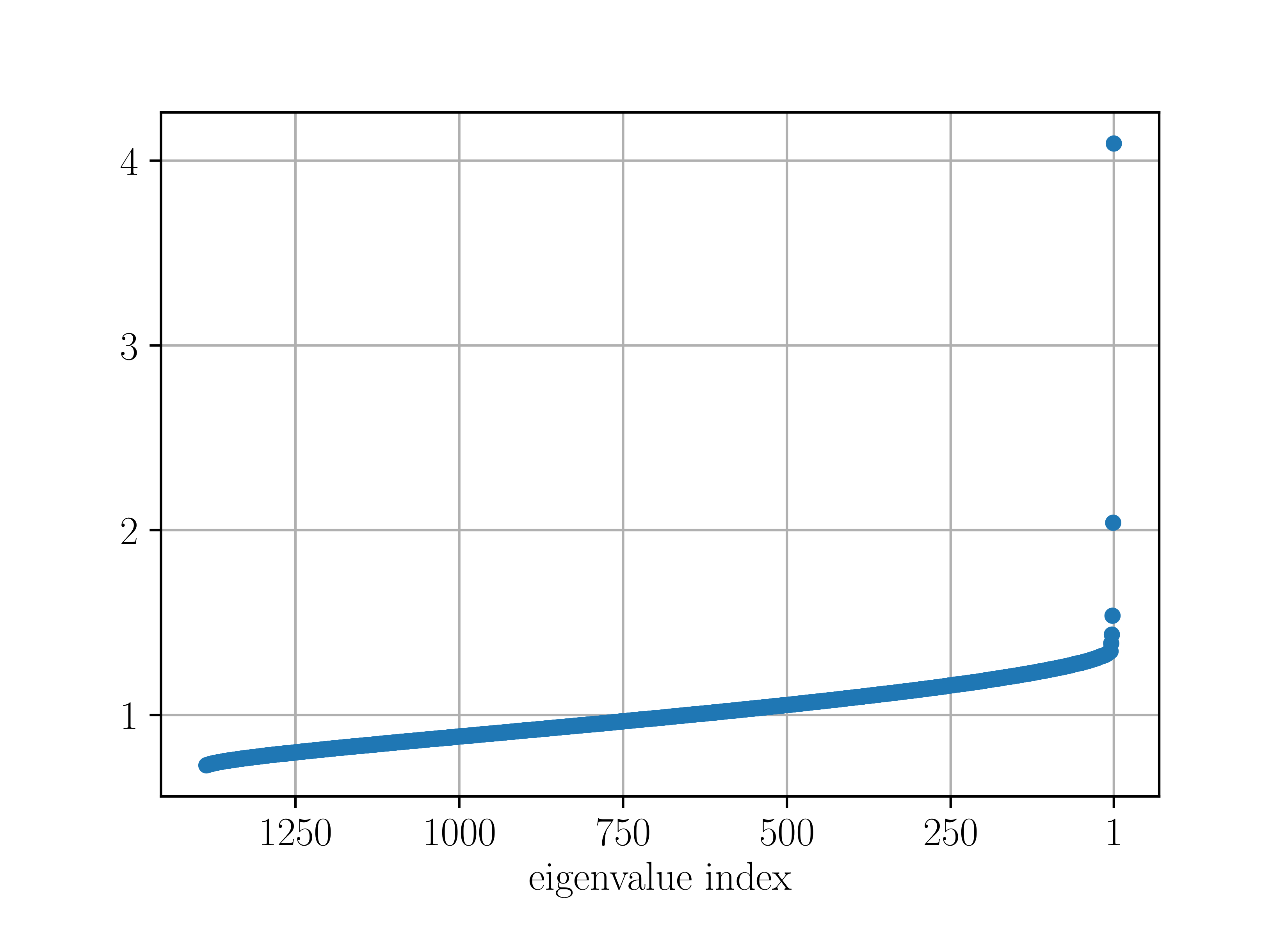}
    \caption{Empirical spectrum of the European genotype data in
    \cite{novembre2008genes}. The genotype matrix has 1,387 rows
    (individuals) and 197,146 columns (loci).
    \textbf{Left.} Histogram of the sample covariance eigenvalues with a Marchenko--Pastur
density overlaid. The Marchenko--Pastur parameter was chosen to optimize the fit to the empirical bulk and differs from the aspect ratio of the data matrix.    \textbf{Right.} Eigenvalues plotted in increasing order.
    The two largest eigenvalues separate from the bulk, and the
    corresponding PC scores produce the approximate map of Europe
    in Figure \ref{fig:genetic-pca} (left).}
    \label{fig:novembre-spectrum}
\end{figure}

Connections between genetic PCA and random matrix theory (RMT) date
back two decades. \cite{Patterson2006} proposed a Tracy--Widom test
for outlier eigenvalues, providing a selection rule for the number of PCs
to include as covariates in GWAS. The empirical spectra of several
genotype datasets resemble those of spiked covariance models, with
a Marchenko--Pastur-type bulk and outlier eigenvalues associated
with population structure
\citep{zhong2022empirical,ke2023estimation}.
In  \cite{novembre2008genes} dataset, the bulk closely follows the Marchenko--Pastur law (Figure \ref{fig:novembre-spectrum}), with
two outliers that correspond to the PC scores plotted in
Figure \ref{fig:genetic-pca} (left).

In populations subject to migration, mutation, and genetic drift,
shared ancestry induces a complex dependence structure that is not
captured by the standard spiked covariance model 
in RMT. This work addresses two key questions: under
what conditions do these processes give rise to a Marchenko--Pastur
bulk with outlying eigenvalues? If outliers emerge, what features of
migration do the corresponding PCs reveal? 

We study these questions under a spatial Wright--Fisher model
with migration and mutation. This is a standard setting in
population genetics \citep{fu2003exact,song2006differentiation}
and is closely related to the classical stepping-stone model
\citep{kimura1964stepping,maruyama1970stepping}.
Such models have also been extensively studied in applied
probability. Topics include long-term behavior and coalescence
times (the time back to the most recent common ancestor of
two or more individuals).


Several RMT analyses of genetic PCA take spiked matrix models as their starting point \citep{zhong2022empirical,ke2023estimation}.
We start from a population genetics model in which genetic
drift, migration, and mutation determine how  allele frequencies evolve over time. To our knowledge, this is the first theoretical
study of the high-dimensional spectrum of the sample covariance matrix arising from  such a process.


We introduce the model in Section~\ref{sec:model} and give an overview
of our results in Section~\ref{sec:overview}. Section~\ref{sec:related work}
reviews the relevant literature in population genetics, random matrix theory, and  applied probability.

\comment{

\noindent {\bf 1.} genetics motivation and papers (current intro.tex)
\vspace{.4cm}

\noindent {\bf transition from 1 to 2:} some genetics paper like novembre seem to exhibit rmt phenomenon. bulk + outliers, eigenvectors corresponding to outliers contain geographic information. Generally, RMT provides powerful framework for studying HD data.

\vspace{.4cm}

\noindent {\bf 2.} Papers that assume a spiked model in a genetic context, starting with Patterson et al. Mention a few other papers. Point out problem (in non disparaging way) with Patterson: they just assume MP and TW apply. 

\vspace{.4cm}

\noindent {\bf transition from 2 to 3:} these papers assume a spiked model but these models are not appreciated much (?) in genetics. Geneticists actually care about models like Wright Fisher, Moran, stepping stone. 

\vspace{.4cm}

\noindent {\bf 3 .} These models are extremely extensively studied in probability literature. tons of papers in top journals over 30 years. They consider models geneticists care about. But no one has studied the empirical eigenvalues and eigenvectors that result from sampling these distributions.
}

\subsection{Model} \label{sec:model}

Consider $n$ demes, each containing $N$ individuals in every generation with allelic state
$0$ or $1$. Initially, all individuals are in state $0$.
Migration is governed by a row-stochastic matrix
$P=(P_{ij})_{i,j\in[n]}$. We view the demes as vertices of a graph, with $P$ typically reflecting
geographic proximity in spatial settings. For example, under nearest-neighbor migration on a grid of demes, $P_{ij} = 0$ unless $i=j$ or demes  $i$ and $j$ are adjacent.

Each individual has one parent in the
preceding generation. An individual in deme $i$ descends from deme $j$
with probability $P_{ij}$. Its parent is selected uniformly from its parental deme. Children
inherit their parent's state with probability $1-\mu/N$ and the opposite
state with probability $\mu/N$. Parental choices
and mutation events are independent of one another and across individuals.
Figure \ref{fig:wf-sampling} illustrates this process.
\input{wf_sampling}

We sample $m\leq N$ individuals uniformly without
replacement from each deme and record their states in a vector
$X(k)\in\{0,1\}^{mn}$. Let $\pi(k)=(\pi_i(k))_{i \in [n]}$ and
$\widehat\pi(k)=(\widehat\pi_i(k))_{i\in[n]}$ denote the vectors of
state-$1$ frequencies across demes, computed from all $N$ individuals
in each deme and from the $m$ sampled individuals, respectively.

The genotype matrix
$\mathbb X\in\mathbb R^{mn\times p}$ has columns
\[
    X^{(1)}(k)-\E[X(k)], \ldots, X^{(p)}(k)-\E[X(k)],
\]
where $X^{(1)}(k),\ldots,X^{(p)}(k)$ are independent copies of $X(k)$
corresponding to $p$ independent genetic loci. We study the eigenvalues
and eigenvectors of the sample covariance matrix
\[
    \mathbb S\coloneqq \frac1p\mathbb X\mathbb X^\top.
\]

\subsection{Overview of results} \label{sec:overview}

Theorems \ref{thrm1:informal} and \ref{thrm2:informal}  state special cases of Theorems~\ref{thrm:MP-bulk}--\ref{thrm:migration-concentration}, relating the eigenvectors of $\mathbb{S}$ to those of the allele-frequency covariance matrix $\Cov(\widehat{\pi}(k))$.  The spatial structure of these population eigenvectors, and hence the geographic interpretation of the PC
score plot, depends on the migration pattern.

\begin{theorem}[informal]\label{thrm1:informal} Assume the mutation rate $\mu>0$ is fixed,
\begin{align}
        N,m,n,p\longrightarrow\infty,
    \qquad \frac{mn}{p}\longrightarrow\gamma\in(0,\infty),
    \qquad \frac{k}{N}\longrightarrow t\in(0,\infty] , \label{eq:i09f8sum}
\end{align}
and $P$ is doubly stochastic with
\begin{align}
     N(1-\sigma_2(P)) \gg \log(n) \log(np)  . \label{eq:informal mig}
\end{align}Then, the limiting spectral
distribution (LSD) of $\mathbb S$ is the Marchenko--Pastur law with aspect ratio $\gamma$, scaled by $ \alpha \coloneqq (1-e^{-4\mu t})/4$.
\end{theorem}

\begin{theorem}[informal]\label{thrm2:informal}
In the setting of Theorem \ref{thrm1:informal}, assume there exists a constant $r \geq 2$ such that 
\[
m\lambda_j\big(\Cov(\widehat\pi(k))\big) \longrightarrow \vartheta_j , \qquad  j \in \{2,\ldots, r\} . 
\]
Let  $u_j$ and $v_j$ denote the $j$-th unit eigenvectors of $\mathbb S$
and $\Cov(\widehat\pi(k))$, respectively. Then, 
\[
\lambda_1(\mathbb S)\overset{\P}{\longrightarrow}\infty,
    \qquad
    \frac{1}{mn}\big|\langle u_1,\mathbf 1_{mn}\rangle\big|^2
    \overset{\P}{\longrightarrow}1.
\]
For $j \in \{2,\ldots,r\}$, assuming $\vartheta_1, \ldots, \vartheta_r$ are distinct,
\[
    \lambda_j(\mathbb S)
    \overset{\P}{\longrightarrow}
    \begin{cases}
        \psi_{  \alpha,\gamma}(\vartheta_j)  & \vartheta_j> \alpha(1+\sqrt\gamma),\\[2pt]
          \alpha(1+\sqrt\gamma)^2                            & \vartheta_j\leq  \alpha(1+\sqrt\gamma),
    \end{cases}
\]
\[
        \frac{1}{m}
        \big|\big\langle u_j,v_j\otimes\mathbf 1_m\big\rangle\big|^2
    \overset{\P}{\longrightarrow}
    \begin{cases}
        c_{  \alpha,\gamma}(\vartheta_j) & \vartheta_j>  \alpha(1+\sqrt\gamma),\\[2pt]
        0                         & \vartheta_j\leq  \alpha(1+\sqrt\gamma) .
    \end{cases} 
\]
The functions
$\psi_{\alpha,\gamma}$ and $c_{\alpha,\gamma}$ give the limiting
outlier location and squared eigenvector cosine in the spiked
covariance model and are defined in Section~\ref{sec:related work}.
\end{theorem}

Under \eqref{eq:i09f8sum}, the number of sampled individuals $mn$
grows proportionally to the number of loci $p$, placing the genotype
matrix $\mathbb X$ in the standard proportional-growth regime of RMT. Theorems \ref{thrm1:informal} and \ref{thrm2:informal}  admit a simple interpretation. The limiting spectral distribution (LSD) of $\mathbb S$, the emergence and location of its outlier eigenvalues,
and the alignment of the corresponding eigenvectors with their population
counterparts match those of the spiked covariance model
\begin{align}
     \frac1p D^{1/2} Z Z^\top D^{1/2}, \label{eq:spiked covar1}
\end{align}
where $Z\in\mathbb R^{mn\times p}$ has independent standard Gaussian
entries and
\begin{align}
        D=\operatorname{diag}(\vartheta_1,\ldots,\vartheta_r,
                                \alpha,\ldots, \alpha).  \label{eq:spiked covar2}
\end{align}

In particular, PCA exhibits a Baik--Ben Arous--P\'ech\'e (BBP)-type
phase transition at $\alpha(1+\sqrt\gamma)$. If
$\vartheta_j>\alpha(1+\sqrt\gamma)$,  $\lambda_j(\mathbb S)$ separates from the upper edge
$\alpha(1+\sqrt\gamma)^2$ of the Marchenko--Pastur bulk. The
corresponding PC $u_j$ aligns with its population counterpart and captures geographic structure
(when it is present in $v_j$). If $\vartheta_j \leq \alpha(1+\sqrt\gamma) $, $u_j$ is asymptotically orthogonal to $v_j$ and is uninformative. See Section \ref{sec:related work} for discussion of the spiked covariance model.

Conditional on $\pi(k-1)$, the entries of $X(k)$ are independent, with variances that differ across demes. Under \eqref{eq:informal mig}, migration is sufficiently rapid that differences in allele frequencies across demes decay over time.\footnote{The quantity $N(1-\sigma_2(P))$ serves as a
proxy for the migration rate. For example, suppose that
$P_{ij}=\rho/(N(n-1))$ for all $i\neq j$, where $\rho=o(N)$.
Then the total migration rate per deme is $\rho$, and
$N(1-\sigma_2(P))=\rho n/(n-1)\sim\rho$.} The conditional variances then concentrate around a common value $\alpha$, yielding a scaled Marchenko--Pastur bulk. With slower migration, persistent differences in  allele frequencies across
demes lead to a deformed Marchenko--Pastur bulk, a case covered by
Theorem~\ref{thrm:MP-bulk}. 

On the other hand, rapid migration weakens the relationship between genetic similarity and geographic
proximity, making geographic structure difficult to detect via PCA. The leading eigenvector $v_1$ of $\Cov(\widehat \pi(k))$ satisfies $n^{-1} |\langle v_1, {\bf 1}_n \rangle|^2 \rightarrow 1$, and  
\begin{align}
    \label{eq:intro P}
    m \lambda_2\big(\Cov(\widehat \pi(k)) \big) \leq (  \alpha + o(1)) \left( 1 + \frac{m}{N} \cdot \frac{\sigma_2^2(P)}{1 - \sigma_2^2(P)}\right) . 
\end{align}
In particular, when $N(1-\sigma_2(P))\asymp m$, $m\lambda_2(\Cov(\widehat\pi(k)))$
is bounded as $m\to\infty$.
If $N\bigl(1-\sigma_2(P)\bigr) \gg m$, the right-hand side is $  \alpha + o(1)$, below the BBP threshold $  \alpha(1+\sqrt{\gamma})$. Only the leading eigenvalue
of $\mathbb S$ separates from the upper edge of the bulk, and the corresponding eigenvector is asymptotically constant.
Thus, a necessary condition for PCA to recover geographic structure is
\[
 N (1-\sigma_2(P) ) \lesssim m . 
\]

Our results apply directly to the classical two-dimensional
stepping-stone model, nearest-neighbor migration on a grid of
demes \citep{kimura1964stepping,cox2002stepping,zahle2005stepping}. In Section~\ref{sec:grid}, we derive explicit formulas for the outlier
locations in terms of the north--south and east--west migration rates.
In particular, we provide a theoretical explanation for the behavior observed by
\cite{novembre2008interpreting} in simulations with unequal migration rates (their Figure S6).
When the ratio of the migration rates is less than 4, PC~1 and PC~2
(computed after centering the columns of $\mathbb X$) vary primarily
along the axes of slower and faster migration, respectively,  and the PC score plot reproduces the
geographic arrangement of the demes. If the
ratio exceeds 4, both PCs vary along the axis of slower migration,
and the PC score plot no longer ``mirrors geography.''  In Section~\ref{sec:random graph}, we also study migration on a kernel graph.

\begin{figure}[t]
    \centering
    \includegraphics[width=0.48\linewidth]{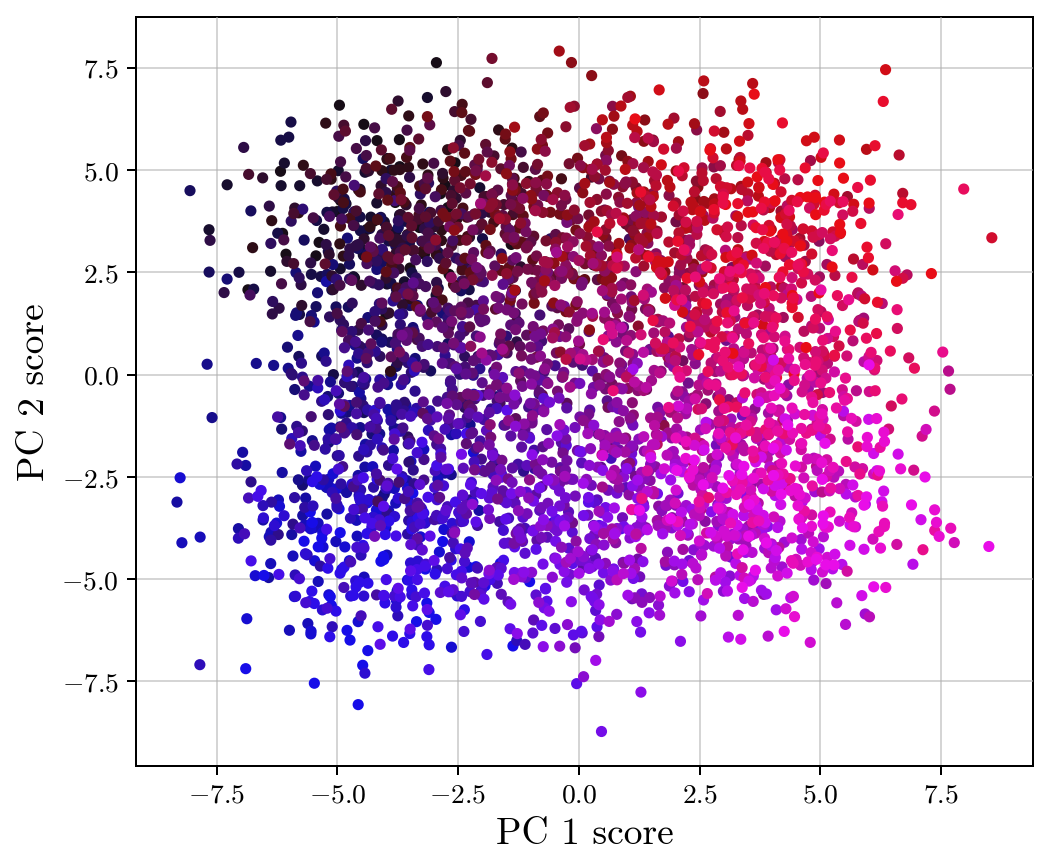} \hspace{1cm}
    \includegraphics[width=0.4\linewidth]{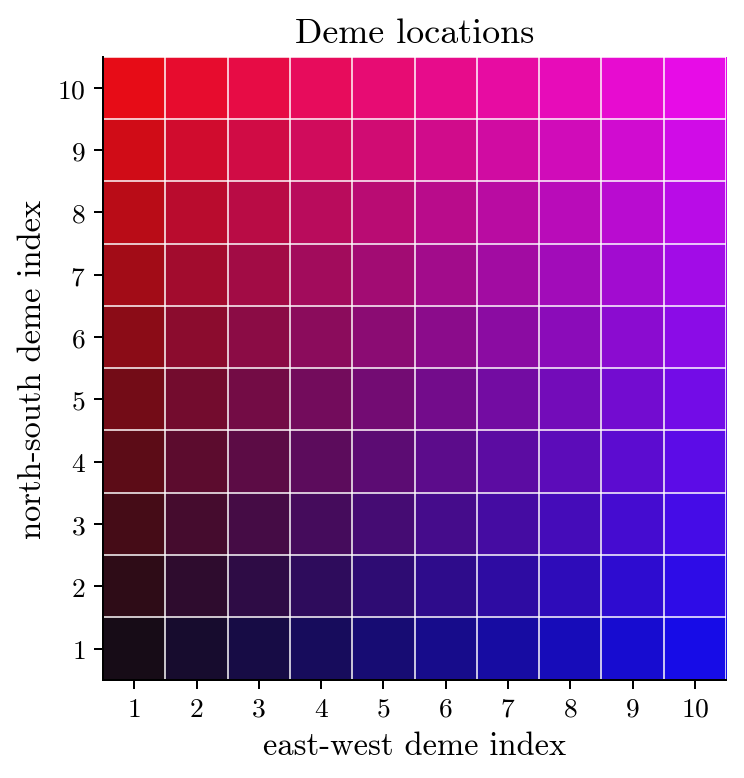}
\caption{Wright--Fisher simulation on a $10\times10$ grid with
nearest-neighbor migration, $N=1{,}500$ individuals per deme,
$p=10{,}000$ loci, and mutation parameter $\mu=0.3$. Migration
probabilities per neighbor were $25/N$ east--west and $15/N$
north--south. At the final generation ($k=300$), we sampled $m=35$
individuals from each deme. On the left, each point represents the
first two PC scores of one sampled individual, computed after centering
and standardizing columns. Its color indicates the individual's
location at the final generation, as shown on the grid at right.
The arrangement of colors in PC space reproduces the relative geographic
arrangement of the demes, with PC 1 varying along the axis of slower migration.}
    \label{fig:wf-grid-pca}
\end{figure}

\begin{figure}[t]    \centering
    \includegraphics[width=0.5\linewidth]{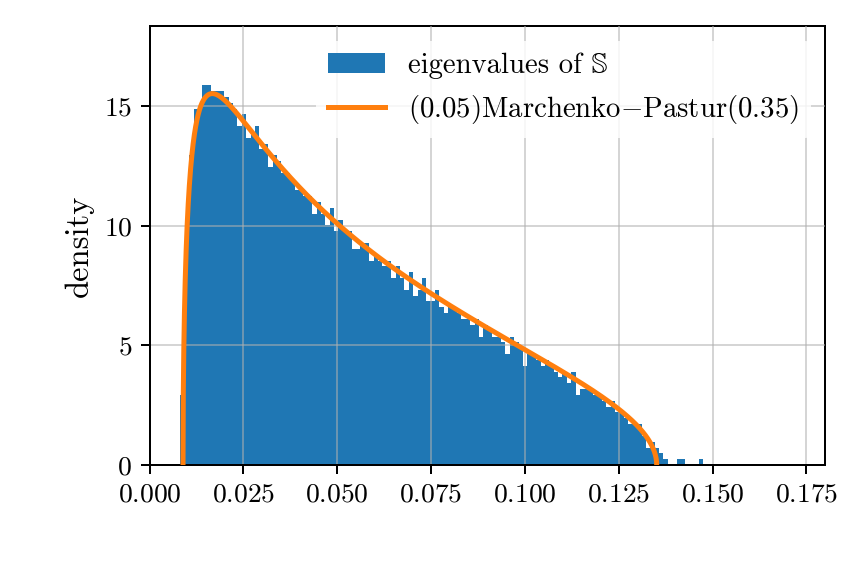}\hfill
    \includegraphics[width=0.5\linewidth]{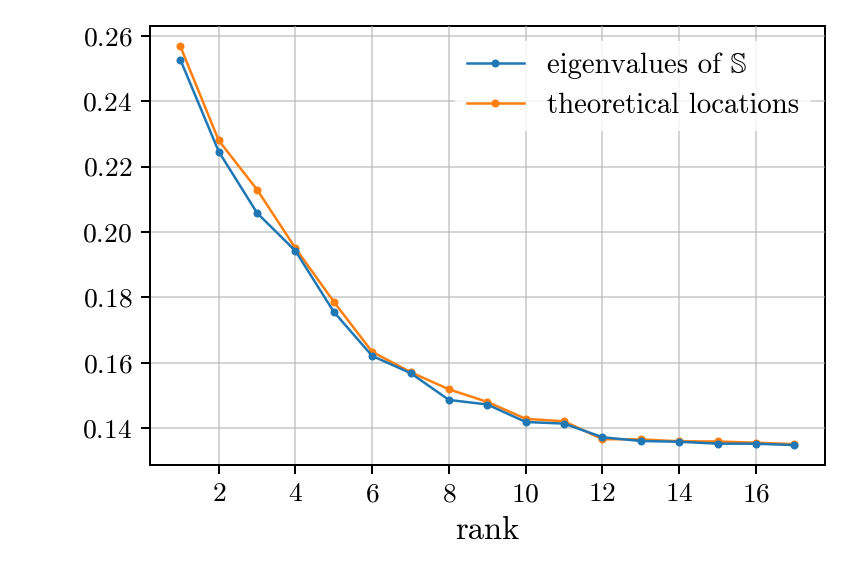}
    \vspace{-.8cm}
    \caption{Eigenvalues of $\mathbb S$ for the simulation in
    Figure \ref{fig:wf-grid-pca}. \textbf{Left.} Histogram of
    eigenvalues, with the scaled
    Marchenko--Pastur density overlaid. 
    \textbf{Right.} The 16 largest sample eigenvalues, in decreasing
    order, and the predicted locations given by Theorem~\ref{thrm:grid-outliers} and (\ref{eq:grid outlier limit}).}
    \label{fig:wf-grid-spectrum}
\end{figure}

To illustrate Theorems~\ref{thrm1:informal} and~\ref{thrm2:informal},
we simulate nearest-neighbor migration on a $10\times10$ grid of demes.
The ratio of the east--west to north--south migration rates is $5/3$.
As predicted, PC~1 varies primarily north--south and PC~2 east--west,
and the PC score plot reproduces the relative geographic arrangement
of the demes (Figure \ref{fig:wf-grid-pca}). The bulk of $\mathbb S$
closely follows the predicted Marchenko--Pastur law, and the outlier
eigenvalues lie near their predicted locations
(Figure \ref{fig:wf-grid-spectrum}).


In applications of PCA to genetics, eigenvalues are used primarily to determine the number
of outliers \citep{Patterson2006}.
Our results relate migration to both the locations of outlier eigenvalues and the shape of the bulk distribution
(Theorem~\ref{thrm:MP-bulk}). On the two-dimensional grid, when migration is sufficiently slow, inverting the outlier-location formula yields consistent estimates of the north--south and east--west migration rates. This raises the broader question: which features of migration and
population history can be inferred from the eigenvalue spectrum,
both under the spatial Wright--Fisher model and in real-world datasets
such as in \cite{novembre2008genes}?

We next consider a vanishing mutation rate $\mu\to0$. In this regime, the bulk of $\mathbb S$ collapses to zero, so we study
the spectrum of $\mu^{-1}\mathbb S$. The following is an informal
statement  of Theorem~\ref{thrm:gamma-bulk}.

\begin{theorem}[informal]\label{thrm:gamma-informal}
Assume \eqref{eq:i09f8sum} holds with $t < \infty$,  $n\mu\rightarrow\lambda\in(0,\infty)$, and that $P$ is doubly stochastic with
\begin{align}
        \|P-I_n\|_2\longrightarrow0,
    \qquad N\bigl(1-\sigma_2(P)\bigr)\longrightarrow\infty. \label{eqref123asd}
\end{align}
Then, the LSD of $\mu^{-1}\mathbb S$ is 
\[
    \left(1-\frac1\gamma\right)\delta_0
    +\frac1\gamma\left[
        \Gamma\left(2\lambda,\frac{\gamma t}{2\lambda}\right)
        \boxtimes \nu_{1/\gamma}^{\mathrm{MP}}
    \right],
\]
where the Gamma distribution is parameterized by shape and scale, $\nu_{1/\gamma}^{\mathrm{MP}}$ is the Marchenko--Pastur law with aspect ratio $1/\gamma$, and $\boxtimes$ denotes the free multiplicative convolution. 
\end{theorem}

As in the fixed-mutation regime, Theorem \ref{thrm:gamma-informal}  admits a Gaussian matrix interpretation. The LSD of $\mu^{-1} \mathbb{S}$ matches that of
\[
\frac{1}{mn} Z^\top D Z , 
\]
where $Z\in\mathbb R^{p\times mn}$ has independent standard Gaussian entries and $D \in \mathbb{R}^{p\times p}$ is diagonal and independent of $Z$. Its diagonal entries are independent and identically distributed (i.i.d.) with law $\Gamma(2\lambda,\gamma t/(2\lambda))$.

\begin{figure}[t]
    \centering
    \includegraphics[width=0.5\linewidth]{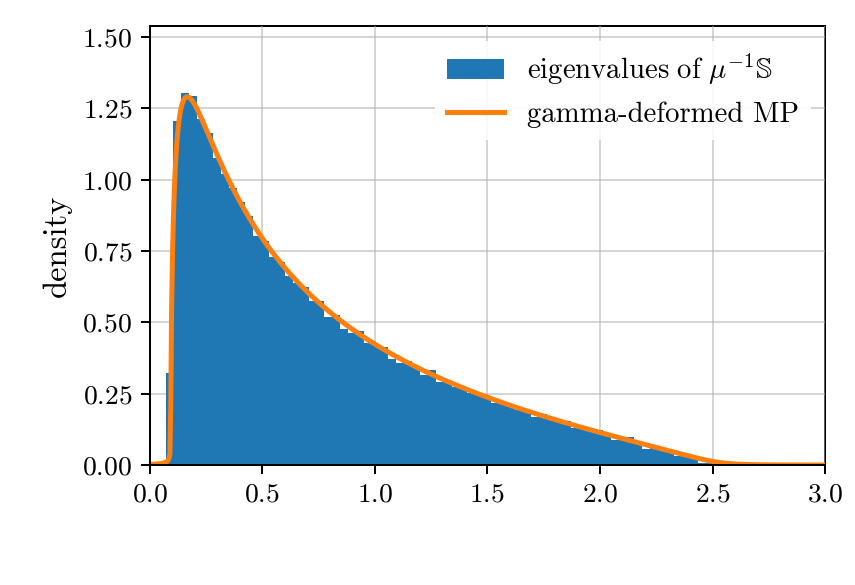}\hfill
    \includegraphics[width=0.5\linewidth]{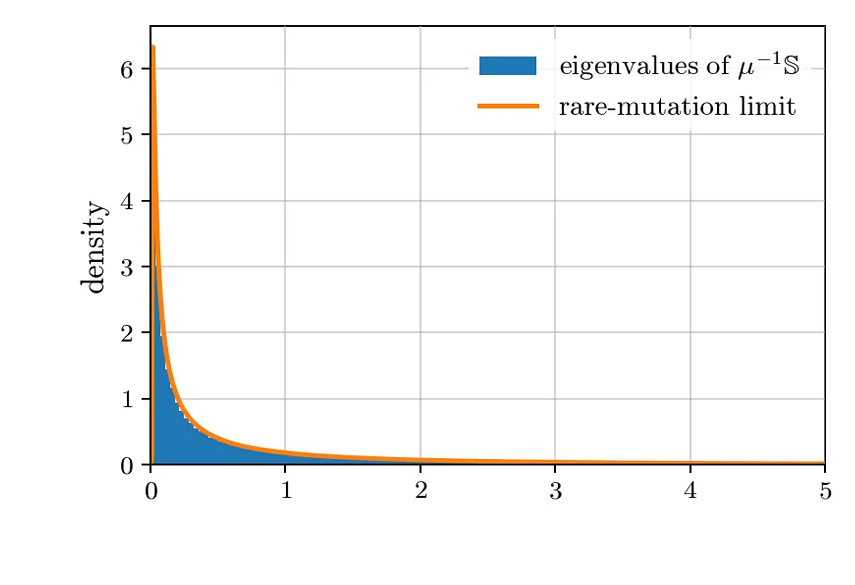}
    \vspace{-1cm}
\caption{Eigenvalues of $\mu^{-1}\mathbb S$ in the two vanishing-mutation
regimes. Histograms show simulated spectra, with the predicted
limiting densities overlaid in orange. In both simulations, we sampled
$3{,}500$ individuals at generation $k=3{,}000$ from a grid of demes
containing $N=4{,}000$ individuals each. Migration probabilities per
neighbor were $125/N$ north--south and $100/N$ east--west.
\textbf{Left.} Theorem~\ref{thrm:gamma-informal} predicts a
gamma-deformed Marchenko--Pastur law as $n\mu\to\lambda\in(0,\infty)$.
The simulation uses a $10\times10$ grid with $m=35$, $p=10{,}000$,
and $\mu=0.01$, giving $n\mu=1$ and $mn/p=0.35$.
\textbf{Right.} Theorem~\ref{thrm:uep-bulk} characterizes the LSD as $n\mu\to0$. The simulation uses a $5\times5$ grid with $m=140$, $p=50{,}000$, and $\mu=0.0008$, giving $n\mu=0.02$ and $m/(p\mu)=3.5$.}
\label{fig:vanishing-mutation-bulk}
\end{figure}

A third limiting law arises for $\mu^{-1}\mathbb S$ under
\eqref{eqref123asd} and the scaling
\[
    N,m,n,p\longrightarrow\infty,
    \qquad n\mu\longrightarrow0,
    \qquad \frac{m}{p\mu}\longrightarrow\gamma\in(0,\infty),
    \qquad \frac{k}{N}\longrightarrow t\in(0,\infty).
\]
Theorem~\ref{thrm:uep-bulk} characterizes the resulting non-Marchenko--Pastur
law through its Stieltjes transform. 
Figure \ref{fig:vanishing-mutation-bulk} compares simulated spectra
of $\mu^{-1}\mathbb S$ with the limiting densities predicted by
Theorem~\ref{thrm:gamma-informal} for $n\mu\to\lambda\in(0,\infty)$
and by Theorem~\ref{thrm:uep-bulk} for $n\mu\to0$. Both LSDs have unbounded support.

These two regimes, in which the bulk of $\mathbb S$
collapses to zero, are a poor fit for genetic  studies that focus
on common variants (loci where both alleles occur at
appreciable frequencies in the sample).  Indeed, the expected fraction
of nonzero entries in  $X(k)$ is
\[
    \frac{1}{mn}\E\|X(k)\|_1
    = \frac12\bigg(1-\left(1-\frac{2\mu}{N}\right)^k\bigg)
    \sim \mu t.
\]  
\cite{novembre2008genes} noted that ``current SNP
genotyping platforms under-represent variation at low-frequency
alleles.'' They also comment that such alleles tend to arise from recent mutations and
cluster near their place of origin, making them informative about
fine-scale population structure.
In their analysis of the 1000 Genomes Project, \cite{ke2023estimation} retained
only ``common variants with minor allele frequencies greater than
0.01.'' Our vanishing-mutation regimes may therefore be more relevant
to PCA of whole-genome sequence data that retains rare variants.

\comment{ Repeptitive: 
Our vanishing-mutation regimes, in which the bulk of $\mathbb S$
collapses to zero, are a poor fit for datasets that select common variants (loci where both alleles occur at
appreciable frequencies in the sample).  \cite{novembre2008genes} noted that ``current SNP
genotyping platforms under-represent variation at low-frequency
alleles,'' which arise from recent mutations and
cluster near their place of origin, making them informative about
fine-scale geographic structure.
In their analysis of the 1000 Genomes Project, \cite{ke2023estimation} retained
only ``common variants with minor allele frequencies greater than
0.01.'' These regimes may be more relevant
to PCA of whole-genome data that retains rare variants.}

In conclusion, the spatial Wright--Fisher model gives rise
to a rich variety of spectral phenomena. With a fixed mutation rate and sufficiently rapid migration,
the bulk follows a scaled Marchenko--Pastur law and the leading
eigenvalues and eigenvectors exhibit a BBP transition, as in
the classical spiked covariance model. When the mutation rate vanishes, the bulk collapses
to zero, and rescaling yields two distinct LSDs.  Exploring other relative scalings of $N,m,n,p,k$ and the mutation and migration rates is a natural
direction for future work.


\subsection{Related work} \label{sec:related work}

\noindent\textbf{Population genetics.} \cite{kimura1964stepping} studied the decay of equilibrium allele-frequency correlations over distance under nearest-neighbor migration on $\mathbb{Z}^2$, the classical two-dimensional stepping-stone model. For isotropic migration, they derive the large-distance approximation 
\[
    \operatorname{Corr}(\pi_{x},\pi_{y})
    \approx C\|x-y\|_2^{-1/2} e^{-c\|x-y\|_2},
\]
where $\pi_x$ denotes the equilibrium allele frequency at $x \in \mathbb{Z}$ and $C,c>0$ depend on the migration and mutation parameters.

\cite{novembre2008interpreting} noted that when migration is translation invariant on $\mathbb{Z}$,  the covariance matrix of allele frequencies for 
$n$ consecutive demes is Toeplitz. Analogously, on $\mathbb{Z}^2$, the covariance of an an $n\times n$ window of demes is block Toeplitz with
Toeplitz blocks. They gave natural examples of Toeplitz covariance matrices with
approximately sinusoidal eigenvectors and suggested that geographic
gradients in PCA observed in prior work by \cite{menozzi1978synthetic} and in their own contemporaneous work \citep{novembre2008genes}  
arise in this way.  \cite{Felsenstein} and \cite{Duforet} give additional results on the equilibrium covariance of deme allele frequencies
in stepping-stone models.

\vspace{.2cm}
\noindent \textbf{Spiked covariance models.}
In the classical spiked covariance model defined in \eqref{eq:spiked covar1} and \eqref{eq:spiked covar2}, the population covariance matrix is a low-rank perturbation of $\alpha I_p$, with a fixed number of ``spiked'' eigenvalues $\vartheta_1, \ldots, \vartheta_r$ elevated above $\alpha$. Under proportional growth \eqref{eq:i09f8sum}, where the data matrix has limiting aspect ratio $\gamma$, the bulk follows a scaled Marchenko--Pastur law. 

Above the BBP threshold, $\vartheta>\alpha(1+\sqrt\gamma)$, the
 spike $\vartheta$ produces an outlier eigenvalue in the spectrum of $\mathbb{S}$ at limiting location
$\psi_{\alpha,\gamma}(\vartheta)$. If $\vartheta$ has multiplicity
one, the squared cosine between the corresponding sample and
population eigenvectors converges to $c_{\alpha,\gamma}(\vartheta)$,
where
\[
    \psi_{\alpha,\gamma}(\vartheta)
    \coloneqq \vartheta\left(1+\frac{\gamma\alpha}{\vartheta-\alpha}\right),
    \qquad
    c_{\alpha,\gamma}(\vartheta)
    \coloneqq
    \frac{1-\gamma\alpha^2/(\vartheta-\alpha)^2}
         {1+\gamma\alpha/(\vartheta-\alpha)}.
\]
At or below the threshold, $\vartheta\leq\alpha(1+\sqrt\gamma)$,
the limiting cosine similarity is zero.
Key references include \cite{baik2005phase}, \cite{baik2006eigenvalues},
and \cite{paul2007asymptotics}. \cite{lee2010convergence} derive related results for PC scores. For a survey, see
\cite{johnstone2018pca}.

\cite{ding2021spiked} derive analogous results for the spiked separable
covariance model, in which the data matrix has the form
$A^{1/2}ZB^{1/2}$. The matrices $A$ and $B$ govern dependence across
rows and columns, respectively. The entries of $Z$ are independent,
with mean zero, variance one, and uniformly bounded fourth moments;
their distributions may vary. In our Wright--Fisher model,
shared ancestry and migration induce dependence among the entries of
$X(k)$ that this linear form does not capture. 
\cite{wang2024nonlinear} study a spiked model with independent samples
from a general distribution, subject to a concentration bound on their
quadratic forms. In the setting of Theorem \ref{thrm1:informal}, where $\mu > 0$ is fixed, quadratic
forms of $X(k)$ do not concentrate at the required rate. In the setting of Theorem \ref{thrm:gamma-informal}, where $\mu\to0$ and $n\mu\to\lambda>0$, quadratic forms of  $\mu^{-1/2} X(k)$ do not concentrate; see \eqref{eq:sfh81}. 

Our proofs use established techniques in RMT, drawing on
\citep{benaych2012singular,hachem2013bilinear,Huang2018,brailovskaya2024universality},
but adapting to the 
Wright--Fisher model requires substantial modifications.

\vspace{.2cm}
\noindent {\bf Random matrix theory for genetics.} \cite{Patterson2006} and \cite{bryc2013separation} consider a model  analogous to the conditional law of $X(k)$ given
$\pi(k-1)$ in our setting. They impose assumptions directly on the
allele frequencies $\pi(k-1)$ rather than modeling genetic
drift, migration, and mutation over generations. 
Patterson et al.\ show that the population covariance
has $n-1$ diverging eigenvalues and that the remaining eigenvalues
are bounded. 
Bryc et al.\ establish a corresponding result 
for the sample covariance matrix. Their analysis does not characterize
the LSD or establish a BBP-type phase transition. 

Patterson et al.\ also propose a test for the number of outlier
eigenvalues based on the Tracy--Widom distribution, the limiting law of the largest eigenvalue of a standard Wishart matrix when the dimension and sample size grow proportionally. They do not prove Tracy--Widom fluctuations for their model.  
Establishing such fluctuations in the setting of Theorem~\ref{thrm1:informal} for the largest bulk eigenvalue $\lambda_{r+1}(\mathbb S)$ 
would justify an analogous test under the spatial
Wright--Fisher model.

Several RMT analyses of genotype data take spiked matrix models as
their starting point \citep{zhong2022empirical,ke2023estimation,xu2023eigenvalue}. For example, in their analysis of the 1000 Genomes Project, Ke et al.\ model non-spiked eigenvalues as i.i.d.\ from a  Gamma  distribution and estimate its shape and scale by  quantile matching. Related work develops spectral methods for discrete data with low-rank signal structure \citep{landa2022biwhitening,feldman2025spectral,stanley2025principled}.
These papers do not study population genetics models of genetic drift, migration, and mutation.

\vspace{.2cm}
\noindent
{\bf Probability.} 
In the setting of Section~\ref{sec:model}, let $P=I_n+\Omega/N$ with
$n$ and $\Omega$ fixed. The choice of a fixed mutation rate $\mu>0$ and 
$k/N\to t\in(0,\infty)$ in Theorem~\ref{thrm1:informal} is motivated by the classical Wright--Fisher diffusion: as $N\to\infty$,
$(\pi(\lfloor Nt\rfloor))_{t\geq 0}$
converges in distribution to the solution of\begin{align}
      dx_i(t)
    = \bigl((\Omega x(t))_i+\mu(1-2 x_i(t))\bigr)dt
      + \sqrt{x_i(t)(1-x_i(t))}\,dB_i(t),
    \qquad i\in[n], \label{eq:diffusion}
\end{align}
where $x(0) = 0$ and $B_1, \ldots, B_n$ are independent standard Brownian motions (see Section~1 of \cite{shiga1986stationary} and Section~6.1 of \cite{etheridge2011some}).  
In \eqref{eq:i09f8sum}, as the number of
demes $n$ grows with the number of loci $p$, we assume $N(1-\sigma_2(P))$ diverges in \eqref{eq:informal mig}, corresponding to more rapid migration than under fixed $\Omega$.

The number of generations since two individuals' most recent common ancestor is related to the time it takes two continuous-time random walks to meet and merge, or ``coalesce''; the walks have generator  $\Omega$ and are initialized in the individuals' respective demes.  
On the two-dimensional torus,
\cite{cox2002stepping} use coalescence times to study the decay of
genetic similarity with geographic distance. Recent work studies multitype coalescents \citep{johnston2023multitype},
coalescence in branching processes \citep{caballero2024relative},
and the long-term behavior of allele frequencies under selection
\citep{cordero2023moran,cordero2025lambda}.
This literature does not study the sample covariance matrix
formed from independent realizations of a Wright--Fisher model.

\section{Model and notation}
\label{sec:model-details}

\noindent{\bf Migration and mutation.}
There are $n$ demes, each containing $N$ individuals in every generation.  Each individual has allelic state $0$ or $1$, and initially all are in state $0$.  Migration is governed by a row-stochastic matrix $P=(P_{ij})_{i,j\in[n]}$ of the form
\[
    P=I_n+\frac{1}{N}\Omega,
\]
where $\Omega=(\omega_{ij})_{i,j\in[n]}$ satisfies
\[
    \omega_{ij}\geq 0 \quad\text{for } i \ne j,
    \qquad \sum_{j=1}^n\omega_{ij}=0 \quad\text{for each } i\in[n].
\]
Each individual has one parent in the
preceding generation. An individual in deme $i$ descends from deme $j$
with probability $P_{ij}$. Its parent is selected uniformly from its parental deme. Children
inherit their parent's state with probability $1-\mu/N$ and the opposite
state with probability $\mu/N$, with $\mu/N\in(0,1/2)$. Parental choices
and mutation events are independent of one another and across individuals. 

\vspace{.2cm}
\noindent{\bf Sampling.}  For $i\in[n]$ and $j\in[N]$, let $X_{i,j}(k) \in \{0,1\}$ denote the state of
individual $j$ in deme $i$ at generation $k$.
We sample $m\leq N$ individuals uniformly without
replacement from each deme.  By exchangeability within demes, we may take
the sampled individuals to be $j=1,\ldots,m$. Let
$X(k)=(X_{i,j}(k))_{i\in[n],\,j\in[m]}\in\{0,1\}^{mn}$ be the
vector of sampled states, ordered by deme.

\vspace{.2cm}
\noindent\textbf{Deme frequencies.}
Let $\pi(k)$ denote the  frequencies of state $1$ across demes in generation $k$:
\[
    \pi_i(k)\coloneqq\frac1N\sum_{j=1}^N X_{i,j}(k),
    \qquad
    \pi(k)\coloneqq(\pi_i(k))_{i\in[n]}
    \in\{0,1/N,2/N,\ldots,1\}^n.
\]
Conditional on $\pi(k-1)$, an individual in deme $i$ has state~$1$
at generation $k$ with probability $q_i(\pi(k-1))$, where
$q(x)\coloneqq(q_i(x))_{i\in[n]}$ is given by
\[
    q_i(x)\coloneqq
    \left(1-\frac{2\mu}{N}\right)\sum_{j=1}^n P_{ij}x_j
    +\frac{\mu}{N}, \qquad i\in[n].
\]
Thus, the allele counts at generation $k$ are conditionally independent
across demes, with
\begin{equation}\label{eq:binomial}
    N\pi_i(k)\mid\pi(k-1)
    \sim \mathrm{Bin}\bigl(N,q_i(\pi(k-1))\bigr), \qquad i\in[n].
\end{equation}
The sampled deme frequencies are
\[
    \widehat\pi_i(k)\coloneqq\frac1m\sum_{j=1}^m X_{i,j}(k),
    \qquad
    \widehat\pi(k)\coloneqq(\widehat\pi_i(k))_{i\in[n]} \in \{0, 1/m, 2/m, \ldots, 1\}^n . 
\]
Define $\overline\pi(k)\coloneqq\E[\pi(k)]$,  $\Sigma(k)\coloneqq\Cov(\pi(k))$, and $\widehat\Sigma(k)\coloneqq\Cov(\widehat\pi(k))$.

\vspace{.2cm}
\noindent {\bf Conditional variances.}
Let $V_i(k)$ denote the conditional variance of an
individual's state in deme $i$ given $\pi(k-1)$. In vector form,
\begin{equation}\label{def:V}
    V(k)\coloneqq q(\pi(k-1))\odot
        \bigl(\mathbf 1_n-q(\pi(k-1))\bigr),
    \qquad
    \alpha(k)\coloneqq\E[V(k)],
\end{equation}
where $\odot$ denotes entrywise multiplication. 
We also define $\eta(k)\coloneqq q(\pi(k-1))-\overline\pi(k)$.

Note that $\overline\pi(k)$ is a multiple of $\mathbf 1_n$,
the vector of ones (Lemma~\ref{lem:recursion}). The same holds for
$\alpha(k)$ when migration is translation invariant. 

\vspace{.2cm}
\noindent{\bf Genotype matrix.} For $\ell\in[p]$, let  $(X^{(\ell)}, \pi^{(\ell)}, V^{(\ell)}, \eta^{(\ell)})$ be an independent copy of $( X, \pi, V, \eta)$. 
The genotype matrix \(\mathbb X\in\mathbb R^{m n \times p}\) has columns
\[ X^{(1)}(k) -   \overline \pi(k) \otimes {\bf 1}_m,  \ldots,  X^{(p)}(k) -\overline \pi(k) \otimes {\bf 1}_m. \]

\noindent
The columns of $\mathbb{X}$ are centered (see the proof of Lemma~\ref{lem:recursion}).
We study the eigenvalues and eigenvectors of the sample covariance matrix
\[
   \mathbb S\coloneqq\frac1p\mathbb X\mathbb X^\top.
\]
Let $\nu_{\mathbb S}$ denote the empirical spectral distribution (ESD) of $\mathbb S$ and $\nu_{\alpha(k)}$ denote the empirical distribution of the entries of $\alpha(k)$:
\begin{align}
& \nu_{\mathbb S} \coloneqq \frac{1}{mn}\sum_{i=1}^{mn} \delta_{\lambda_i(\mathbb{S})} ,
&& \nu_{\alpha(k)}
        \coloneqq
        \frac1{n}
        \sum_{i=1}^n
        \delta_{\alpha_i(k)}. \label{eq:measure def}
\end{align}

\vspace{.1cm}
\noindent
{\bf Asymptotic framework.}
We consider a sequence of spatial Wright--Fisher models indexed by $p$:
\begin{equation}\label{asymptotic_seq}
    \bigl(p,N_p,n_p,m_p,P_p,k_p,\mu_p\bigr),
    \qquad p \longrightarrow \infty.
\end{equation}
The subscript $p$ is suppressed for notational simplicity.


\begin{table}[H]
\centering
\small
\caption{Principal notation}
\label{tab:notation}
\renewcommand{\arraystretch}{1.1}
\begin{tabular}{@{}p{0.37\textwidth}p{0.63\textwidth}@{}}
\toprule
\(N\) & Population size per deme \\
\(m \) & Number sampled per deme \\
\(n\) & Number of demes \\
\(p\) & Number of independent loci \\
$k$ & Generation \\
\(P=I_{n}+\Omega/N \in \mathbb{R}^{n\times n}\) & Migration kernel \\
\(\pi(k) \in \mathbb{R}^{n}\) & Population deme-frequency vector \\
\(\overline\pi(k) = \E[\pi(k)] \in \mathbb{R}^{n}\) & Mean deme-frequency vector  \\
\(\widehat\pi(k) \in \mathbb{R}^{n} \) & Sampled deme-frequency vector \\
\(\Sigma(k) =\Cov(\pi(k))\in\mathbb R^{n\times n}\) & Population deme-frequency covariance \\
\(\widehat\Sigma(k) =\Cov(\widehat\pi(k)) \in\mathbb R^{n\times n} \) & Sampled deme-frequency covariance \\
\(X(k) \in\{0,1\}^{mn}\) & Sampled individual states \\
\(\mathbb X \in\mathbb R^{mn\times p} \) & Centered genotype matrix\\
\(\mathbb S  = p^{-1}\mathbb X\mathbb X^\top\in\mathbb R^{mn\times mn}\) & Individual sample covariance \\
\bottomrule
\end{tabular}
\end{table}

\section{Results}

\subsection{Preliminaries}
\label{sec:2.1}

This section states two non-asymptotic results. Lemma~\ref{lem:recursion}
gives recursions for the mean and covariance of the deme allele
frequencies. 
Theorem~\ref{lem3}, which is similar to Theorem 3 of \cite{Patterson2006}, describes the structure of  $\Cov(X(k))$, the population covariance of the columns of $\mathbb X$.

\begin{lemma}
\label{lem:recursion} Let $A\coloneqq(1-2\mu/N)P$. 
For $k \in \mathbb{N}$,
\begin{align}
    \overline\pi(k)
    &=
    A\overline\pi(k-1)+\frac{\mu}{N}\mathbf1_{n}
    =
    \frac12\bigg(
        1-\bigg(1-\frac{2\mu}{N}\bigg)^k
    \bigg)\mathbf1_{n},
    \label{eq:pi recursion} \\
    \alpha(k) &=
    \overline\pi(k) \odot \bigl({\bf 1}_{n}- \overline\pi(k)\bigr)
    -\mathrm{diag}\bigl(A\Sigma(k-1)A^\top\bigr) ,
    \label{eq:alpha-recursion}
 \\
    \Sigma(k)
    &=
    A\Sigma(k-1)A^\top
    +\frac1N\operatorname{Diag}(\alpha(k)),
    \label{eq:covar-recursion} \\
     \widehat\Sigma(k)
       & =    A \Sigma(k-1)A^\top + \frac{1}{m}\operatorname{Diag}(\alpha(k)) 
        \label{eq:sample-frequency-covariance} , 
\end{align}
where $\odot$ denotes the Hadamard (entrywise) product. 
\end{lemma}

\begin{theorem}\label{lem3}
The covariance matrix of $X(k)$  is given by
\begin{align}
          \Cov(X(k))
        &=
        H_{n,m}\widehat\Sigma(k)H_{n,m}^\top
        +
        \bigoplus_{i\in[n]}
        \alpha_i(k)J_m , \label{eq:thrm2} \end{align}
where $H_{n,m}\coloneqq I_n\otimes\mathbf 1_m$, 
$J_m\coloneqq I_m-m^{-1}\mathbf 1_m\mathbf 1_m^\top$, 
 $\otimes$ denotes the Kronecker product, and $\bigoplus$ denotes the direct sum. 
 Its eigenvalues are
 \[
    m\lambda_1(\widehat\Sigma(k)),\ \ldots,\ 
    m\lambda_n(\widehat\Sigma(k)),\quad
    \underbrace{\alpha_1(k),\ldots,\alpha_1(k)}_{m-1},\quad
    \ldots,\quad
    \underbrace{\alpha_n(k),\ldots,\alpha_n(k)}_{m-1}.
\]
If \(v_j\) is an eigenvector of $\widehat\Sigma(k)$ with eigenvalue $\lambda_j(\widehat\Sigma(k))$, then $v_j \otimes {\bf 1}_m$ is an eigenvector of  $\Cov(X(k))$ with eigenvalue $m\lambda_j(\widehat\Sigma(k))$. For each $i \in [n]$, any nonzero vector $v \in \mathbb{R}^{mn}$ supported on the $i$-th block of size $m$ whose entries sum to zero is an eigenvector  with eigenvalue $\alpha_i(k)$.
\end{theorem}

Theorem~\ref{lem3} shows that $\Cov(X(k))$ has spiked covariance
structure, with $n$ spiked eigenvalues
$m\lambda_j(\widehat\Sigma(k))$ and a population bulk determined by
$\alpha(k)$. Section~\ref{sec:fixed mutation} gives conditions under
which $\nu_{\alpha(k)}$ converges to a point mass, in which case the
bulk of $\mathbb S$ follows a scaled Marchenko--Pastur law. 
Although $m\to\infty$, \eqref{eq:intro P} shows that
$m\lambda_2(\widehat\Sigma(k))$ is bounded when
$N(1-\sigma_2(P)) \gtrsim m$. Note that the classical spiked covariance model
assumes the number of spiked eigenvalues is fixed. Here, the number of
spiked eigenvalues diverges as $n\to\infty$, although they constitute a vanishing fraction of the spectrum of $\Cov(X(k))$.

\subsection{Fixed mutation rate} \label{sec:fixed mutation}

This section presents our main results on the connection between $\mathbb S$ and the spiked covariance model. Although our applications in Section~\ref{sec:examples} assume
a fixed mutation rate $\mu>0$, only
Theorem~\ref{thrm:migration-concentration} explicitly requires this
assumption.

\begin{theorem}
\label{thrm:MP-bulk}
Assume the asymptotic 
\begin{align}
        N,  m, n, p, \longrightarrow\infty,
        \qquad
        \frac{m n}{p} 
\longrightarrow\gamma\in(0,\infty) \label{eq:HDasymptotic}
\end{align}
and  that $\nu_{\alpha(k)} \Rightarrow \nu_\alpha$ for a probability measure $\nu_\alpha$ on $[0,1/4]$. Additionally, assume that within-deme variances are weakly dependent in the sense that
\begin{align} \label{eq:Vassumption}
  &    \frac1{n^2}
        \sum_{i,j=1}^n
        \left|
        \Cov\bigl(V_i(k),V_j(k)\bigr)
        \right|
        \longrightarrow0   .
\end{align}
Then, almost surely,
\[
        \nu_{\mathbb S}
        \Rightarrow
        \nu_\alpha\boxtimes\mu_\gamma^{\operatorname{MP}} ,
\]
where $\nu_\alpha \boxtimes \mu_\gamma^{\operatorname{MP}}$ denotes the Marchenko--Pastur law with aspect ratio $\gamma$ and population spectral distribution $\nu_\alpha$.
\end{theorem}

As in \eqref{eq:spiked covar1}--\eqref{eq:spiked covar2},
Theorem~\ref{thrm:MP-bulk} admits a Gaussian matrix interpretation.
The LSD of $\mathbb S$ matches that of
\[
    \frac1p D^{1/2}Z^\top Z D^{1/2},
\]
where $Z\in\mathbb R^{p\times mn}$ has independent standard Gaussian
entries and $D \in \mathbb R^{mn \times mn}$ is diagonal and independent of $Z$. Its diagonal entries are i.i.d.\ with law  $\nu_\alpha$.

Theorem \ref{thrm:outliers} gives conditions under which the eigenvalues 
\(\widehat\Sigma(k)\) produce outlier eigenvalues in the spectrum of $\mathbb S$. Theorem~\ref{thrm:eigenvectors} provides formulas for limiting alignment between the leading eigenvectors of $\mathbb{S}$ and the corresponding eigenvectors of $\Cov(X(k))$.
\begin{theorem}
\label{thrm:outliers}
 In addition to the conditions of Theorem~\ref{thrm:MP-bulk}, assume the following: 
\begin{enumerate}

 \item There exists $\alpha \in (0, 1/4]$ such that 
\begin{align}
        \Delta_V
        \coloneqq {}&
        \max_{i\in[n]}
        \bigg|
        \frac1p\sum_{\ell=1}^pV_i^{(\ell)}(k)-\alpha
        \bigg| +
        \max_{\ell\in[p]}
        \bigg|
        \frac1{n}
        \sum_{i=1}^n V_i^{(\ell)}(k)-\alpha
        \bigg|
        \overset{\P}{\longrightarrow}0.
        \label{cond:Delta_V}
\end{align}

\item Denote the spiked eigenvalues of $\Cov(X(k))$ by
\[
    \theta_j\coloneqq m\lambda_j\bigl(\widehat\Sigma(k)\bigr),
    \qquad j\in[n].
\]
There exist $r\in[n]$ and a constant $\varepsilon>0$ such that
\begin{align}
    \theta_r
    &\geq \alpha(1+\sqrt\gamma)+\varepsilon,
    &
    \theta_{r+1}
    &\leq \alpha(1+\sqrt\gamma),
    \label{eq:population-spike-separation}
\end{align}
where $\theta_{n+1}\coloneqq0$.

\item Deme frequencies concentrate in the following sense:
\begin{align}
        \Delta_\eta
        \coloneqq
        \frac{\log(2n)}
        {n(1+\theta_r)}
        \max_{\ell\in[p]}
        \big\| \eta^{(\ell)}(k) \big\|_2^2  \overset{\P}{\longrightarrow}0 . 
        \label{cond:Delta_Pi}
\end{align}

\end{enumerate}
Then, 
\begin{align} &  \max_{1\leq j\leq r} \frac{ \left| \lambda_j(\mathbb S) - \psi_{\alpha,\gamma}(\theta_j) \right| }{ 1+\theta_j } \overset{\P}{\longrightarrow}0 \label{eq:spike-map} , \end{align}
where
\[\psi_{\alpha,\gamma}(\theta) \coloneqq \theta \left( 1+ \frac{\gamma\alpha}{\theta-\alpha} \right).\]
Moreover, if $(1+\theta_r)\Delta_\eta \overset{\P}{\longrightarrow}0$,
\begin{align} \left| \lambda_{r+1}(\mathbb S) - \alpha(1+\sqrt{\gamma})^2 \right| \overset{\P}{\longrightarrow} 0. \label{eq:first-bulk-eigenvalue} 
\end{align} 
\end{theorem}

\begin{theorem}
\label{thrm:eigenvectors}
Adopt the assumptions of Theorem~\ref{thrm:outliers}.
For $j \in [n]$, let $u_j$ and $v_j$ denote the $j$-th unit-norm eigenvectors of $\mathbb{S}$ and $\widehat\Sigma(k)$, respectively. Let $\mathcal J \subseteq [r]$ and suppose 
\begin{align}
        \min_{\substack{j\in\mathcal J, \, 
        \ell\in[n],\,\ell\neq j}}
        \frac{|\theta_j-\theta_\ell|}{1+\theta_j}
        \geq\varepsilon.
        \label{eq:population-eigenvector-separation}
\end{align}
Then,
\begin{align}
        \max_{j\in\mathcal J}
        \left|
        \frac{1}{m}\big|\big \langle u_j, v_j \otimes {\bf 1}_m \big\rangle\big|^2
        -
        c_{\alpha,\gamma}(\theta_j)
        \right|
        \overset{\P}{\longrightarrow}0,
        \label{eq:eigenvector-overlap}
\end{align}
where
\[
        c_{\alpha,\gamma}(\theta)
        \coloneqq
        \frac{
        1-\gamma\alpha^2/(\theta-\alpha)^2
        }{
        1+\gamma\alpha/(\theta-\alpha)
        }.
\]
If $r<n$ and $(1+\theta_r)\Delta_\eta\overset{\P}{\longrightarrow}0$,
then
\begin{align}
    \frac{1}{m}\max_{r<j\leq n}
    \big|\big \langle u_j, v_j \otimes {\bf 1}_m \big\rangle\big|^2
    \overset{\P}{\longrightarrow}0.
    \label{eq:subcritical-eigenvector-overlap}
\end{align}
Moreover,
\begin{align}
        \frac1m \cdot \max_{\substack{j,\ell\in\mathcal J, \, j\neq\ell}}
        \big|\big \langle u_j, v_\ell \otimes {\bf 1}_m \big\rangle\big|^2
        \overset{\P}{\longrightarrow} 0 .
        \label{eq:eigenvector-cross-overlap}
\end{align}
\end{theorem}

\begin{remark}
In the setting of Theorem \ref{thrm:eigenvectors}, the following extension allows
repeated population eigenvalues. Let $\mathcal J\subseteq[r]$ be fixed and suppose
\[
    \max_{j,\ell\in \mathcal J}
    \frac{|\theta_j-\theta_\ell|}{1+\theta_j}
    \longrightarrow0,
    \qquad
    \min_{\substack{
        j\in \mathcal J, \,
        \ell\in[n]\setminus \mathcal J
    }}
    \frac{|\theta_j-\theta_\ell|}{1+\theta_j}
    \ge\varepsilon.
\]
Then,
\begin{align}
    \max_{j\in \mathcal J}
    \left|
        \frac1m\sum_{\ell\in \mathcal J}
            \big|\big \langle u_j, v_\ell \otimes {\bf 1}_m \big\rangle\big|^2
        -c_{\alpha,\gamma}(\theta_j)
    \right|
    \overset{\P}{\longrightarrow}0.
\end{align}
\end{remark}

As discussed in Section~\ref{sec:overview},  $\alpha(1+\sqrt\gamma)$ is the BBP transition. If $\theta_j > \alpha(1+\sqrt\gamma)$,  the classical spiked
covariance formula $\psi_{\alpha,\gamma}(\theta_j)$ gives the asymptotic location
of an outlier eigenvalue. If $\theta_j$ is an isolated spiked eigenvalue, 
$c_{\alpha,\gamma}(\theta_j)$ gives the limiting cosine similarity between the
corresponding sample and population eigenvectors.

The following theorem and lemma give sufficient conditions on the migration matrix $P$
for \eqref{cond:Delta_V} and \eqref{cond:Delta_Pi} to hold:
\begin{theorem}
\label{thrm:migration-concentration}
Assume that $\mu>0$ is fixed and
\[
    N\longrightarrow\infty,
    \qquad
    \frac{k}{N}\longrightarrow t\in(0,\infty].
\]
Define
\begin{align}
    \tau(k)
    \coloneqq
    \max_{i\in[n]}\frac1N
    \sum_{\ell=1}^{k-1}
        \big\|e_i^\top A^\ell\big\|_2^2 .  \label{def:tau}
\end{align}
Then, if 
\begin{align}
    \tau(k)\log(n)\log(np)
    \longrightarrow0 ,   \label{eq:migration-concentration-condition}
\end{align}
conditions \eqref{cond:Delta_V} and \eqref{cond:Delta_Pi} are  satisfied:
\begin{align}
      & \hspace{1cm} \nu_{\alpha(k)} \Rightarrow \delta_{\alpha}, && \hspace{-2cm} \alpha \coloneqq \frac14 (1 - e^{-4 \mu t}) , \label{eq:jot7} \\
       & \hspace{1cm}  \Delta_V\overset{\P}{\longrightarrow}0,
    && \hspace{-2cm}
    (1+\theta_r)\Delta_\eta
        \overset{\P}{\longrightarrow}0 . \label{eq:jot8}
\end{align}
\end{theorem}

\begin{lemma}\label{lem:migration-bound}
Suppose $P$ is doubly stochastic and $N^{-1} \|\Omega\|_2 \rightarrow 0 $. 
Then, 
\begin{align*}
    \tau(k) \lesssim \min\bigg(\frac{k}{Nn}, \frac1{\mu n}\bigg)  +\frac{1}{\rule{0pt}{2.1ex} \mu-\lambda_2(\Omega + \Omega^\top)}.
\end{align*}
\end{lemma}

\subsection{Vanishing mutation rate}\label{sec:vanish mutation}

This section considers two regimes in which the mutation rate $\mu$ tends to zero. In the first, 
\begin{align} \label{eq:mu->0 asymp}
     N,  m, n, p, \longrightarrow\infty,
        \qquad  n\mu\longrightarrow\lambda\in(0,\infty), \qquad \frac{m n}{p} 
\longrightarrow\gamma\in(0,\infty), 
    \qquad \frac{k}{N}\longrightarrow t\in(0,\infty).
\end{align}
In the second,
\begin{equation}\label{eq:uep asymp}
    N,m,n,p\longrightarrow\infty,
    \qquad n\mu\longrightarrow0,
    \qquad \frac{m}{p\mu}\longrightarrow\gamma\in(0,\infty),
    \qquad \frac{k}{N}\longrightarrow t\in(0,\infty).
\end{equation}
In the first regime, the dimensions of $\mathbb{X}$ grow proportionally; in the second, the number of loci grows faster than the number of sampled individuals. Both regimes exhibit spectral behavior distinct from that of the fixed-mutation regime studied in Section~\ref{sec:2.1}.

Since each individuals mutates with probability $\mu/N$ and the total population size is $N n$,
the expected number of mutation events per generation at a given locus  (corresponding to one column of $\mathbb X$)
is $n\mu$.  By Lemma \ref{lem:recursion} and Bernoulli's inequality,
\begin{align}
    \label{ff4z}  \frac{1}{mn} \E \|X(k)\|_1 = \frac{1}{n} {\bf 1}_n^\top \overline \pi(k) = \frac12\bigg(
        1-\bigg(1-\frac{2\mu}{N}\bigg)^k
    \bigg) \leq \frac{k\mu}{N} ,
\end{align}
 and
\begin{align}
0 \leq \max_{i \in [n]} \alpha_i(k) \leq \frac14 \bigg( 1 - \bigg( 1 - \frac{2\mu}{N}\bigg)^{2k} \bigg) \leq \frac{k \mu }{N} . \label{eq:alpha->0}
\end{align}
Consequently, the fraction of nonzero entries in $X(k)$ tends to zero in probability and 
$\nu_{\alpha(k)}\Rightarrow\delta_0$.
Moreover, the  Cauchy--Schwarz inequality  gives
\begin{align*}
    \frac1{n^2}
    \sum_{i,j=1}^n
        \left|
        \Cov\bigl(V_i(k),V_j(k)\bigr)
        \right|
    & \leq \max_{i \in [n]} \Var\big(V_i(k)\big)   \leq 
    \frac14\max_{i\in[n]}\alpha_i(k)
    \longrightarrow0,
\end{align*}
verifying \eqref{eq:Vassumption}.  Under \eqref{eq:mu->0 asymp}, Theorem \ref{thrm:MP-bulk} therefore yields the degenerate limit $\nu_{\mathbb S} \Rightarrow \delta_0$, almost surely. 
This conclusion
holds under \eqref{eq:uep asymp} as well. Indeed, it follows from Hoeffding's inequality and \eqref{ff4z}  that  $(mn)^{-1}\operatorname{tr} \mathbb S \rightarrow 0$, almost surely. 

A key ingredient in the proof Theorem~\ref{thrm:MP-bulk} is
Lemma~\ref{lem:quadratic-form-concentration}, which establishes
concentration of quadratic forms of  $X(k)-\E[X(k) \,|\, \pi(k-1)]$.
In particular, in the setting of
Theorem~\ref{thrm:MP-bulk},
 Lemma~\ref{lem:quadratic-form-concentration} and
\eqref{eq:xi-covariance} give 
\begin{align}
    \frac{1}{mn} \big\|X(k)-\E[X(k) \,|\, \pi(k-1)]\big\|_2^2
    -
    \frac1n\sum_{i=1}^n\alpha_i(k)
    \overset{\P}{\longrightarrow}0 . \label{15410272026}
\end{align}
Under either \eqref{eq:mu->0 asymp} or \eqref{eq:uep asymp},  both terms on the left-hand side of \eqref{15410272026} tend to zero, consistent with  $\nu_{\mathbb S} \Rightarrow \delta_0$. 
We will prove that, under \eqref{eq:mu->0 asymp}, 
\begin{align}
     \frac{1}{mn \mu} \big\|X(k)-\E[X(k) \,|\, \pi(k-1)]\big\|_2^2 \Rightarrow
    \Gamma\bigg( 2\lambda,\frac{t}{2\lambda} \bigg) ,  \label{eq:sfh81}
\end{align}
where the gamma distribution is parameterized by shape and scale. This suggests that $\mu^{-1} \mathbb{S}$ has a non-degenerate LSD, as the following theorem confirms.

\begin{theorem}\label{thrm:gamma-bulk}
Assume  \eqref{eq:mu->0 asymp},  $P$ is doubly stochastic, and
\begin{equation}\label{eq:gamma regime mig condition}
    \frac{1}{N}\|\Omega\|_2\longrightarrow0,
    \qquad
    -\lambda_2(\Omega+\Omega^\top)\longrightarrow\infty.
\end{equation}
Then, almost surely,
\[
    \nu_{\mu^{-1}\mathbb S}
    \Rightarrow
    \left(1-\frac1\gamma\right)\delta_0
    +\frac1\gamma\left[
        \Gamma\!\left(2\lambda,\frac{\gamma t}{2\lambda}\right)
        \boxtimes\nu_{1/\gamma}^{\mathrm{MP}}
    \right].
\]
\end{theorem}

As discussed in Section~\ref{sec:overview}, the limit in
Theorem~\ref{thrm:gamma-bulk} is a gamma-deformed Marchenko--Pastur law.
Next, we characterizes the LSD of $\mu^{-1} \mathbb{S}$ under \eqref{eq:uep asymp}:

\begin{theorem}\label{thrm:uep-bulk}
Assume \eqref{eq:uep asymp}, 
\eqref{eq:gamma regime mig condition}, and $P$ is doubly stochastic.
Then, $\nu_{\mu^{-1}\mathbb S}$ converges weakly in probability to the
probability measure on $[0,\infty)$ whose Stieltjes transform
$\overline s(z)$ is the unique solution in $\mathbb C^+$ of
\begin{equation}\label{eq:uep stieltjes}
    -\frac1{\overline s(z)}
    =z-\frac2\gamma\int_0^\infty
        \frac{e^{-2x/(\gamma t)}}{1+x\overline s(z)}\,dx,
    \qquad z\in\mathbb C^+.
\end{equation}
If $mn/\log p\to\infty$, the convergence holds almost surely.
\end{theorem}

In both vanishing-mutation regimes, 
the LSD of $\mu^{-1}\mathbb S$ has
unbounded support. Figure \ref{fig:vanishing-mutation-bulk} compares
the simulated spectra of $\mu^{-1}\mathbb S$ in these regimes
with the limiting densities predicted by Theorems~\ref{thrm:gamma-bulk}
and~\ref{thrm:uep-bulk} (computed using the Stieltjes inversion formula).

\section{Applications}\label{sec:examples}

\subsection{Two-Dimensional Grid} \label{sec:grid}

Consider a $d \times d$ grid of demes ($n=d^2$).
In this subsection, we index demes by their coordinates
$i=(i_1,i_2)\in\ [d]^2$, where $i_1$ and $i_2$
denote the north--south and east--west coordinates, respectively.
Migration occurs between neighboring demes at north--south
rate $\rho_1$ and east--west rate $\rho_2$:
\begin{equation}
    \omega_{ij} =
    \begin{cases}
        \rho_1 & j=i\pm(1,0),\\
        \rho_2 & j=i\pm(0,1),\\
        0 & \text{otherwise},
    \end{cases}
    \qquad i\ne j,
\end{equation}
and $\omega_{ii}=-\sum_{j\ne i}\omega_{ij}$.
This is the finite analog of the two-dimensional stepping-stone
model discussed in Section \ref{sec:related work}. 
We first state explicit expressions for the eigenvalues and
eigenvectors of $-\Omega$, which follow from \cite{strang1999discrete}. 

\begin{proposition}
\label{prop:grid-spectrum}
For integers $0\le a,b<d$, define
\begin{align}
    \kappa_{a,b}
    &\coloneqq
    4\rho_1\sin^2\!\left(\frac{\pi a}{2d}\right)
    +4\rho_2\sin^2\!\left(\frac{\pi b}{2d}\right),\\
    \varphi_{a,b}(i)
    &\coloneqq
    \frac{1}{d}\sqrt{(2-\mathbf1_{\{a=0\}})(2-\mathbf1_{\{b=0\}})}
    \cos\!\left(\frac{\pi a}{d}\Big(i_1-\frac12\Big)\right)
    \cos\!\left(\frac{\pi b}{d}\Big(i_2-\frac12\Big)\right).
    \label{eq:grid-eigenvectors}
\end{align}
Then $\{\varphi_{a,b}\}_{0\le a,b<d}$ is an orthonormal
eigenbasis of $-\Omega$, with
$-\Omega\varphi_{a,b}=\kappa_{a,b}\varphi_{a,b}$.
\end{proposition}

Let $0=\kappa_1\le\cdots\le\kappa_{d^2}$ denote the eigenvalues
in Proposition~\ref{prop:grid-spectrum}, in increasing order,
with corresponding eigenvectors
$\varphi_1,\ldots,\varphi_{d^2}$.
For $\mu>0$ and $t\in(0,\infty)$, let $\alpha \coloneqq (1+e^{-4\mu t})/4$ and define the following approximations
to the spiked eigenvalues $\theta_j=m\lambda_j(\widehat\Sigma(k))$:
\begin{align*}
    \vartheta_1    &\coloneqq \alpha+
    \frac{m}{16\mu} \bigl(1-(1+4\mu t)e^{-4\mu t}\bigr),\\  \vartheta_j
    &\coloneqq \alpha\left(1+\frac{m}{4\mu+2\kappa_j}\right)
    - \frac{m\mu e^{-4\mu t}(1-e^{-2\kappa_jt})}
         {2\kappa_j(4\mu+2\kappa_j)},
    \qquad j\in\{2,\ldots,d^2\}.
\end{align*}
Under the assumptions of Theorem~\ref{thrm:grid-outliers} below, 
$\theta_j=\vartheta_j+o(1+\vartheta_j)$ uniformly in $j \in [d^2]$.

\begin{theorem}
\label{thrm:grid-outliers}
For the two-dimensional grid described above, assume the following:
\begin{enumerate}
    \item The mutation rate $\mu>0$ is fixed,
    \begin{align}
        N,d,m,p&\longrightarrow\infty,
        &
        \frac{md^2}{p}&\longrightarrow\gamma\in(0,\infty),
        &
        \frac{k}{N}&\longrightarrow t\in(0,\infty),
         \nonumber 
    \end{align}
    and $\log(d) \log(p d^2)=o(d^2).$

    \item The migration rates satisfy
    \begin{align}
        \frac{\rho_1+\rho_2}{N}
        &\longrightarrow0,
        &
        \frac{\log^2(d) \log(p d^2)}
             {\min(\rho_1,\rho_2)}
        &\longrightarrow0.
    \nonumber    
    \end{align}

    \item There exist $r\in[d^2]$ and a constant
    $\varepsilon>0$ such that
    \begin{align}
        \vartheta_r
        &\geq
        \alpha(1+\sqrt\gamma)+\varepsilon,
        &
        \vartheta_{r+1}
        &\leq
        \alpha(1+\sqrt\gamma),
       \label{eq:grid-spike-separation}
    \end{align}
    where $\vartheta_{d^2+1}\coloneqq0$.
    \item Let $u_j$ denote the $j$-th eigenvector of $\mathbb{S}$. Suppose that $\mathcal J \subseteq[r]$ satisfies
\begin{align}
    \max_{j,\ell\in \mathcal J}
        \frac{|\vartheta_j-\vartheta_\ell|}
             {1+\vartheta_j}
    &\longrightarrow0,
    &
    \min_{\substack{j\in \mathcal J, \, 
        \ell\in[d^2]\setminus \mathcal J}}
        \frac{|\vartheta_j-\vartheta_\ell|}
             {1+\vartheta_j}
    &\geq\varepsilon
     \nonumber 
\end{align}
\end{enumerate}

\noindent Then, $\nu_{\mathbb S}
    \Rightarrow
    \delta_{\alpha}
        \boxtimes\mu_\gamma^{\operatorname{MP}}$ almost surely. The leading eigenvalues and eigenvectors of $\mathbb{S}$ satisfy
\begin{gather}
     \max_{j\in[r]}
    \frac{
        \bigl|\lambda_j(\mathbb S)
            -\psi_{\alpha,\gamma}(\vartheta_j)\bigr|
    }{1+\vartheta_j}
    \overset{\P}{\longrightarrow}0,
     \label{eq:grid-outlier-location}
    \qquad \qquad \qquad \lambda_{r+1}(\mathbb S) \overset{\P}{\longrightarrow} \alpha (1+\sqrt{\gamma})^2, \\
    \max_{j\in \mathcal J}
    \left|
        \frac1m\sum_{\ell\in \mathcal J}
            \big| \big \langle u_j, \varphi_\ell \otimes {\bf 1}_m \big\rangle\big|^2
        -c_{\alpha,\gamma}(\vartheta_j)
    \right|
    \overset{\P}{\longrightarrow}0.
    \label{eq:grid-eigenvector-overlap}
\end{gather}
\end{theorem}

\begin{remark}\label{rem:grid-comparison}
In the setting of Theorem \ref{thrm:grid-outliers}, suppose that 
\begin{align}
    \frac{\rho_1}{md^2}\longrightarrow \sigma_1>0,
    \qquad
    \frac{\rho_2}{md^2}\longrightarrow \sigma_2>0 . \label{eq:scaling remark grid}
\end{align}
Let $(a_j,b_j)_{j\geq 1}$ denote the pairs $(a,b)\in\mathbb Z_{\geq 0}^2$
ordered by nondecreasing $\sigma_1a^2+\sigma_2b^2$. Then,  $\vartheta_1\asymp m\to\infty$ and for each fixed $j\geq 2$,
\begin{align}
     \vartheta_j
    \longrightarrow
    \alpha\bigg(
        1+\frac1{2\pi^2(\sigma_1a_j^2+\sigma_2b_j^2)}
    \bigg). \label{eq:grid outlier limit}
\end{align}
See Lemma~\ref{lem:vartheta remark} in Section~\ref{sec:grid_proofs}.
\end{remark}

\begin{figure}[t]
    \centering
    \includegraphics[width=0.46\linewidth]{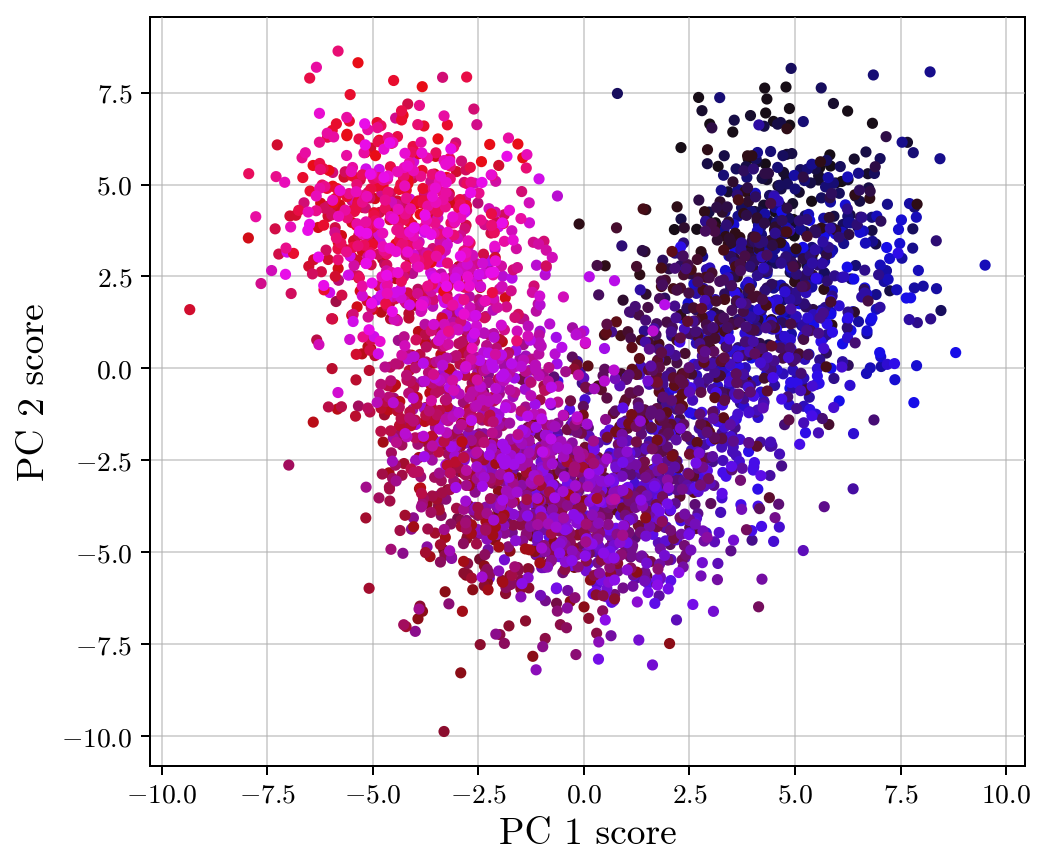}
    \hspace{.35cm}
    \includegraphics[width=0.46\linewidth]{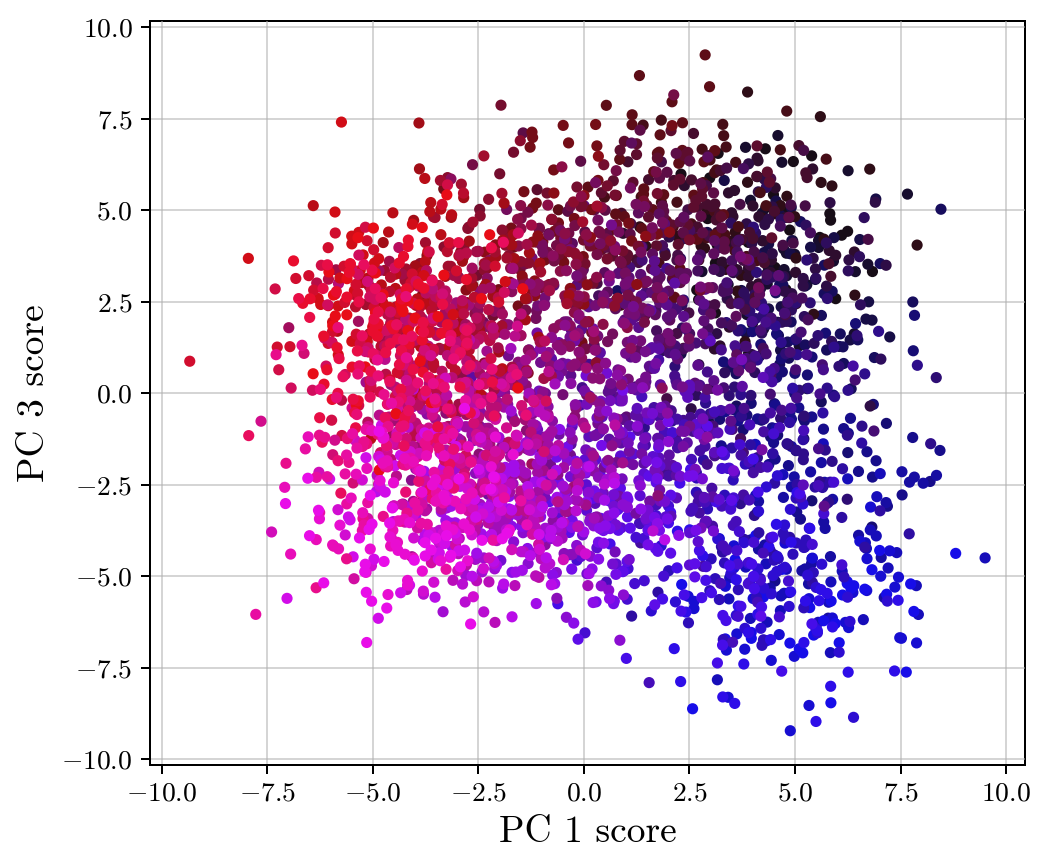}
    \caption{Same simulation settings as in
    Figure~\ref{fig:wf-grid-pca}, except that the north--south
    migration rate is reduced from $15$ to $5$, so that the
    ratio of east--west to north--south migration rates is $5$.
    {\bf Left.} PC~1 versus PC~2. Both PCs vary primarily along the
    north--south axis, producing an approximately parabolic
    pattern. {\bf Right.} PC~1 versus PC~3. The third PC captures
    east--west variation, and the relative geographic arrangement
    of the demes is approximately recovered.}
    \label{fig:wf-grid-pca2}
\end{figure}

 Remark~\ref{rem:grid-comparison} explains the behavior observed by
\cite{novembre2008interpreting} in simulations with unequal
north--south and east--west migration rates (their Figure~S6).
Suppose without loss of generality that $\sigma_1<\sigma_2$.
The first three pairs in the ordering of
Remark~\ref{rem:grid-comparison} are
\begin{align}
    \bigl((a_j,b_j)\bigr)_{j\in[3]}
    = \begin{dcases}
        (0,0),\ (1,0),\ (0,1)
        & 1<\frac{\sigma_2}{\sigma_1}<4,\\
        (0,0),\ (1,0),\ (2,0)
        & \frac{\sigma_2}{\sigma_1}>4.
    \end{dcases}
    \label{eq:grid 4}
\end{align}
Suppose further that
\[
    \min(\sigma_2,4\sigma_1)<\frac{1}{2\pi^2\sqrt{\gamma}}.
\]
Then, by \eqref{eq:grid-spike-separation}, after centering the
columns of $\mathbb X$, the spectrum of $\mathbb S$ contains
at least two outlier eigenvalues in either case.
In the first case of \eqref{eq:grid 4}, the leading two PCs
align with $\varphi_{1,0}$ and $\varphi_{0,1}$, respectively.
By Proposition~\ref{prop:grid-spectrum}, the former varies
monotonically with the north--south coordinate and the latter
with the east--west coordinate. Thus, the PC score plot
reproduces the geographic arrangement of the demes
(Figure~\ref{fig:wf-grid-pca}).
In the second case of \eqref{eq:grid 4}, the second PC instead
aligns with $\varphi_{2,0}$. Both $\varphi_{1,0}$ and
$\varphi_{2,0}$ depend only on the north--south coordinate. Moreover,  $\varphi_{2,0}$ is
a quadratic function of $\varphi_{1,0}$:
\[
    \varphi_{2,0}(i)
    = \frac{\sqrt{2}}{d}
    \cos\!\left(\frac{2\pi}{d}\Big(i_1-\frac12\Big)\right)
    = \frac{\sqrt{2}}{d}
    \left(d^2\varphi_{1,0}(i)^2-1\right).
\]
This explains the approximately parabolic pattern in Figure~\ref{fig:wf-grid-pca2}.
Thus, the leading PCs may correspond to outlier eigenvalues
and exhibit pronounced spatial structure without reproducing
the geographic arrangement of the demes.

\subsection{Migration on a kernel graph}\label{sec:random graph}

This section considers  
a spatial Wright--Fisher model on a kernel graph.  Let $x_1,\ldots,x_n$ denote the locations of the demes
in a compact set $\mathcal X\subseteq\mathbb R^2$.
For a continuous symmetric kernel
$w:\mathcal X\times\mathcal X\to(0,\infty)$ and $\rho_n>0$,
define the migration rates by
\begin{equation}\label{eq:kernel-migration}
    \omega_{ij}=\frac{\rho_n}{n}w(x_i,x_j) \quad\text{for } i \ne j,
    \qquad \sum_{j=1}^n\omega_{ij}=0 \quad\text{for each } i\in[n].
\end{equation}

The following corollary verifies the technical conditions of
Theorems~\ref{thrm:MP-bulk}--\ref{thrm:eigenvectors}.

\begin{corollary}\label{thrm:kernel-concentration}
Assume \eqref{eq:HDasymptotic} and let $\mu>0$ be fixed.
Suppose that
\[
    \frac{k}{N}\longrightarrow t\in(0,\infty],
    \qquad
    \rho_n=o(N),
    \qquad
    \log(n)\log(np)=o\bigl(\min(n,\rho_n)\bigr).
\]
Then,
\eqref{eq:Vassumption} and
\eqref{eq:migration-concentration-condition} are satisfied.
Consequently, by Theorem~\ref{thrm:migration-concentration},
\eqref{eq:jot7} and \eqref{eq:jot8} hold.
\end{corollary}

\begin{figure}[t]
    \centering
   \centering
    $\vcenter{\hbox{\includegraphics[width=0.45\linewidth]{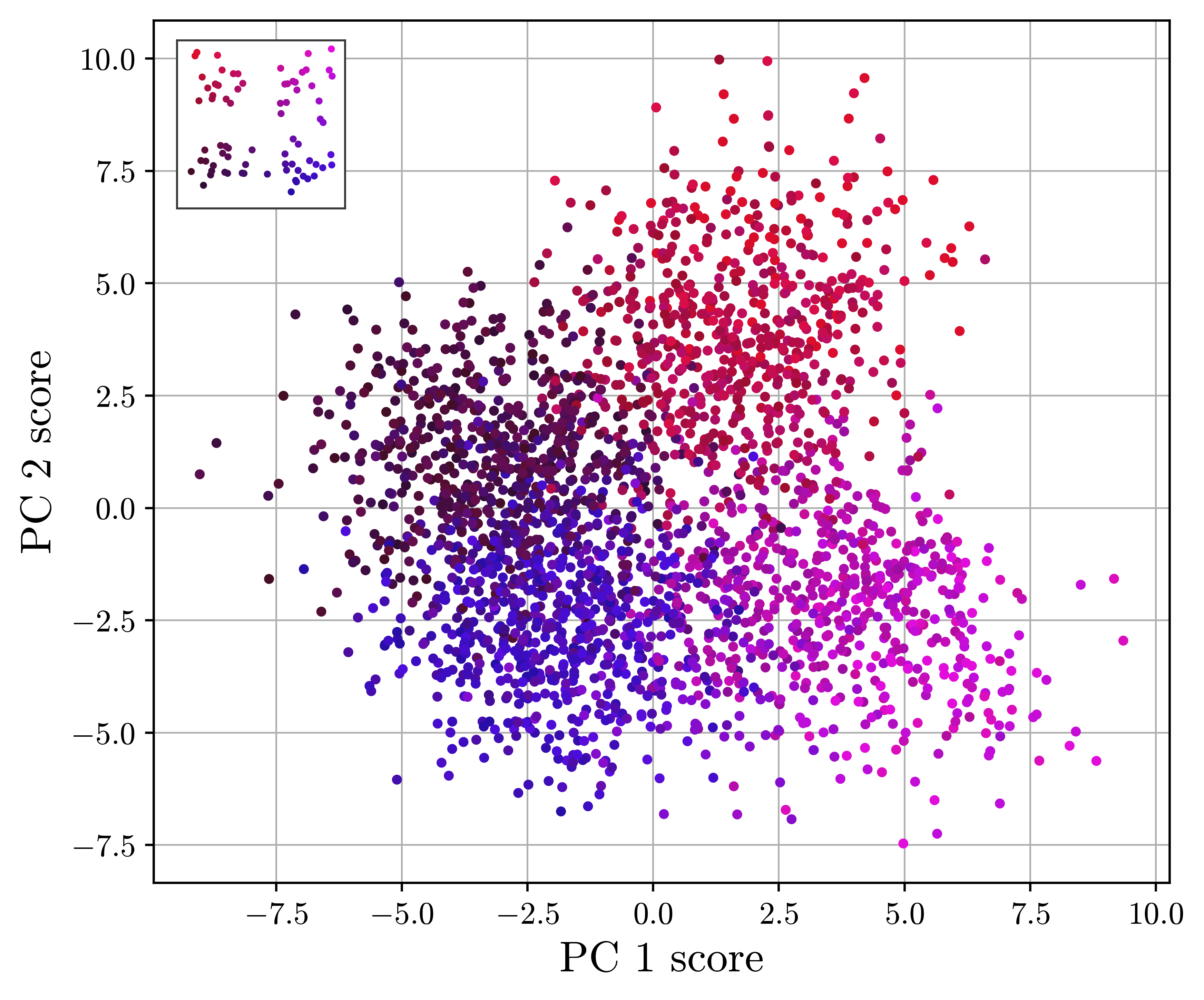}}}$
    \hfill
    $\vcenter{\hbox{\includegraphics[width=0.48\linewidth]{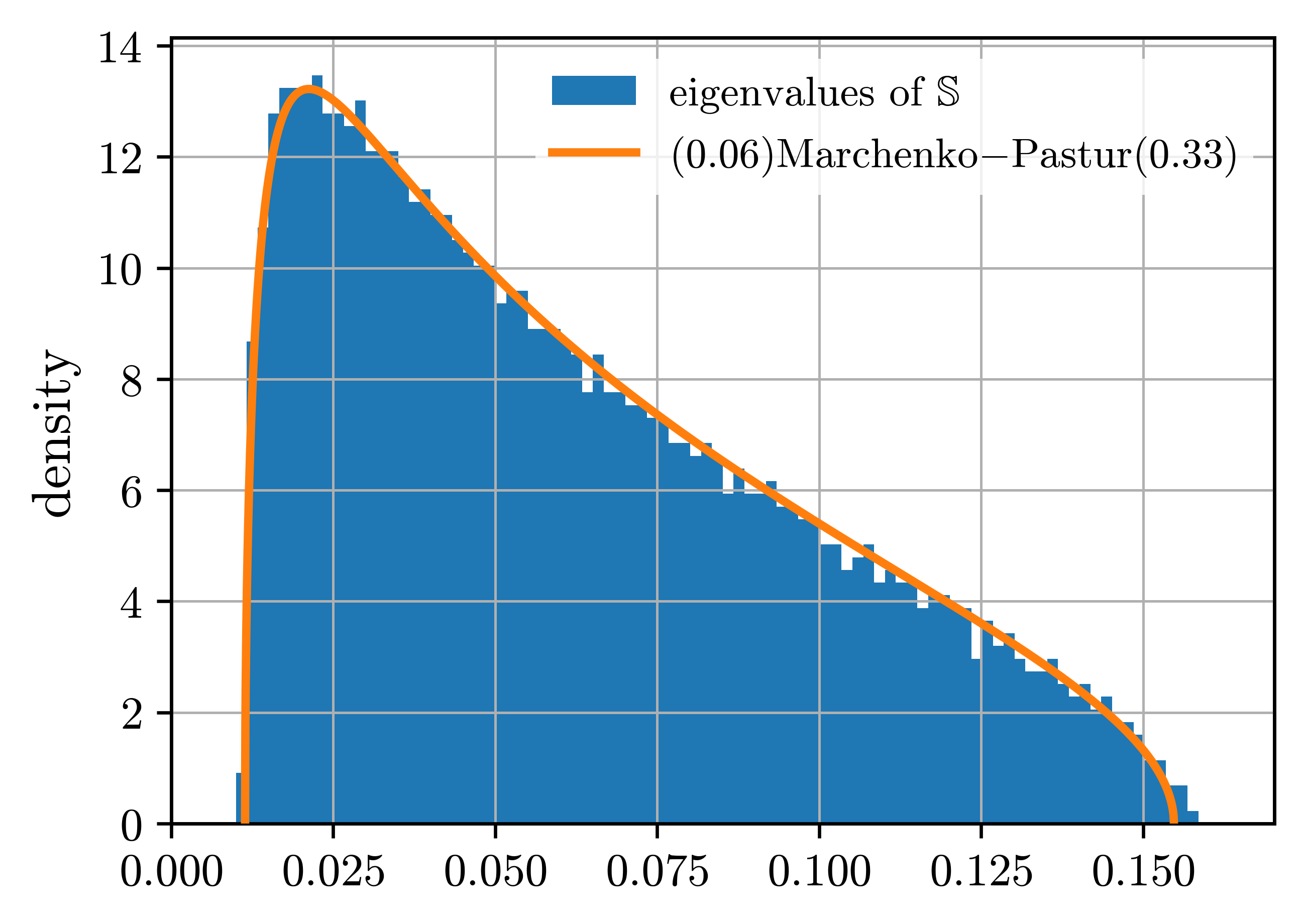}}}$   \caption{Wright--Fisher simulation with $n=75$ demes whose
    locations were drawn independently from a mixture of four
     Gaussian distributions. The remaining parameters
    are $N=1{,}250$, $p=8{,}000$, and $\mu=0.3$. We sampled
    $m=35$ individuals per deme at generation $k=300$.
    \textbf{Left.}  PC scores after centering and
    standardizing the columns. Colors indicate deme locations,
    shown in the inset.
    \textbf{Right.} Histogram of eigenvalues of $\mathbb S$, with the  scaled Marchenko--Pastur
    density overlaid. 
    }
    \label{fig:wf-kernel}
\end{figure}

As an example, we simulate the Wright--Fisher model with $n=75$
demes in four geographic clusters. We draw the deme locations
independently from an equally weighted mixture of four Gaussian
distributions with common covariance $0.01I_2$ and means
\[
    (0.25,0.25),\quad (0.25,0.75),\quad
    (0.75,0.25),\quad (0.75,0.75).
\]
In~\eqref{eq:kernel-migration}, we take $\rho_n=300$ and use the
Gaussian kernel $w(x,y)=\exp(-15\|x-y\|^2)$.
The left panel of Figure~\ref{fig:wf-kernel} shows that the four
geographic clusters are discernible in the PC score plot.
The right panel shows that the bulk of $\mathbb S$ closely follows
the scaled Marchenko--Pastur law. 

\section*{AI usage}
We used AI tools in this project, including for assistance with proofs. We take full responsibility for the contents of this paper.

\nocite{*}
\bibliographystyle{apalike} 
\bibliography{bibliography.bib}

\appendix

\section{Proofs for Sections \ref{sec:2.1} and \ref{sec:fixed mutation}}

For the proofs below, let 
\begin{equation}
    \xi(k)\coloneqq X(k)-q(\pi(k-1))\otimes\mathbf 1_m
\end{equation}
denote $X(k)$ centered by its conditional mean given
$\pi(k-1)$.
For each $\ell \in [p]$, define $\xi^{(\ell)}(k)$  from $X^{(\ell)}(k)$ and $\pi^{(\ell)}(k-1)$ analogously, so that
 $\xi^{(1)}(k),\ldots,\xi^{(p)}(k)$ are independent copies
of $\xi(k)$. Let $\Xi\in\mathbb R^{mn\times p}$ and
$\Pi\in\mathbb R^{n\times p}$ have $\ell$-th columns
$\xi^{(\ell)}(k)$ and $\eta^{(\ell)}(k)$, respectively.
By the definitions of $\xi(k)$ and $\eta(k)$, 
\begin{equation}\label{eq:signal-noise-decomposition}
    \mathbb X=H_{n,m}\Pi+\Xi.
\end{equation}

\begin{proof}[Proof of Lemma \ref{lem:recursion}]
Since $X_{i,j}(k) \,|\, \pi(k-1) \sim \mathrm{Bernoulli}(q_i(\pi(k-1)))$ and the entries of $X(k)$ are conditionally independent,
\begin{align}
    \mathbb E\big[\pi(k)\,\big|\,\pi(k-1)\big]
    &=   \E\big[\widehat\pi(k) \, \big| \, \pi(k-1)\big] = 
    q(\pi(k-1))
    =
    A\pi(k-1)+\frac{\mu}{N}{\bf 1}_{n} 
    \label{eq:129382hsdf}
\end{align}
and 
\begin{equation}
    \Cov\big(\pi(k) \, \big|\,\pi(k-1)\big)
    = \frac1N\operatorname{Diag}(V(k)),
    \qquad
    \Cov\big(\widehat\pi(k)\, \big|\,\pi(k-1)\big)
    = \frac1m\operatorname{Diag}(V(k)).
    \label{eq:129381hsdf}
\end{equation}
Therefore, 
\begin{equation}
    \overline\pi(k)
    = \E[q(\pi(k-1))]
    = A\overline\pi(k-1)+\frac{\mu}{N}\mathbf 1_n
    = q(\overline\pi(k-1)).
    \label{eq:129389hsdf}
\end{equation}
Since $\pi(0)=0$ and $A\mathbf 1_n=(1-2\mu/N)\mathbf 1_n$, the
explicit formula in \eqref{eq:pi recursion} follows  by induction.
As $q$ is affine, $ \Cov\bigl(q(\pi(k-1))\bigr)=A\Sigma(k-1)A^\top.$
Together with \eqref{eq:129389hsdf}, this proves \eqref{eq:alpha-recursion}:
\begin{align*}
    \alpha_i(k)
    &= \E\bigl[q_i(\pi(k-1))\big(1-q_i(\pi(k-1))\big)\bigr]\\
    &= \overline\pi_i(k)(1-\overline\pi_i(k))
       - \Var\bigl(q_i(\pi(k-1))\bigr)\\
    &= \overline\pi_i(k)(1-\overline\pi_i(k))
       - \bigl(A\Sigma(k-1)A^\top\bigr)_{ii} . 
\end{align*}
Finally, applying the law of total covariance to
\eqref{eq:129382hsdf} and \eqref{eq:129381hsdf}, and using
$\E[V(k)]=\alpha(k)$, gives \eqref{eq:covar-recursion} and
\eqref{eq:sample-frequency-covariance}. 
\end{proof}

\begin{proof}[Proof of Theorem~\ref{lem3}]
By the law of total covariance and the identities
\begin{align*}
&    \E\big[X(k) \, \big|\, \pi(k-1) \big] = H_{n,m} q(\pi(k-1)) , &\Cov\bigl(q(\pi(k-1))\bigr)=A\Sigma(k-1)A^\top , 
\end{align*}
we obtain
\begin{align}
    \Cov(X(k))
    &= H_{n,m}A\Sigma(k-1)A^\top H_{n,m}^\top
       + \bigoplus_{i\in [n]} \alpha_i(k)I_m  \label{jh12}
\end{align}
Since  $H_{n,m}\operatorname{Diag}(\alpha(k))H_{n,m}^\top = \bigoplus_{i \in [n]} \alpha_i(k)\mathbf 1_m\mathbf 1_m^\top$, \eqref{eq:thrm2} follows  from substitution of \eqref{eq:sample-frequency-covariance} into \eqref{jh12}.

Now, let $\widehat\Sigma(k)v_j=\lambda_j(\widehat\Sigma(k))v_j$. As $J_m {\bf 1}_m = 0$, 
\[
        \bigg(        \bigoplus_{i\in[n]}
        \alpha_i(k)
        J_m
        \bigg) ( v_j \otimes {\bf 1}_m)
        =
        0.
\] Using $H_{n,m}^\top H_{n,m}=mI_n$,
we obtain
\[
    \Cov(X(k))(v_j\otimes\mathbf 1_m)
    = H_{n,m}\widehat\Sigma(k)H_{n,m}^\top H_{n,m}v_j
    = m\lambda_j(\widehat\Sigma(k))(v_j\otimes\mathbf 1_m).
\]
Finally, for any \(i\in[n]\), let $v \in \mathbb{R}^{mn}$  be a nonzero vector supported on the $i$-th block of size $m$ whose entries sum to zero. Then, 
 $ H_{n,m}\widehat\Sigma(k)H_{n,m}^\top v=0$
and 
 \[
J_m v_{[m(i-1)+1:mi]} = v_{[m(i-1)+1:mi]}.
\]
Hence, \eqref{eq:thrm2} gives $ \Cov(X(k))v=\alpha_i(k)v$.
These $n$ subspaces have dimension $m-1$ each and are
orthogonal to one another and to the range of $H_{n,m}$. Since the
latter has dimension $n$, their dimensions sum to $mn$.
Thus, we have identified an eigenbasis of $\Cov(X(k))$, completing
the proof.
\end{proof}

\begin{lemma}\label{lem:bernoulli moment}
Conditional on $\pi(k-1)$, the coordinates of $\xi(k)$ are centered and independent, with
\begin{align}
    \Cov\bigl(\xi(k)\mid\pi(k-1)\bigr)
    &= \bigoplus_{i\in[n]}V_i(k)I_m,
    \label{eq:xi_cond}\\
    \Cov\bigl(\xi(k)\odot\xi(k)\mid\pi(k-1)\bigr)
    &= \bigoplus_{i\in[n]}V_i(k)\bigl(1-4V_i(k)\bigr)I_m.
    \label{eq:xi_square_cond}
\end{align}
\end{lemma}

\comment{\begin{proof}
By (\ref{eq:129383hsdf}) and  (\ref{eq:129384hsdf}),
\begin{align}
        \alpha_i(k)
        &= \frac{N}{N-1} \Big( \E[V_i(k)]  - \big( A \Sigma(k-1) A^\top \big)_{ii} - \sigma_{ii}(k)\Big) \nonumber \\
        &= 
        \mathbb E\left[
        q_i(\pi(k-1))\bigl(1-q_i(\pi(k-1))\bigr)
        \right]. \label{eq:j812hy7wfdsv123}
\end{align}
Since $q_i(\pi(k-1))\in[0,1]$,
\begin{align}
        0
        \leq
        q_i(\pi(k-1))\bigl(1-q_i(\pi(k-1))\bigr)
        \leq
        \frac14. \label{eq:j812hy7wfdsv124}
\end{align}
The claim follows from (\ref{eq:j812hy7wfdsv123}) and (\ref{eq:j812hy7wfdsv124}).
\end{proof}}

\begin{lemma} 
\label{lem:quadratic-form-concentration} 
For every deterministic, symmetric matrix $B = (b_{ij}) \in
        \mathbb R^{mn\times mn}$ with $\|B\|_2\leq1$,
\begin{align}
        & \frac{1}{m^2 n^2 }\mathbb E
        \Big|
        \xi(k)^\top B\xi(k)
        -
        \mathbb E\big[
        \xi(k)^\top B\xi(k)\big]
        \Big|^2
        \nonumber\\
        &\hspace{2cm}\leq
        \frac{1}{mn}
        +
        \frac{1}{n^2}
        \sum_{i,j\in[n]}
        \Big|
        \Cov\bigl(V_i(k),V_j(k)\bigr)
        \Big|. \nonumber
\end{align}
\end{lemma}

\begin{proof} By the law of total variance,
\begin{align}
  \mathbb E
        \Big|
        \xi(k)^\top B\xi(k)
        -
        \mathbb E\big[
        \xi(k)^\top B\xi(k)\big]
        \Big|^2 \leq &~ \E \left[  \Var\Big( \xi(k)^\top B \xi(k) \, \Big| \, \pi(k-1) \Big) \right] \nonumber \\ &~ + \Var\left(\E\left[
            \xi(k)^\top B\xi(k) \,\middle|\,\pi(k-1)\right]\right) . \label{bvcbb}
\end{align}
We bound the conditional variance using Lemma \ref{lem:bernoulli moment} and the symmetry of $B$:
\begin{align}
   \Var\Big( \xi(k)^\top B \xi(k) \, \Big| \, \pi(k-1) \Big)
         = &~ \sum_{i=1}^{mn} b_{ii}^2 \Var\big(\xi_i(k)^2 \, \big| \, \pi(k-1) \big) \nonumber \\
         &~ + 4 \sum_{i < j} b_{ij}^2  \E \big[\xi_i(k)^2 \, \big| \, \pi(k-1) \big] \E\big[\xi_j(k)^2 \, \big| \, \pi(k-1) \big] \nonumber \\
          = &~ \sum_{i=1}^{mn} b_{ii}^2 V_i(k)(1-4V_i(k)) + 4 \sum_{i < j} b_{ij}^2 V_i(k) V_j(k)  \nonumber \\
          \leq &~ \sum_{i=1}^{mn} \sum_{j=1}^{mn} b_{ij}^2 V_i(k)  - 4 \sum_{i=1}^{mn} b_{ii}^2 V_i(k)^2 \nonumber \\
    \leq &~  m\sum_{i=1}^n V_i(k) , \label{eq:conditional-QF-bound}
\end{align}
where the final inequality follows from the bound $e_i^\top B^2 e_i \leq 1$. Thus,
\begin{align}
    \E \left[  \Var\Big( \xi(k)^\top B \xi(k) \, \Big| \, \pi(k-1) \Big) \right] \leq m \sumin \alpha_i(k) \leq \frac{mn}{4} .     \label{eq:conditional-QF-variance}
\end{align}
Next, let $B^{(i)}$ denote the $i$-th $m\times m$ diagonal block of $B$. Then,
\begin{align}
    \E\Big[\xi(k)^\top B\xi(k) \, \Big| \, \pi(k-1)\Big]
    &= \sum_{i=1}^{mn} b_{ii}
        \E\big[\xi_i^2(k) \, \big| \, \pi(k-1)\big] = \sum_{i=1}^n V_i(k)\mathrm{tr} B^{(i)}.\nonumber
\end{align}
Since $\big|\hspace{.07em}\mathrm{tr}B^{(i)}\big|\leq m\|B\|_2$,
\begin{align}
    \Var\left(\E\left[
            \xi(k)^\top B\xi(k) \,\middle|\,\pi(k-1)\right]\right)
    &\leq m^2\sum_{i,j=1}^n
        \Big|\Cov\bigl(V_i(k),V_j(k)\bigr)\Big|.
    \label{eq:conditional-mean-QF-bound}
\end{align}
Combining \eqref{bvcbb}--\eqref{eq:conditional-mean-QF-bound} yields the desired result.
\end{proof}

\begin{lemma} \label{lem:within-deme-reduction} 
The sample covariance matrix $\mathbb S$ satisfies
\begin{align} \operatorname{rank}\big( \mathbb S - p^{-1} \Xi\Xi^\top \big) \leq 2n.  \nonumber \end{align} 
\end{lemma} 

\begin{proof} 
By \eqref{eq:signal-noise-decomposition}, 
\begin{align} \mathbb X\mathbb X^\top-\Xi\Xi^\top = H_{n,m}\Pi\mathbb X^\top + \Xi\Pi^\top H_{n,m}^\top. \label{eq:dth7fy23}
\end{align} 
The claim follows from (\ref{eq:dth7fy23}) and $\operatorname{rank}(H_{n,m})=n$,  since the rank of a matrix product is bounded by the rank of each factor.
\end{proof}

\begin{proof}[Proof of Theorem~\ref{thrm:MP-bulk}] Taking the expectation of \eqref{eq:xi_cond} gives
\begin{align}
\Cov\bigl(\xi(k)\bigr) = \bigoplus_{i\in[n]}\alpha_i(k)I_m. \label{eq:xi-covariance} 
\end{align} 
The ESD of $\Cov(\xi(k))$ is therefore $\nu_{\alpha(k)}$, which converges weakly to $\nu_\alpha$.  
By Lemma~\ref{lem:quadratic-form-concentration}, \eqref{eq:HDasymptotic}, and \eqref{eq:Vassumption}, for any sequence of deterministic, symmetric matrices $B$,  
\[
\frac1{m^2n^2} \E\left| \xi(k)^\top B\xi(k) - \mathrm{tr}\left( B\Cov\bigl(\xi(k)\bigr) \right) \right|^2 \longrightarrow0 ,
\] 
provided that $\sup \|B\|_2 < \infty$.
Since the columns of $\Xi$ are independent copies of $\xi(k)$,
Theorem~1.1 of \cite{BaiZhou} implies that the ESD of
$p^{-1}\Xi\Xi^\top$ converges weakly almost surely to
$\nu_\alpha\boxtimes\mu_\gamma^{\operatorname{MP}}$.
By Lemma~\ref{lem:within-deme-reduction}, the LSD of $\mathbb S$ is identical, completing the proof.
 \end{proof}

\begin{lemma}
\label{lem:no-noise-outliers}
Under the assumptions of Theorem \ref{thrm:outliers},
\begin{align} \frac{1}{p}\lambda_{1}\big(\Xi\Xi^\top\big) \overset{\P}{\longrightarrow}   \alpha(1+\sqrt{\gamma})^2. \nonumber
\end{align} 
\end{lemma}

\begin{proof}
Let $\cF_{k-1}$ denote the sigma algebra generated by  deme frequencies at generation  $k-1$: 
\begin{align} \mathcal F_{k-1} \coloneqq \sigma\left( \pi^{(1)}(k-1),\ldots,\pi^{(p)}(k-1) \right). \label{eq:F_k-1def}
\end{align}
Conditional on $\mathcal F_{k-1}$, the entries of $\Xi$ are independent,
centered, and bounded in absolute value by one. Applying 
Corollary~2.17 of \cite{brailovskaya2024universality} conditional on $\cF_{k-1}$ gives, for $t\geq 1$,
\begin{align}
    \P \Big( \|\Xi\|_2 \geq \sigma_{\mathrm{row}} + \sigma_{\mathrm{col}} + b(t) \, \Big| \, \cF_{k-1} \Big) \leq 4\big(mn + p\big)e^{-t} , 
\end{align}
where $\sigma_{\mathrm{row}}^2$ and $\sigma_{\mathrm{col}}^2$ are the maximum row and column sums, respectively, of the matrix of entrywise conditional variances of $\Xi$: \comment{$ \sigma_{\mathrm{row}}^2
         \coloneqq
        \big\|
        \mathbb E\big[
        \Xi\Xi^\top
        \,\big|\,
        \mathcal F_{k-1}
        \big]
        \big\|_2 $, $\sigma_{\mathrm{col}}^2
 \coloneqq
        \big\|
        \mathbb E\big[
        \Xi^\top\Xi
        \,\big|\,  \mathcal F_{k-1}
        \big]
        \big\|_2 $, }
\begin{align*}  &  \sigma_{\mathrm{row}}^2 \coloneqq \big\|\mathbb E\big[  \Xi\Xi^\top
        \,\big|\,
        \mathcal F_{k-1}
        \big]\big\|_2 =  
 \max_{i \in [n]} \sum_{\ell=1}^p V_i^{(\ell)}(k)  , 
\\  & \sigma_{\mathrm{col}}^2 \coloneqq \big\|\mathbb E\big[  \Xi^\top \Xi
        \,\big|\,
        \mathcal F_{k-1}
        \big]\big\|_2 = \max_{\ell \in [p]}  m\sum_{i=1}^nV_i^{(\ell)}(k) .
\end{align*}
The error term $b(t)$ is given by
  \begin{align*}
    b(t) \coloneqq &~ C\Big( \log^{3/4} \hspace{-.15em}\big(mn+p\big) \big(\sigma^2_{\mathrm{row}} + \sigma^2_{\mathrm{col}}\big)^{1/4} +  t^{2/3}  \big(\sigma^2_{\mathrm{row}} + \sigma^2_{\mathrm{col}}\big)^{1/3}  + t \Big) ,
\end{align*}
where  $C > 0$ is an absolute constant. 
Assumption (\ref{cond:Delta_V}) implies
\begin{align} &
          \left|
        \frac{\sigma_{\mathrm{row}}^2}{p}-\alpha
        \right|
        +
        \left|
        \frac{\sigma_{\mathrm{col}}^2}{mn}-\alpha
        \right|
        \leq
        \Delta_V \xrightarrow[]{\, \P \,} 0 . \nonumber  
\end{align}
Thus, by (\ref{eq:HDasymptotic}), 
\begin{align}
     &        \frac{1}{\sqrt{p}}\big(\sigma_{\mathrm{row}} + \sigma_{\mathrm{col}} \big)
        \overset{\P}{\longrightarrow}
        \sqrt{\alpha}\bigl(1+\sqrt{\gamma}\bigr). \label{eq:juad7htwf}
\end{align}

Since $V_i^{(\ell)}(k)\leq1/4$, 
$\sigma_{\mathrm{row}}^2+\sigma_{\mathrm{col}}^2\leq(mn+p)/4$.
Setting $t=3\log(mn+p)$, we have
\begin{align}
  \frac{b(t)}{\sqrt p} \lesssim
        \frac{\log^{3/4}p}{p^{1/4}}
        +
        \frac{\log^{2/3}p}{p^{1/6}}
        +
        \frac{\log p}{p^{1/2}}
        {\longrightarrow}0 .  \label{gf6721bsd12}
\end{align}
Thus, for any fixed $\varepsilon > 0$,
\begin{align}
\P\Big( p^{-1/2} \|\Xi\|_2 \geq \sqrt{\alpha}(1+\sqrt{\gamma}) + \varepsilon \Big) \longrightarrow 0 
. \label{eq:max_eig_prob_bound}
\end{align}
For the lower bound, the proof of Theorem~\ref{thrm:MP-bulk} gives
almost-sure weak convergence of the ESD of $p^{-1}\Xi\Xi^\top$ to
the Marchenko--Pastur law with aspect ratio $\gamma$, scaled by
$\alpha$. Since every neighborhood of its upper edge
$\alpha(1+\sqrt\gamma)^2$ has positive limiting mass, 
\begin{align}
   \P\Big( p^{-1/2} \|\Xi\|_2 \leq \sqrt{\alpha}(1+\sqrt{\gamma}) - \varepsilon \Big) \longrightarrow 0 .  \label{gf6721bsd121}
\end{align}
Combining (\ref{eq:max_eig_prob_bound}) and (\ref{gf6721bsd121}) completes the proof.
\end{proof}

\begin{lemma} \label{lem:theta tilde}
In the setting of Theorems \ref{thrm:outliers} and \ref{thrm:eigenvectors}, define
 \begin{align*}
        \widetilde\theta_j
        \coloneqq        \frac{m}{p} \lambda_j\big(
        \Pi\Pi^\top
        \big) + \alpha, \qquad j\in[n] ,
\end{align*}
and let $\widetilde v_j$ denote the $j$-th unit-norm eigenvector of $\Pi\Pi^\top$.
Then,
\begin{align}
  &\max_{j \in [r]} \frac{|\theta_j - \widetilde{\theta}_j|}{1 + \theta_j}
  \overset{\P}{\longrightarrow} 0, \label{eq:signal-eigenvalue-concentration} \\
  &\min_{j \in \mathcal{J}} \bigl|\langle v_j, \widetilde{v}_j \rangle\bigr|^2
  \overset{\P}{\longrightarrow} 1. \label{eq:eigenvector-alignment}
\end{align}
\end{lemma}

\begin{proof}[Proof of Lemma \ref{lem:theta tilde}, \eqref{eq:signal-eigenvalue-concentration}]  
By \eqref{eq:sample-frequency-covariance} and Weyl's inequality,
\begin{align}
    \Big|\theta_j - m \lambda_j\big(A \Sigma(k-1)A^\top\big) - \alpha \Big| \leq \max_{i \in [n]} | \alpha_i(k) -\alpha | , \qquad j \in [n]. 
\end{align}
The uniform boundedness of $\Delta_V$,  (\ref{cond:Delta_V}), and $\alpha_i(k) = \E [V_i(k)]$ imply
\begin{align}
    \max_{i\in[n]}|\alpha_i(k)-\alpha|
    &\leq
    \E\bigg[
    \max_{i\in[n]}
    \bigg|
    \frac1p\sum_{\ell=1}^p V_i^{(\ell)}(k)-\alpha
    \bigg|
    \bigg]
    \leq \E[\Delta_V]
    \longrightarrow0 .  \label{eq:alpha->02}
\end{align}
Therefore, using the triangle inequality, it suffices to prove that
\begin{align}
\max_{j \in [r]} \frac{m }{1 + \theta_j} \Big| \lambda_j\big(p^{-1} \Pi \Pi^\top \big) - \lambda_j \big(A \Sigma(k-1)A^\top\big) \Big|  \overset{\P}{\longrightarrow} 0 . \label{eq:w8h7fe1}
\end{align}
 By definition of $\eta(k)$ and \eqref{eq:129389hsdf},
$\eta(k)=A(\pi(k-1)-\overline\pi(k-1))$. Since the columns of $\Pi$
are independent copies of $\eta(k)$,
\begin{equation}\label{ksdc1275321}
    \frac1p\E\big[\Pi\Pi^\top\big]
    = \E\big[\eta(k)\eta(k)^\top\big]
    = A\Sigma(k-1)A^\top.
\end{equation}

The proof of \eqref{eq:w8h7fe1} proceeds in three steps:
(1) truncate the columns
of $\Pi$; (2) show that the eigenvalues of the resulting sample
covariance matrix concentrate around those of its expectation;
and (3) show that the change in expectation induced by truncation is negligible.

Assumption (\ref{cond:Delta_Pi}) implies the existence of a deterministic 
sequence $L>0$ with respect to (\ref{asymptotic_seq})  such that
\begin{align}
        \P\left(
        \max_{\ell\in[p]}\big\|\eta^{(\ell)}(k)\big\|_2^2>L
        \right)
        &\longrightarrow0,
        &
        \frac{L\log(2n)}
        {n(1+\theta_r)}
        &\longrightarrow0.
        \label{eq:signal-truncation-choice}
\end{align}
Let $E_L^{(\ell)}\coloneqq\big\{\big\|\eta^{(\ell)}(k)\big\|_2^2\leq L\big\}$ and define
\begin{align}
     M_L
        \coloneqq
        \frac{m}{p}\sum_{\ell=1}^p
        \eta^{(\ell)}(k)\eta^{(\ell)}(k)^\top
        \mathrm{I}\big(E_L^{(\ell)}\big). \label{eq:Mdef}
\end{align}
The terms of $M_L$ are independent, positive semidefinite, and have operator
norm at most $mL/p$. Moreover, by \eqref{eq:signal-truncation-choice},
\begin{align}
    \P\left(M_L = \frac{m}{p}\Pi\Pi^\top\right) \longrightarrow 1  .\label{eq:MLPi}
\end{align}

Fix $j\in[n]$. If $\lambda_j(\E M_L)=0$, then
$\lambda_j(M_L)=0$ almost surely, since $M_L$ is positive semidefinite.
If $\lambda_j(\E M_L) > 0$, Theorem 4.1 in \cite{gittens2011tail} gives, for all  $\varepsilon \geq 0$,
\begin{align*}
        &\P\Big(
        \lambda_j( M_L) \geq (1+\varepsilon)\lambda_j(\E M_L)
        \Big)\leq
        n
        \exp\left(  -\big( (1+\varepsilon)\log(1+\varepsilon) - \varepsilon\big) \cdot
 \frac{p \lambda_j(\E M_L)}{mL}
        \right) .
\end{align*}
Using the inequality 
\[
(1+\varepsilon)\log(1+\varepsilon) - \varepsilon \geq \frac{\varepsilon^2}{2(1+\varepsilon/3)} , \qquad \varepsilon \geq 0
\]
(see the proof of Theorem 5.1 in \cite{gittens2011tail}), we obtain
\begin{align}
        &\P\Big(
        \lambda_j( M_L) - \lambda_j(\E M_L) \geq \varepsilon
        \Big)\leq
        n
        \exp\left( -
 \frac{p \varepsilon^2 }{2mL(\lambda_j(\E M_L) + \varepsilon/3)}
        \right) . \label{eq123cwfvj8a}
\end{align}
Similarly, for all $\varepsilon \in [0,1),$
\begin{align*}
        &\P\Big(
        \lambda_j( M_L) \leq (1 - \varepsilon)\lambda_j(\E M_L)
        \Big)\leq
        n
        \exp\left(  -\big( \varepsilon +  (1-\varepsilon)\log(1-\varepsilon)\big) \cdot
 \frac{p \lambda_j(\E M_L)}{mL}
        \right) .
\end{align*}
Using the inequality
\[
-\big( \varepsilon +  (1-\varepsilon)\log(1-\varepsilon)\big) \geq \frac{\varepsilon^2}{2} ,  \qquad \varepsilon \in [0,1), 
\]
we obtain
\begin{align}
        &\P\Big(
        \lambda_j( M_L)  - \lambda_j(\E M_L) \leq -\varepsilon
        \Big)\leq
        n
        \exp\left(  -
 \frac{p  \varepsilon^2}{2mL \lambda_j(\E M_L)}
        \right)  \label{eq123cwfvj8a2}
\end{align}
for all $\varepsilon \in [0, \lambda_j(\E M_L))$. Moreover,  (\ref{eq123cwfvj8a2}) holds for $\varepsilon = \lambda_j(\E M_L)$ by continuity and is trivially true for $\varepsilon > \lambda_j(\E M_L)$ as
 $M_L\succeq0$.

By (\ref{eq:sample-frequency-covariance}) and (\ref{ksdc1275321}), $ \E M_L
        \preceq
        m\widehat\Sigma(k),$
so $\lambda_j(\E M_L)\leq\theta_j$.
Combining (\ref{eq123cwfvj8a}) and (\ref{eq123cwfvj8a2}),
\begin{align}
    \P\bigg(
        \frac{\big|\lambda_j( M_L)  - \lambda_j(\E M_L) \big|}{1 + \theta_j} \geq \varepsilon
        \bigg)\leq
        2  n
        \exp\left(  - \frac{\varepsilon^2}{2(1+\varepsilon/3)} \cdot \frac{p(1+\theta_j)}{mL}
        \right) 
\end{align}
for all $\varepsilon \geq 0 $. Since $\theta_j\geq\theta_r$ for $j\in[r]$, a union bound yields
\begin{align}
        &\P\left(
        \max_{j\in[r]}
        \frac{|\lambda_j(M_L)-\lambda_j(\E M_L)|}
        {1+\theta_j}
        >\varepsilon
        \right)
        \leq
        2rn
        \exp\left(
        -\frac{\varepsilon^2}{2(1+\varepsilon/3)} \cdot
        \frac{p(1+\theta_r)}{mL}
        \right)
        .
        \label{eq:truncated-relative-concentration}
\end{align}
For any fixed $\varepsilon > 0$, since $r \leq n$, (\ref{eq:signal-truncation-choice}) implies the right-hand side of (\ref{eq:truncated-relative-concentration}) tends to zero. Indeed,
\[
        \frac{p(1+\theta_r)}
        {mL\log(2n)}
        =
        \frac{n(1+\theta_r)}
        {(\gamma + o(1)) L\log(2n)}
        \longrightarrow\infty.
\]

It remains to bound the effect of truncation on the eigenvalues of $mA\Sigma(k-1)A^\top$.
By independence of the columns of $\Pi$ and (\ref{eq:signal-truncation-choice}),
\begin{gather*}
        \P\big(E_L^{(1)}\big)^p
        =
        \P\bigg(\bigcap_{\ell=1}^pE_L^{(\ell)}\bigg) = 1 -  \P\left(
        \max_{\ell\in[p]}\big\|\eta^{(\ell)}(k)\big\|_2^2>L
        \right)
        \longrightarrow1, 
\end{gather*}
Using the inequality $1 - x \leq - \log x$ for $x \in (0,1]$, this implies 
\[   p\,\P\bigl(\big(E_L^{(1)}\big)^c\bigr)
        \leq
        -\log\bigl(\P\big(E_L^{(1)}\big)^p\bigr)
        \longrightarrow0.\]
Since $\big\|\eta^{(1)}(k)\big\|_2^2\leq n$, \eqref{ksdc1275321} yields
\begin{align}
        \left\|
        mA\Sigma(k-1)A^\top-\E M_L
        \right\|_2
        & \leq
        m\E\Big[
        \big\|\eta^{(1)}(k)\big\|_2^2 \hspace{.1em} \mathrm{I}\big(\big(E_L^{(1)}\big)^c\big)
        \Big]
        \nonumber\\
        &\leq
        mn\,\P\bigl(\big(E_L^{(1)}\big)^c\bigr)
        =
        (\gamma +o(1)) \hspace{.1em} p\,\P\bigl(\big(E_L^{(1)}\big)^c\bigr)
        \longrightarrow0.
        \label{eq:signal-truncation-bias}
\end{align}
From Weyl's inequality and (\ref{eq:signal-truncation-bias}), we obtain
\begin{align}
    \max_{j\in[r]}
        \frac{
        1
        }{1+\theta_j} \left|
        \lambda_j(\E M_L)
        -
        m\lambda_j\bigl(A\Sigma(k-1)A^\top\bigr)
        \right|    \longrightarrow0. \label{qdh87dv}
\end{align}
Combining \eqref{eq:MLPi},
(\ref{eq:truncated-relative-concentration}), and (\ref{qdh87dv}) yields
 (\ref{eq:w8h7fe1}), completing the proof.
\end{proof}

\begin{proof}[Proof of Lemma \ref{lem:theta tilde}, \eqref{eq:eigenvector-alignment}] 
Let $M_L$ be as in \eqref{eq:Mdef}. On the event in \eqref{eq:MLPi}, 
\begin{align}
    \left(\frac{m}{p} \Pi \Pi^\top + (\alpha - \theta_j)I_n\right) v_j = (M_L - \E M_L)v_j + \big( \E M_L + \alpha I_n - m \widehat \Sigma(k)\big) v_j .  \label{1r3y98h}
\end{align}
By independence of the columns
of $\Pi$,
\begin{align*}
    \E\big\|(M_L-\E M_L)v_j\big\|_2^2
    &\leq \frac{m^2}{p^2}\sum_{\ell=1}^p
    v_j^\top \E\left[
        \big(\eta^{(\ell)}(k)\eta^{(\ell)}(k)^\top\big)^2
        \hspace{.1em} \mathrm{I} \big(E_L^{(\ell)}\big)
    \right]v_j \\
    &\leq \frac{mL}{p} \E \big( v_j^\top M_L v_j \big)
    \leq \frac{mL}{p}\,\theta_j.
\end{align*}
The second inequality follows from $\big\|\eta^{(\ell)}(k)\big\|_2^2 \leq L$ on
$E_L^{(\ell)}$, and the final inequality follows from
$\E M_L\preceq m\widehat\Sigma(k)$.
By \eqref{eq:population-eigenvector-separation},
$1+\theta_{j'}\geq(1+\varepsilon)(1+\theta_j)$ for
$j,j'\in\mathcal J$ with $j'<j$. Since $\theta_j\geq\theta_r$
for $j\in\mathcal J$, we obtain
\begin{align}
        \E \left[ \max_{j\in\mathcal J}
    \frac{\big\|(M_L-\E M_L)v_j\big\|_2^2}{(1+\theta_j)^2} \right]
    & \leq \frac{mL}{p}\sum_{j\in\mathcal J}\frac{1}{1+\theta_j} \nonumber \\
    &
     \leq \frac{mL}{p(1+\theta_r)}
          \sum_{j=0}^{\infty}\frac{1}{(1+\varepsilon)^j}
    \longrightarrow 0,
\end{align}
where the limit follows from \eqref{eq:HDasymptotic} and
\eqref{eq:signal-truncation-choice}.
Furthermore, by \eqref{eq:sample-frequency-covariance}, 
\eqref{eq:alpha->02}, and \eqref{eq:signal-truncation-bias},
\begin{align}
    \big\|\E M_L+\alpha I_n-m\widehat\Sigma(k)\big\|_2 \longrightarrow 0. \label{qdh87dv1}
\end{align}
Combining \eqref{1r3y98h}--\eqref{qdh87dv1} with Markov's inequality, we obtain
\begin{equation}\label{eq:signal-eigenvector-residual}
    \max_{j\in\mathcal J}
    \frac{1}{1+\theta_j} \left\|\left(\frac{m}{p} \Pi \Pi^\top + (\alpha - \theta_j)I_n\right) v_j\right\|_2
    \overset{\P}{\longrightarrow}0.
\end{equation}

By \eqref{eq:population-eigenvector-separation} and \eqref{eq:signal-eigenvalue-concentration}, with probability tending to one,
\[
 \min_{j \in \mathcal J} \min_{\ell \in [n], \, \ell\ne j} \frac{|\theta_j -\widetilde\theta_\ell|}{1+\theta_j}
\geq \frac{\varepsilon}{2} . 
\]
On this event, for each $j \in \mathcal{J}$,
\begin{align}
    \left\|\left(\frac{m}{p}\Pi\Pi^\top+\alpha I_n-\theta_j I_n\right)v_j
    \right\|_2^2 
    &=\sum_{\ell=1}^n(\theta_j - \widetilde\theta_\ell)^2
      |\langle v_j, \widetilde v_\ell\rangle|^2 \nonumber \\
    &\geq \frac{\varepsilon^2}{4}(1+\theta_j)^2
      \bigl(1-|\langle v_j,  \widetilde v_j\rangle|^2\bigr). \label{qh7y8wdcx1}
\end{align}
The result follows from \eqref{eq:signal-eigenvector-residual} and \eqref{qh7y8wdcx1}.
\end{proof}

The Stieltjes transforms of $Q\coloneqq p^{-1} \Xi \Xi^\top$ and $\widetilde Q\coloneqq p^{-1} \Xi^\top \Xi$ are defined as
\begin{align*}
    & R(z)
        \coloneqq
        \bigl(Q-zI_{mn}\bigr)^{-1},
       &&
        \widetilde R(z)
        \coloneqq
        \bigl(\widetilde Q - zI_p\bigr)^{-1}.
\end{align*}
Let $ m_{\alpha,\gamma}(z)$ denote the Stieltjes transform of $\delta_{\alpha} \boxtimes \nu_{ \gamma}^{MP}$:
\begin{align}
        m_{\alpha,\gamma}(z)
        &\coloneqq
        \int\frac1{\alpha \lambda-z}\,
        d\nu_{\gamma}^{\operatorname{MP}}(\lambda) \nonumber \\
        &=-
        \frac{
        z+\alpha(\gamma-1)
        -
        \sqrt{
        \bigl(z-\alpha(1+ \gamma)\bigr)^2
        -4\alpha^2 \gamma
        }
        }{
        2 \hspace{.1em}\alpha     \hspace{.1em}  \gamma z 
        }. \label{eq:MP_stj}
\end{align}
The corresponding companion transform is
\begin{align}
        \widetilde m_{\alpha, \gamma}(z)
        \coloneqq
         \gamma \hspace{.1em}
        m_{\alpha, \gamma}(z) - \frac{1- \gamma}{z}.  \label{eq:MP_stj_comp}
\end{align}
These equations yield the following identity:
\begin{align}
z  m_{\alpha, \gamma}(z) \big(1 + \alpha \hspace{.1em} \widetilde m_{\alpha, \gamma}(z)\big)  = z m_{\alpha, \gamma}(z) + \alpha   \hspace{.1em}   \gamma   \hspace{.1em} z m_{\alpha, \gamma}(z)^2 - \alpha (1 -   \gamma) m_{\alpha, \gamma}(z) = -1 .  \label{eq:MP_stj2}
\end{align}
Let $\lambda_+$ denote the upper edge of the support of $\delta_{\alpha} \boxtimes \nu_{  \gamma}^{MP}$: \[\lambda_+ \coloneqq \alpha (1+\sqrt{  \gamma} )^2 .\]

\begin{lemma}
\label{lem:resolvent-quadratic-forms}
Adopt the assumptions of Theorem~\ref{thrm:outliers}. Let $U \in \mathbb{R}^{mn \times n}$ and $W \in \mathbb{R}^{p \times n}$ 
be \(\mathcal F_{k-1}\)-measurable matrices satisfying
\[
        U^\top U=W^\top W=I_{n} .
\]
Then, for any fixed \(\varepsilon >0\),
\begin{align}
        &\sup_{
        z\geq
        \lambda_++\varepsilon 
        }
        (1+z)
        \left\|
        U^\top\nts   R(z)U
        -
        m_{\alpha, \gamma}(z)I_{n}
        \right\|_2
        \overset{\P}{\longrightarrow}0,
        \label{eq:left-compressed-resolvent}\\
        &\sup_{
        z\geq
        \lambda_++\varepsilon 
        }
        (1+z)
        \Big\|
        W^\top \nts  \widetilde R(z)W
        -
        \widetilde m_{\alpha, \gamma}(z)I_{n}
        \Big\|_2
        \overset{\P}{\longrightarrow}0,
        \label{eq:right-compressed-resolvent}\\
        &\sup_{
        z\geq
        \lambda_++\varepsilon 
        }
        \frac{1+z}{\sqrt{p}}
        \big\|
        U^\top \nts R(z) \Xi W
        \big\|_2
        \overset{\P}{\longrightarrow}0.
        \label{eq:mixed-compressed-resolvent}
\end{align}
\end{lemma}

\noindent The proof of Lemma \ref{lem:resolvent-quadratic-forms} is deferred to Appendix \ref{appendix:res_quad_forms}.

\begin{proof}[Proof of Theorem \ref{thrm:outliers}, \eqref{eq:spike-map}]
We follow the proof strategy of 
Theorem 2.1 in \cite{Huang2018}.
Let $\overline r:=\operatorname{rank}(\Pi)$ and
\[
    \frac{1}{\sqrt p}H_{n,m}\Pi=UDW^\top
\]
denote a singular value decomposition, where $D\succ0$ is diagonal
and $U^\top U=W^\top W=I_{\overline r}$. Since $H_{n,m}^\top H_{n,m}=mI_{n}$,
\[
    D^2=\operatorname{Diag}\bigl(
        \widetilde\theta_1-\alpha,\ldots,
        \widetilde\theta_{\overline r}-\alpha
    \bigr).
\]

By \eqref{eq:signal-noise-decomposition} and Lemma 4.1 in 
\cite{benaych2012singular},  the multiplicity of $z>\lambda_1(Q)$
as an eigenvalue of $\mathbb S$ is the dimension of $\mathrm{ker} M(z)$, where
\begin{align}\label{eq:master eq}
    M(z) & \coloneqq 
    \begin{pmatrix}
        \sqrt z\,U^\top R(z)U
        &
        D^{-1}+p^{-1/2}U^\top R(z)\Xi W
        \\
        D^{-1}+p^{-1/2}W^\top\Xi^\top R(z)U
        &
        \sqrt z\,W^\top\widetilde R(z)W
    \end{pmatrix} 
\end{align}
Define the comparison matrix
\[
    \shortoverline{M}(z):=
    \begin{pmatrix}
        \sqrt z\,m_{\alpha, \gamma}(z)I_{\overline r}
        & D^{-1}\\
        D^{-1}
        & \sqrt z\,\widetilde m_{\alpha, \gamma}(z)I_{\overline r}  
    \end{pmatrix} .
\]
By Lemma \ref{lem:resolvent-quadratic-forms}, for any $\delta > 0$,
\begin{align}
    \sup_{z\ge \lambda_++\delta}
    \bigl\|\sqrt z\bigl(M(z)-\shortoverline{M}(z)\bigr)\bigr\|_2
     \overset{\P}{\longrightarrow} 0. \label{eq:M-M->0}
\end{align}

Since the blocks of $\shortoverline{M}(z)$ commute,
\begin{align*}
\mathrm{det}\big(\shortoverline{M}(z)\big) & = \prod_{j \in [\overline r]} \bigg( z\,m_{\alpha, \gamma}(z)
        \widetilde m_{\alpha, \gamma}(z) - \frac{1}{\rule{0pt}{2.6ex} \widetilde \theta_j - \alpha}  \bigg) .
\end{align*}
Using (\ref{eq:MP_stj2}), we have that $\mathrm{det}\big(\shortoverline{M}(z)\big) = 0$ if and only if, for some
$j\in[\overline r]$, 
\begin{align}
\widetilde m_{\alpha,   \gamma}(z) + \frac{1}{\rule{0pt}{2.6ex} \widetilde \theta_j } = 0 . \label{eq:stj_mp3}
\end{align}
On $(\lambda_+,\infty)$, the companion Stieltjes transform $\widetilde m_{\alpha,   \gamma}(z)$ is continuous and strictly increasing with range
\[
\bigg( - \frac{1}{\alpha(1+\sqrt{  \gamma})} , 0 \bigg) . 
\]
Thus, \eqref{eq:stj_mp3} has a solution in $(\lambda_+,\infty)$ if and only if
$\widetilde\theta_j>\alpha(1+\sqrt\gamma)$. In that case, the unique solution
is $\psi_{\alpha,\gamma}(\widetilde\theta_j) = \widetilde m_{\alpha,\gamma}^{-1}(-\widetilde\theta_j^{-1})$. By  \eqref{eq:population-spike-separation} and Lemma \ref{lem:theta tilde}, 
 this holds for every $j\in[r]$ with probability tending to one.

Since eigenvalues are invariant under symmetric permutations of rows and columns,  the eigenvalues of $\shortoverline{M}(z)$ coincide with those of 
\begin{align}
    \bigoplus_{j \in [\overline r]}
    \begin{pmatrix}
        \sqrt z\,m_{\alpha, \gamma}(z)
        & (\widetilde\theta_j-\alpha)^{-1/2}\\
        (\widetilde\theta_j-\alpha)^{-1/2}
        & \sqrt z\,\widetilde m_{\alpha, \gamma}(z)
    \end{pmatrix} .\label{eq:M block}
\end{align}
Each block has one eigenvalue above and one below half its trace
$\sqrt z\bigl(m_{\alpha, \gamma}(z)
+\widetilde m_{\alpha, \gamma}(z)\bigr)/2$. The larger eigenvalue is increasing in the off-diagonal
entry and decreasing in $\widetilde\theta_j$. Hence,
\begin{align}
    \lambda_{\overline r+1-j}\bigl(
        \shortoverline{M}(
            \psi_{\alpha, \gamma}(\widetilde\theta_j))
    \bigr)=0,
    \qquad j\in[r]. \label{eq:eigval_zero}
\end{align}

Let $\delta > 0$ and define 
\[
z_j^\pm
    :=
    \psi_{\alpha, \gamma}
    \bigl(\alpha+(1\pm\delta)^2(\widetilde\theta_j-\alpha)\bigr),
    \qquad j \in [r].
\]
By \eqref{eq:population-spike-separation} and Lemma~\ref{lem:theta tilde},
for all sufficiently small $\delta>0$, with probability tending to one,
\[
    \alpha+(1-\delta)^2(\widetilde\theta_r-\alpha)
    \geq \alpha(1+\sqrt\gamma)+\frac{\varepsilon}{2}.
\]
As $\psi_{\alpha,\gamma}$ is increasing above $ \alpha(1+\sqrt{\gamma})$,  it follows that 
\begin{align}
       z_r^- - \lambda_+
    \geq \psi_{\alpha,\gamma}\bigl(\alpha(1+\sqrt\gamma)+\varepsilon/2\bigr)
         -\lambda_+
    = \frac{\varepsilon^2}{4(\alpha\sqrt\gamma+\varepsilon/2)} . \label{eq:zr}
\end{align}

We claim that
\begin{align}
    \sqrt{z_{j}^-} \lambda_{\overline r+1-j}
    \bigl(\shortoverline{M}(z_j^-)\bigr)
    &\le -\frac{\delta}{2},
    &
    \sqrt{z_j^+} \lambda_{\overline r+1-j}
    \bigl(\shortoverline{M}(z_j^+)\bigr)
    &\ge \frac{\delta}{2},
    && j\in[r].
    \label{eq:M_eta_bound}
\end{align}
Together with (\ref{eq:M-M->0}) (which applies by \eqref{eq:zr}) and Weyl's inequality, these bounds imply that, with probability tending to one,
\begin{align*}
    \sqrt{z_j^-} \lambda_{\overline r+1-j}
    \bigl(M(z_j^-)\bigr)
    &\le -\frac{\delta}{4},
    &
    \sqrt{z_j^+} \lambda_{\overline r+1-j}
    \bigl(M(z_j^+)\bigr)
    &\ge \frac{\delta}{4},
    && j\in[r].
\end{align*}
Then, by continuity, $\lambda_{\overline r+1-j}(M(z))$ vanishes at some
$z_j \in(z_j^-,z_j^+)$. 

By (\ref{eq:master eq}), $z_1, \ldots, z_r$ are eigenvalues of $\mathbb S$. 
To prove $z_j=\lambda_j(\mathbb S)$ for each $j\in[r]$, it suffices to show that the eigenvalues of $M(z)$ are strictly
increasing in $z$ on $(\lambda_1(Q),\infty)$, 
\begin{align}
    \lambda_{\overline r+1}(M(z))<0 , 
    \qquad z>\lambda_1(Q),\label{eq:eigmon1}
\end{align}
and, if $\overline r>r$, 
\begin{align}
      \lambda_{\overline r-r}(M(z))>0 , 
   \qquad  z>z_r. \label{eq:eigmon2}
\end{align}
Indeed, it then follows that (1) for each $j\in[r]$, $z_j$ is the unique zero of
$\lambda_{\overline r+1-j}(M(z))$, and  $z_1\geq\cdots\geq z_r$,
(2) if $\overline r>r$, then
$\lambda_1(M(z)),\ldots,\lambda_{\overline r-r}(M(z))$ are strictly
positive for $z>z_r$, so any eigenvalues of $\mathbb S$ corresponding
to their zeros are at most $z_r$, and
(3) $\lambda_{\overline r+1}(M(z)),\ldots,\lambda_{2\overline r}(M(z))$
are strictly negative for all $z>\lambda_1(Q)$ and hence have no zeros
on this interval. Write $M(z)$ as
\[
    M(z) = \begin{pmatrix}
        0 & D^{-1} \\ D^{-1} & 0 
    \end{pmatrix} - 
    \begin{pmatrix}U^\top&0\\0&W^\top\end{pmatrix}
    \begin{pmatrix}
        \sqrt z\,I_{mn}&-p^{-1/2}\Xi\\
        -p^{-1/2}\Xi^\top&\sqrt z\,I_p
    \end{pmatrix}^{-1}
    \begin{pmatrix}U&0\\0&W\end{pmatrix} .         \]
Then, for $z>\lambda_1(Q)$,
\begin{align}
    M'(z)
    =
    \frac{1}{2\sqrt z}
    \begin{pmatrix}U^\top&0\\0&W^\top\end{pmatrix}
    \begin{pmatrix}
        \sqrt z\,I_{mn}&-p^{-1/2}\Xi\\
        -p^{-1/2}\Xi^\top&\sqrt z\,I_p
    \end{pmatrix}^{-2}
    \begin{pmatrix}U&0\\0&W\end{pmatrix}. 
\end{align}
It follows that $M'(z) \succ 0$, establishing monotonicity. 
Moreover,
\[
    \lim_{z \rightarrow \infty} M(z) = 
    \begin{pmatrix}
        0&D^{-1}\\
        D^{-1}&0
    \end{pmatrix} ,
\]
and the limiting matrix has $\overline r$ negative
eigenvalues. Consequently, by monotonicity, $M(z)$ has at least $\overline r$ negative eigenvalues for all $z > \lambda_1(Q)$, proving \eqref{eq:eigmon1}. 
Finally, if $\overline r>r$ and $z>z_r$, then
\[
    \lambda_{\overline r-r}(M(z))
    \geq \lambda_{\overline r+1-r}(M(z))
    > \lambda_{\overline r+1-r}(M(z_r))=0,
\]
proving \eqref{eq:eigmon2}.
Thus,
\begin{align}
\lambda_j(\mathbb S) = z_j, \qquad j \in [r] . 
\end{align}

To complete the proof, we compare $z_j^\pm$
with $\psi_{\alpha,\gamma}(\theta_j)$ uniformly over $j\in[r]$.  Using the derivative bound
\begin{align}
    0<\psi_{\alpha,\gamma}'(\theta)
    =1-\frac{\gamma\alpha^2}
             {(\theta-\alpha)^2}
    \le1,
    \qquad \theta>\alpha(1+\sqrt\gamma), \label{eq:psi deriv bound}
\end{align}
we obtain
\[
    \bigl|z_j^\pm
        -\psi_{\alpha,\gamma}(\widetilde\theta_j)\bigr|
    \le 3\delta(\widetilde\theta_j-\alpha),
    \qquad j\in[r].
\]
The triangle inequality gives
\begin{align*}
    \max_{j\in[r]}
    \frac{\bigl|z_j^{\pm}
        -\psi_{\alpha,\gamma}(\theta_j)\bigr|}
         {1+\theta_j} & \leq 
         3\delta\max_{j\in[r]}
        \frac{\widetilde\theta_j-\alpha}{1+\theta_j}
    +\max_{j\in[r]}
        \frac{|\psi_{\alpha,\gamma}(\theta_j) - \psi_{\alpha,\gamma}(\widetilde \theta_j)|}{1+\theta_j}
         \\ 
    &\le 3\delta+o_{\P}(1),
\end{align*}
where the second inequality follows from Lemma \ref{lem:theta tilde}
and the fact that $\psi_{\alpha,\gamma}$ is $1$-Lipschitz
on $(\alpha(1+\sqrt\gamma),\infty)$,
by \eqref{eq:psi deriv bound}. 
Since $z_j^-<\lambda_j(\mathbb S)<z_j^+$ and the above argument holds for all sufficiently small $\delta>0$,
we conclude that
\[
    \max_{j\in[r]}
    \frac{\bigl|\lambda_j(\mathbb S)
        -\psi_{\alpha,\gamma}(\theta_j)\bigr|}
         {1+\theta_j}
    \overset{\P}{\longrightarrow}0.
\]
It remains to prove (\ref{eq:M_eta_bound}).
\end{proof}

\begin{proof}[Proof of Claim \eqref{eq:M_eta_bound}]
Introduce the shorthand
\[
    z=z_j^\pm,\qquad
    m=m_{\alpha,\gamma}(z),\qquad
    \widetilde m=\widetilde m_{\alpha,\gamma}(z).
\]
Using the identity
\[
    zm\widetilde m
    =
    \frac{1}{\rule{0pt}{2.6ex}(1\pm\delta)^2
        (\widetilde\theta_j-\alpha)}
\]
and permuting rows and columns as in \eqref{eq:M block},
the $j$-th block of $\sqrt z\shortoverline{M}(z)$ is
\[
    z\begin{pmatrix}
        m&(1\pm\delta)\sqrt{m\widetilde m}\\
        (1\pm\delta)\sqrt{m\widetilde m}&\widetilde m
    \end{pmatrix}.
\]
Therefore,
\begin{align}
         \sqrt z\,\lambda_{\overline r+1-j}
        \bigl(\shortoverline{M}(z)\bigr)
    &=
    \frac z2\left(
        m+\widetilde m+
        \sqrt{(m+\widetilde m)^2
        +4(\delta^2 \pm 2\delta)m\widetilde m}
    \right) \label{eq:eig 2x2}
\end{align}

Since $z>\lambda_+$ and $\mu_\gamma^{\mathrm{MP}}$ is supported on $[0,(1+\sqrt{\gamma})^2]$,
\[
    -zm
    =
    \int\frac{z}{z-\alpha\lambda}\,
        d\mu_\gamma^{\mathrm{MP}}(\lambda)
    =
    1+\int\frac{\alpha\lambda}
                 {z-\alpha\lambda}\,
        d\mu_\gamma^{\mathrm{MP}}(\lambda)
    \ge1.
\]
Similarly, $-z\widetilde m\ge1$, implying 
\begin{align}
       \frac{zm\widetilde m}{|m+\widetilde m|}
    =
    \left(\frac1{-zm}+\frac1{-z\widetilde m}\right)^{-1}
    \ge\frac12 . \label{eq:zmm/mm bound}
\end{align}
Using the inequality $\sqrt{1+x} \geq 1 + x/4$, which holds for $x \in [0,8]$, we obtain
\[
    \sqrt{(m+\widetilde m)^2
        +4(2\delta+\delta^2)m\widetilde m}
    \ge
    |m+\widetilde m|
    +\frac{(2\delta+\delta^2)m\widetilde m}
           {|m+\widetilde m|}.
\]
The inequality applies for any $\delta \in (0,1)$ as 
\[
\frac{4m\widetilde m}{(m+\widetilde m)^2}\le1 . 
\]
Substituting this bound into (\ref{eq:eig 2x2}) yields
\begin{align}
    \sqrt z\,\lambda_{\overline r+1-j}
        \bigl(\shortoverline{M}(z)\bigr)
    \ge
    \frac{2\delta+\delta^2}{2} \cdot
    \frac{zm\widetilde m}{|m+\widetilde m|}
    \ge\frac{\delta}{2},
\end{align}
where the last inequality follows from (\ref{eq:zmm/mm bound}).

Using the inequality $\sqrt{1-x} \leq 1 - x/2$, which holds for $x \in [0,1]$, we obtain
\begin{gather*}
    \sqrt{(m+\widetilde m)^2
        -4(2\delta-\delta^2)m\widetilde m}
    \le
    |m+\widetilde m|
    -\frac{2(2\delta-\delta^2)m\widetilde m}
           {|m+\widetilde m|} , \\
            \sqrt z\,\lambda_{\overline r+1-j}
        \bigl(\shortoverline{M}(z)\bigr)
    \le
    -(2\delta-\delta^2)
    \frac{zm\widetilde m}{|m+\widetilde m|}
    \le-\frac{\delta}{2},
\end{gather*}
completing the proof. 
\end{proof}

\begin{proof}[Proof of Theorem \ref{thrm:outliers},
    \eqref{eq:first-bulk-eigenvalue}]

First, suppose $r = n$. Then, since $\mathrm{rank}(H_{n,m} \Pi) \leq r$, Cauchy's interlacing inequality and \eqref{eq:dth7fy23} give
\[
\lambda_{2r+1}(Q) \leq  \lambda_{r+1}(\mathbb {S}) \leq \lambda_1(Q) . 
\]
Lemma \ref{lem:no-noise-outliers}
and Theorem \ref{thrm:MP-bulk} imply that both $\lambda_{2r+1}(Q)$ and $\lambda_1(Q)$ converge in probability to $\lambda_+$ 
as $r/p \rightarrow 0$, proving  (\ref{eq:first-bulk-eigenvalue}) in this case.

Now, suppose $r<n$. 
Recall from the proof of (\ref{eq:spike-map}) that $\mathbb S$
has at most $\overline r$ eigenvalues in
$(\lambda_1(Q),\infty)$, counted with multiplicity.
If $\overline r\le r$, it follows immediately that
\[
    \lambda_{r+1}(\mathbb S)\le\lambda_1(Q).
\]
Suppose instead that $\overline r>r$.
Under the additional assumption
$(1+\theta_r)\Delta_\eta\overset{\P}{\longrightarrow}0$,
the proof of Lemma \ref{lem:theta tilde} extends to give
\begin{align}
    |\widetilde\theta_{r+1}-\theta_{r+1}|
    \overset{\P}{\longrightarrow}0,
\end{align}

Fix $\delta>0$ and let $z=\lambda_++\delta$.
Denote by $f_z(\theta)$ the larger eigenvalue of the block
in \eqref{eq:M block} with $\widetilde\theta_j$ replaced by
$\theta>\alpha$. As shown in the proof of
\eqref{eq:spike-map}, $f_z$ is continuous and strictly
decreasing, with
\[
    f_z\big(-1/\widetilde m_{\alpha,\gamma}(z)\big)=0.
\]
Since
\[
    -1/\widetilde m_{\alpha,\gamma}(z)
    >\alpha(1+\sqrt\gamma),
\]
there exists a constant $c>\alpha(1+\sqrt\gamma)$
such that $f_z(c)>0$.
By \eqref{eq:population-spike-separation} and the preceding
convergence, $\widetilde\theta_{r+1}\leq c$ with probability
tending to one. Consequently, with probability tending to one,
\[
    \lambda_{\overline r-r}\bigl(\shortoverline M(z)\bigr)
    = f_z(\widetilde\theta_{r+1})
    \geq f_z(c)>0.
\]
Weyl's inequality and \eqref{eq:M-M->0} therefore yield
\[
    \lambda_{\overline r-r}\bigl(M(z)\bigr)>0
\]
with probability tending to one.

\end{proof}


\begin{proof}[Proof of Theorem~\ref{thrm:eigenvectors}]
We adapt the projection argument of \cite{Huang2018}. Write
\[
    Y=p^{-1/2}\mathbb X=Z+UDW^\top,\qquad Z=p^{-1/2}\Xi,\qquad
    U=m^{-1/2}H_{n,m}\widetilde V,
\]
where $\widetilde V=(\widetilde v_1,\ldots,\widetilde v_n)$ is as in
Lemma~\ref{lem:theta tilde} and $D$ is diagonal with entries
$d_i=(\widetilde\theta_i-\alpha)^{1/2}$. Since $n/p\to0$, we may
include zero singular values and take $W$ to have $n$ orthonormal
columns. We choose $U,D,W$ measurably with respect to $\mathcal F_{k-1}$.

Let
\[
    L=\begin{pmatrix}0&Z\\ Z^\top&0\end{pmatrix},\qquad
    E=\begin{pmatrix}U&0\\0&W\end{pmatrix},\qquad
    B=\begin{pmatrix}0&D\\ D&0\end{pmatrix}.
\]
The symmetric dilation of $Y$ is $L+EBE^\top$. Complete $E$ to an
orthogonal matrix $(E,E_\perp)$ and set $C=E_\perp^\top LE$ and
$L_\perp=E_\perp^\top LE_\perp$. For $s>\|L\|_2$, define
\begin{align*}
    F(s)&=\bigl(E^\top(sI-L)^{-1}E\bigr)^{-1}
    =sI-E^\top LE-C^\top(sI-L_\perp)^{-1}C,\\
    F'(s)&=I+C^\top(sI-L_\perp)^{-2}C.
\end{align*}
Write $s_+=\sqrt{\lambda_+}$ and, for $s>s_+$, let
\[
    a(s)=-\frac{1}{s\,m_{\alpha,\gamma}(s^2)},\qquad
    b(s)=-\frac{1}{s\,\widetilde m_{\alpha,\gamma}(s^2)},\qquad
    F_0(s)=\operatorname{diag}(a(s)I_n,b(s)I_n).
\]
For fixed $\delta>0$, on the event $\|L\|_2<s_++\delta$ we have
\begin{equation}\label{eq:wf-eigvec-schur}
    \sup_{s\ge s_++\delta}
    \left(\frac{\|F(s)-F_0(s)\|_2}{s}
        +\|F'(s)-F_0'(s)\|_2\right)
    \overset{\P}{\longrightarrow}0.
\end{equation}
Indeed, $\|L\|_2\to s_+$ in probability by Lemma~\ref{lem:no-noise-outliers}.
For $s>\|L\|_2$, block inversion gives
\[
    (sI-L)^{-1}=-\begin{pmatrix}
        sR(s^2)& R(s^2)Z\\ Z^\top R(s^2)&s\widetilde R(s^2)
    \end{pmatrix}.
\]
Thus Lemma~\ref{lem:resolvent-quadratic-forms} gives
$sF(s)^{-1}=sF_0(s)^{-1}+o_{\P}(1)$ uniformly in operator norm.
Since $a(s),b(s)\asymp s$, inversion gives the first bound.
The Schur complement formula and \eqref{eq:MP_stj}--\eqref{eq:MP_stj_comp} give
\[
    \sup_{s\ge s_++\delta}s\bigl(\|F''(s)\|_2+\|F_0''(s)\|_2\bigr)=O_{\P}(1).
\]
Comparing forward differences of step $hs$, $0<h<1$, now bounds the
derivative error by $O_{\P}(h)+o_{\P}(1)/h$. Letting $h\downarrow0$
after taking the large-sample limit proves \eqref{eq:wf-eigvec-schur}.

\smallskip
\noindent\emph{Outlier eigenvectors.}
For $j\le n$, let $s_j=\sqrt{\lambda_j(\mathbb S)}$ and let $w_j$ be the unit right
singular vector of $Y$ paired with $u_j$. Write
\[
    \begin{pmatrix}u_j\\w_j\end{pmatrix}=E h_j+E_\perp g_j,\qquad
    h_j=\begin{pmatrix}x_j\\y_j\end{pmatrix}
        =\begin{pmatrix}U^\top u_j\\W^\top w_j\end{pmatrix}.
\]
The complementary coordinates satisfy
$(s_j I-L_\perp)g_j=Ch_j$. Whenever $s_j>\|L\|_2$, eliminating $g_j$
from the eigenvector equation and the normalization gives
\[
    (F(s_j)-B)h_j=0,\qquad
    h_j^\top F'(s_j)h_j=\|h_j\|_2^2+\|g_j\|_2^2=2.
\]
By \eqref{eq:population-spike-separation} and \eqref{eq:spike-map},
$s_r$ exceeds $s_+$ by a fixed positive amount with probability
tending to one. All errors below are uniform over $j\le r$.
By \eqref{eq:wf-eigvec-schur}, with $a,b$ and their derivatives evaluated at $s_j$,
\[
    a\|x_j\|_2^2-b\|y_j\|_2^2=o_{\P}(s_j),\qquad
    a'\|x_j\|_2^2+b'\|y_j\|_2^2=2+o_{\P}(1).
\]
The first identity follows by taking inner products of the two
block equations with $x_j$ and $y_j$ and subtracting to cancel
$x_j^\top D y_j$.

Set $\beta(s)=s b(s)$. By \eqref{eq:MP_stj2} and the proof of
\eqref{eq:spike-map}, $a(s)b(s)=\beta(s)-\alpha$ and
$\psi_{\alpha,\gamma}(\beta(s))=s^2$, with
$\beta(s)>\alpha(1+\sqrt\gamma)$. Hence
$\beta(s_j)/\theta_j=1+o_{\P}(1)$ by \eqref{eq:spike-map}, since
$\psi_{\alpha,\gamma}'$ is bounded away from zero on the relevant
interval. Since $(ab)'=\beta'$ and
$\psi_{\alpha,\gamma}'(\beta(s))\beta'(s)=2s$, solving for $\|x_j\|_2^2$ gives
\[
    \|x_j\|_2^2
    =\frac{2b(s_j)}{\beta'(s_j)}+o_{\P}(1)
    =\frac{\beta(s_j)\psi_{\alpha,\gamma}'(\beta(s_j))}{s_j^2}
       +o_{\P}(1)
    =c_{\alpha,\gamma}(\theta_j)+o_{\P}(1).
\]
Here we used $c_{\alpha,\gamma}(t)=t\psi'_{\alpha,\gamma}(t)/
\psi_{\alpha,\gamma}(t)$ and $c_{\alpha,\gamma}(t)\to1$ as $t\to\infty$.

\smallskip
\noindent\emph{Separated eigenspaces.}
Let $J=\{j\}$ for any $j\in\mathcal J$ in the theorem, and let
$J=\mathcal J$ in the remark. For $r<n$ we also have
\[
    \widetilde\theta_{r+1}\leq \theta_{r+1}+o_{\P}(1+\theta_r).
\]
Indeed, apply \eqref{eq123cwfvj8a} at index $r+1$ with deviation
$\varepsilon(1+\theta_r)$ for any fixed $\varepsilon>0$, using
$\lambda_{r+1}(\E M_L)\leq\theta_{r+1}\leq\theta_r$,
\eqref{eq:signal-truncation-choice}, \eqref{eq:MLPi} and \eqref{qdh87dv1}.
This controls all $i>r$ by monotonicity and justifies the gap used
in \eqref{qh7y8wdcx1} for these indices. For $i\le r$ we use
\eqref{eq:signal-eigenvalue-concentration}. Since
$\beta(s_j)/\theta_j=1+o_{\P}(1)$ and $s_j^2\asymp\theta_j$,
the separation assumption gives, with probability tending to one,
\[
    |\beta(s_j)-\widetilde\theta_i|
    \gtrsim s_j^2+\widetilde\theta_i,\qquad j\in J,\quad i\notin J.
\]
The $i$-th two-dimensional block of $F_0(s_j)-B$ has diagonal
entries $a,b$, off-diagonal entries $-d_i$, and determinant
$\beta(s_j)-\widetilde\theta_i$. Its inverse thus has norm
$O(1/s_j)$ for $i\notin J$. Since
$\|(F_0(s_j)-B)h_j\|_2=o_{\P}(s_j)$, we conclude that
$\sum_{i\notin J}|(x_j)_i|^2=o_{\P}(1)$.
For singletons these estimates are uniform over $j\in\mathcal J$.
Since $(x_j)_i=m^{-1/2}\langle u_j,H_{n,m}\widetilde v_i\rangle$,
\eqref{eq:eigenvector-alignment} gives \eqref{eq:eigenvector-overlap}
and \eqref{eq:eigenvector-cross-overlap}.

For the fixed cluster in the remark, \eqref{eq:signal-eigenvector-residual}
holds by the same second-moment bound, summing over only $|J|$ indices.
Expanding each $v_j$, $j\in J$, in the basis $(\widetilde v_i)$
as in \eqref{qh7y8wdcx1} and using the gap to $i\notin J$ shows that
$\sum_{i\notin J}|\langle v_j,\widetilde v_i\rangle|^2=o_{\P}(1)$.
The two rank-$|J|$ projectors therefore differ by $o_{\P}(1)$ in
Frobenius norm, proving the remark.

It remains to consider eigenvectors at the upper edge.
Suppose that $r<n$ and $(1+\theta_r)\Delta_\eta\to0$ in probability.
Then \eqref{eq:first-bulk-eigenvalue} and Theorem~\ref{thrm:MP-bulk} imply
$\max_{r<j\leq n}|s_j-s_+|=o_{\P}(1)$, since $n/(mn)\to0$ and the
limiting law has positive mass just below $\lambda_+$.
Fix $s=s_++\delta$ with $\delta>0$. With probability tending to one,
$|s_j-s_+|\leq\delta/4$ for all these $j$ and
$\|L_\perp\|_2\leq s_++\delta/4$. Thus $|s_j-t|\leq s-t$ for every
eigenvalue $t$ of $L_\perp$, so
\[
    h_j^\top F'(s)h_j
    =\|h_j\|_2^2+\|(sI-L_\perp)^{-1}(s_jI-L_\perp)g_j\|_2^2
    \leq 2.
\]
By \eqref{eq:wf-eigvec-schur},
$\lambda_{\min}(F'(s))=\min\{a'(s),b'(s)\}+o_{\P}(1)$ for fixed $s$.
Both derivatives tend to infinity as $s\downarrow s_+$ by the
square root in \eqref{eq:MP_stj}--\eqref{eq:MP_stj_comp}.
Taking the large-sample limit first and then letting
$\delta\downarrow0$ gives
\[
    \max_{r<j\le n}\frac1m\|H_{n,m}^\top u_j\|_2^2
    =\max_{r<j\le n}\|x_j\|_2^2
    \leq\max_{r<j\le n}\|h_j\|_2^2
    \overset{\P}{\longrightarrow}0,
\]
which implies \eqref{eq:subcritical-eigenvector-overlap} by Cauchy--Schwarz.
\end{proof}

\begin{proof}[Proof of Theorem \ref{thrm:migration-concentration}, \eqref{eq:jot7}]
 Subtracting (\ref{eq:129389hsdf}) from (\ref{eq:129382hsdf}) gives, for $k \geq 2$,
\[
    \eta(k) 
    =A\bigl(\pi(k-1)-\overline\pi(k-1)\bigr)
    =A\Big(\pi(k-1)) - q(\pi(k-2)) + \eta(k-1) \Big) .  
\]
As $\pi(0)=0$, we have $\eta(1)=0$, and this recursion implies
\begin{align}
    \eta(k)=\sum_{j=1}^{k-1}A^{k-j} \big( \pi(j) - q(\pi(j-1)) \big). \label{eq: eta MDS}
\end{align}
Hoeffding's lemma gives
\begin{align}
    \E\left[
        \exp\Big(\lambda w^\top \big(\pi(j) - q(\pi(j-1))\big)\Big)
        \,\middle|\,\mathcal \pi(j-1) \right]
    \le     \exp\left(\frac{\lambda^2}{8N}\|w\|_2^2 \right), \qquad i \in [n] , 
    \label{eq:migration-innovation-mgf}
\end{align}
for all $\lambda \in \mathbb{R}$ and $w \in \mathbb{R}^{n}$.
Successively conditioning on preceding generations and applying
\eqref{eq:migration-innovation-mgf}, we obtain
\begin{align}
    \E \big[ \exp\big(\lambda \eta_i(k)\big)\big] 
    &\le     \exp\Bigg(
        \frac{\lambda^2}{8N}
        \sum_{j=1}^{k-1}\|e_i^\top A^j\|_2^2
    \Bigg)
    \le
    \exp\left(\frac{\lambda^2\tau(k)}8\right). \label{eq:subG}
\end{align}
Thus,  $\eta_i(k)$ is sub-Gaussian with variance
proxy $\tau(k)/4$. 

By Lemma \ref{lem:recursion},
\[
\overline\pi_i(k)(1-\overline\pi_i(k))=        \frac14\bigg( 1- \bigg(1-\frac{2\mu }{N}\bigg)^{2k} \bigg)
    \longrightarrow\alpha.
\]
Using  the definition of $\eta(k)$ together
with $\E\eta_i(k)=0$, we have
\[
    \alpha_i(k)
    =\E[V_i(k)]
    =\overline\pi_i(k)(1-\overline\pi_i(k))
        -\E|\eta_i(k)|^2.
\]
Consequently, by \eqref{eq:migration-concentration-condition},
\begin{align}
    \max_{i\in[n]}|\alpha_i(k)-\alpha|
    &\le
    \max_{i\in[n]}
    \bigl|
        \overline\pi_i(k)(1-\overline\pi_i(k))
        -\alpha
    \bigr|
    +\frac{\tau(k)}4
    \longrightarrow0,
    \label{eq:jot9}
\end{align}
 This proves
$\nu_{\alpha(k)}\Rightarrow\delta_{\alpha}$.
\end{proof}

\begin{proof}[Proof of Theorem \ref{thrm:migration-concentration}, \eqref{eq:jot8}]
Using \eqref{eq:subG} together with  a Chernoff bound and a union bound
yields, for any $\delta>0$,
\begin{align}
    \P\bigg(
        \max_{\substack{i\in[n], \, \ell\in[p]}}
        |\eta_i^{(\ell)}(k)|
        \geq \delta \bigg)
    \leq 2 p n \exp\bigg(-\frac{2\delta^2}{\tau(k)}\bigg) . 
\end{align}
Thus,
\begin{align}
    \max_{\substack{i\in[n], \, \ell\in[p]}} \big|\eta_i^{(\ell)}(k)\big|^2
    =
    O_{\P}\bigl(\tau(k)\log(2pn)\bigr).
    \label{eq:migration-frequency-maximum}
\end{align}
Since $x\mapsto x(1-x)$ is $1$-Lipschitz on $[0,1]$,
\[
    \big|V_i^{(\ell)}(k)- \overline \pi_i(k)(1-\overline \pi_i(k)) \big|
    \le \big|\eta_i^{(\ell)}(k)\big|,
\]
Therefore,
\[
    \Delta_V \leq 2\max_{i \in [n],\ell \in [p]} \big|\eta_i^{(\ell)}(k)\big|
    +2\big|\overline \pi_i(k)(1-\overline \pi_i(k)) -\alpha\big|
    \overset{\P}{\longrightarrow}0 . 
\]
Here, the convergence follows from 
\eqref{eq:migration-concentration-condition}, \eqref{eq:jot9}, and
\eqref{eq:migration-frequency-maximum}.
Finally, since $\theta_r \geq 0$,
\begin{align*}
   (1+\theta_r)\Delta_\eta &=
    \frac{\log(2n)}{n}
        \max_{\ell\in[p]}\big\|\eta^{(\ell)}(k)\big\|_2^2\le \log(2n)
        \max_{i \in [n],\ell \in [p]}\big|\eta_i^{(\ell)}(k)\big|^2\\
    & = O_{\P}\bigl(
        \tau(k)\log(2n)\log(2pn) \bigr)
    \overset{\P}{\longrightarrow}0.
\end{align*}
\end{proof}

\begin{proof}[Proof of Lemma \ref{lem:migration-bound}]
Since $P$ is doubly stochastic,
\begin{align*}
    e_i^\top A^\ell
    &=\left(\frac1n\mathbf1_n^\top+e_i^\top J_n\right)A^\ell
    =\frac1n\left(1-\frac{2\mu}{N}\right)^\ell\mathbf1_n^\top
    +e_i^\top J_nA^\ell.
\end{align*}
The two terms are orthogonal as
$e_i^\top J_nP^\ell\mathbf1_n
=e_i^\top J_n\mathbf1_n=0$. Therefore,
\begin{align}
    \tau(k)
    &=\max_{i\in[n]}\frac1N\sum_{\ell=1}^{k-1}
        \left[
            \frac1n\left(1-\frac{2\mu}{N}\right)^{2\ell}
            +\big\|e_i^\top J_nA^\ell\big\|_2^2
        \right]. \label{`qd7y8`3wef}
\end{align}
For $\mu/N \in (0,1/2)$,
\begin{align}
    \frac{1}{Nn} \sum_{\ell=1}^{k-1}\left(1-\frac{2\mu}{N}\right)^{2\ell} &  \leq\frac{1}{Nn}  \min \left( k  , \frac{1}{1-(1-2\mu/N)^2}\right) \leq \min\left(\frac{k}{Nn}, \frac{1}{2 n \mu} \right).  \label{`qd7y8`3wef1}
\end{align}

The off-diagonal entries of $2P-I_n$ are nonnegative. Its diagonal entries are
are positive for all sufficiently large $N$ since $\|\Omega\|_2=o(N)$. Thus, $2P-I_n$  is doubly stochastic and
\[ \|2P - I_n\|_2^2 \leq \|2P - I_n\|_1 \|2P-I_n\|_\infty \leq 1 .
\]
Consequently,  $(2P-I_n)(2P-I_n)^\top\preceq I_n$. Rearranging this inequality gives
\[
    PP^\top\preceq\frac{1}{2} \big(P+P^\top\big)
    =I_n+\frac{1}{2N} \big(\Omega+\Omega^\top\big).
\]
Since $\mathbf1_n$ is an eigenvector of $\Omega+\Omega^\top$
corresponding to its largest eigenvalue $0$, it follows that
\[
    \|J_nP\|_2^2
    =\big\|J_nPP^\top J_n\big\|_2
    \leq 1+\frac{1}{2N} \lambda_2\big(\Omega+\Omega^\top\big) .
\]
Finally,  $J_n P J_n = J_n P$ implies $J_nP^\ell=(J_nP)^\ell$. Thus, 
\begin{align}
    \frac1N\sum_{\ell=1}^{k-1}\|J_nA^\ell\|_2^2
    &\leq \frac1N\left[
        1-\left(1-\frac{2\mu}{N}\right)
          \left(1+\frac{1}{2N}\lambda_2\big(\Omega+\Omega^\top\big) \right)
    \right]^{-1} \lesssim \frac1{\rule{0pt}{2.1ex} \mu-\lambda_2(\Omega+\Omega^\top)}.
    \label{`qd7y8`3wef2}
\end{align}
Combining \eqref{`qd7y8`3wef}--\eqref{`qd7y8`3wef2} proves the lemma.
\end{proof}

\section{Proof of Theorem \ref{thrm:gamma-bulk}}

Theorem \ref{thrm:gamma-bulk} follows from Lemmas  \ref{lem:gamma-moments} and \ref{lem:gamma-quadratic-forms}:

\begin{lemma}\label{lem:gamma-moments}
Under the assumptions of Theorem \ref{thrm:gamma-bulk},
\[
     \frac{1}{mn\mu} \|\xi(k)\|_2^2 \Rightarrow
    \Gamma\left(2\lambda,\frac{t}{2\lambda}\right) . 
\]
\end{lemma}

\begin{lemma}\label{lem:gamma-quadratic-forms}
Adopt the assumptions of Theorem \ref{thrm:gamma-bulk}. For every deterministic,
symmetric matrix $B\in\mathbb C^{mn\times mn}$ with $\|B\|_2\leq1$,
\[
    \frac1{mn\mu}\E\left|
        \xi(k)^\top B\xi(k)
        -\frac{1}{mn} \|\xi(k)\|_2^2 \hspace{.2em} \tr B
    \right|\longrightarrow0.
\]
\end{lemma}

\begin{proof}[Proof of Theorem \ref{thrm:gamma-bulk}]
As in the proof of Theorem \ref{thrm:MP-bulk}, by
Lemma \ref{lem:within-deme-reduction} it suffices to determine the LSD of 
$\mu^{-1}Q=(p\mu)^{-1}\Xi\Xi^\top$. We identify this limit using the Stieltjes transform method.
For $z\in\mathbb C^+$, define
\begin{align}
     s(z)\coloneqq\frac1{mn}\tr R(z),
    \qquad
    R(z)\coloneqq(\mu^{-1}Q-zI_{mn})^{-1}. \nonumber
\end{align}
By Lemma 6 of \cite{el2009concentration} and the
Borel--Cantelli lemma,
\begin{align}
    s(z)-\E s(z)\xrightarrow{\mathrm{a.s.}}0.
    \label{eq:q89b7yfacq1w}
\end{align}
It therefore remains to show that $\E s(z)$ converges to the
Stieltjes transform of
\begin{align}
    \left(1-\frac1\gamma\right)\delta_0
    +\frac1\gamma\left[
        \Gamma\left(2\lambda,\frac{\gamma t}{2\lambda}\right)
        \boxtimes\nu_{1/\gamma}^{\mathrm{MP}}
    \right].
    \label{eq: gamma lsd}
\end{align}

For each $\ell\in[p]$, let $R^{(\ell)}(z)$ denote the resolvent
obtained by eliminating column $\ell$ of $\Xi$:
\[
    R^{(\ell)}(z)\coloneqq
    \Big(\mu^{-1}Q-(p\mu)^{-1}
        \xi^{(\ell)}(k)\xi^{(\ell)}(k)^\top-zI_{mn}\Big)^{-1}.
\]
The Sherman--Morrison formula gives
\begin{align}
  &  R(z)
    =
    R^{(\ell)}(z)
    -
    \frac{
        R^{(\ell)}(z)\xi^{(\ell)}(k)\xi^{(\ell)}(k)^\top
        R^{(\ell)}(z)
    }{
        p\mu+\xi^{(\ell)}(k)^\top R^{(\ell)}(z)\xi^{(\ell)}(k)
    } , 
    \label{eq:rank-one-resolvent} 
\end{align}
Together with the identity $\mu^{-1}QR(z)=I_{mn}+zR(z)$ and the exchangeability of $\xi^{(1)}(k),\ldots,\xi^{(p)}(k)$, this yields
\begin{align}
    1+z\E s(z)
    =
    \frac{p}{mn}\E\left[
        \frac{
            \xi^{(1)}(k)^\top R^{(1)}(z)\xi^{(1)}(k)
        }{
            p\mu+\xi^{(1)}(k)^\top R^{(1)}(z)\xi^{(1)}(k)
        }
    \right].
    \label{eq:trace identity}
\end{align}
By Lemma 2.6 of \cite{silverstein1995empirical},
\begin{align}
    \left|
        \frac1{mn}\tr \R^{(1)}(z)-s(z)
    \right|
    \leq\frac1{mn\operatorname{Im}(z)}. \label{g0g-1}
\end{align}
Combining this bound with \eqref{eq:q89b7yfacq1w}, we have
\begin{align}
    \frac1{mn}\tr R^{(1)}(z)-\E s(z)
    \xrightarrow{\mathrm{a.s.}}0.
    \label{eq:gamma-leave-one-out-trace}
\end{align}
Since $R^{(1)}(z)$ is independent of $\xi^{(1)}$ and
$\big\|R^{(1)}(z)\big\|_2\leq(\operatorname{Im}(z))^{-1}$,
applying Lemma \ref{lem:gamma-quadratic-forms} yields
\begin{align}
    \frac1{p\mu}\xi^{(1)}(k)^\top R^{(1)}(z)\xi^{(1)}(k)
    &=
    \frac{1}{mn p\mu} \big\|\xi^{(1)}(k)\big\|_2^2 \,
   \mathrm{tr}R^{(1)}(z)+o_{\P}(1) \nonumber\\
    &=\frac{1}{p\mu} \big\|\xi^{(1)}(k)\big\|_2^2 \, \E s(z)+o_{\P}(1), \label{f5w2781r3}
\end{align}
where the second equality follows from \eqref{eq:gamma-leave-one-out-trace} and
the tightness of $(p\mu)^{-1} \big\|\xi^{(1)}(k)\big\|_2^2$. 

From \eqref{eq:trace identity}, \eqref{f5w2781r3}, and Lemma \ref{lem:gamma-moments}, we obtain
\[
    1=-z\E s(z)
    +\frac1\gamma\int_0^\infty
        \frac{x\E s(z)}{1+x\E s(z)}
        \,d\Gamma\hspace{-.15em}\left(2\lambda,\frac{\gamma t}{2\lambda}\right)(x)
    +o(1).
\]
Here, we used the fact that, for fixed $z\in\mathbb C^+$,
the functions $x\mapsto x\E s(z)/(1+x\E s(z))$ are
uniformly bounded and uniformly Lipschitz on $[0,\infty)$ (the dependence of $\E s(z)$ on $p$ is
suppressed).
By (1.1) and (1.3) of \cite{silverstein1995strong}, the unique limiting solution to this equation is the Stieltjes transform of \eqref{eq: gamma lsd}. Together with \eqref{eq:q89b7yfacq1w}, this completes the proof. 
\end{proof}

Lemma \ref{lem:gamma-moments} follows from Lemmas \ref{lem:xi pi norms} and 
\ref{lem:gamma moments}, Slutsky's theorem, and $n\mu \rightarrow \lambda > 0$.
\begin{lemma} Under the assumptions of Theorem \ref{thrm:gamma-bulk},
 \label{lem:xi pi norms}
    \begin{align}
        \frac{1}{mn\mu} \|\xi(k)\|_2^2 - \frac1{n\mu} \|\pi(k)\|_1
    \overset{\P}{\longrightarrow} 0 . \nonumber
\end{align}
\end{lemma}

\begin{lemma} \label{lem:gamma moments}
Under the assumptions of Theorem \ref{thrm:gamma-bulk},
   \begin{align*}
   \|\pi(k)\|_1
    \Rightarrow \Gamma\left(2\lambda,\frac t2\right).
\end{align*} 
\end{lemma}

\begin{proof}[Proof of Lemma \ref{lem:xi pi norms}]
    By \eqref{eq:pi recursion} and Bernoulli's inequality,
\begin{align}
    \E\big[q_i(\pi(k-1))\big]
    = \overline\pi_i(k)
    = \frac12\bigg(1-\left(1-\frac{2\mu}{N}\right)^k\bigg)
    \leq \frac{k\mu}{N}. \label{eq:q bound}
\end{align}
Note that increments $\{\pi(j)-q(\pi(j-1))\}_{j \in [k]}$ form a martingale difference sequence, 
with conditional covariance
\begin{align}
    \E\Big[
    \big(\pi(j)-q(\pi(j-1))\big)
    \big(\pi(j)-q(\pi(j-1))\big)^\top
    \,\Big|\,\pi(j-1)\Big]
    =\frac1N\operatorname{Diag}(V(j)). \label{eq:wfbt1gvf}
\end{align}
Using $\Var\big(q_i(\pi(k-1))\big) = \Var(\eta_i(k))$ and decomposing $\eta_i(k)$ as in \eqref{eq: eta MDS}, we obtain
\begin{align}
    \Var\big(q_i(\pi(k-1))\big)
    &= \Var\bigg(
        \sum_{j=1}^{k-1}\sum_{\ell=1}^n
        (A^{k-j})_{i\ell}\big(\pi_\ell(j)-q_\ell(\pi(j-1))\big)
    \bigg) \nonumber\\
    &= \sum_{j=1}^{k-1}\sum_{\ell=1}^n
        (A^{k-j})_{i\ell}^2
        \E\big|\pi_\ell(j)-q_\ell(\pi(j-1))\big|^2 \nonumber\\
    &= \frac1N\sum_{j=1}^{k-1}
        e_i^\top A^{k-j}\operatorname{Diag}(\alpha(j))
        (A^{k-j})^\top e_i. \label{eq:q:var decomp A MDS}
\end{align}
Here, cross terms vanish by the orthogonality of martingale increments and by the independence of the coordinates of $\pi(j) - q(\pi(j-1))$  conditional on $\pi(j-1)$.  The final equality follows from \eqref{eq:wfbt1gvf} and $\E[V(j)]=\alpha(j)$. Since $\alpha_i(j) \leq k\mu/N$ for $i \in [n]$ by \eqref{eq:alpha->0}, it follows that
\begin{align}
    \Var\big(q_i(\pi(k-1))\big)
    &\leq \frac{k\mu}{N^2}\sum_{j=1}^{k-1}\big\|e_i^\top A^{j}\big\|_2^2
    \leq \frac{k\mu}{N}\tau(k). \label{eq:q tau bound}
\end{align}

Since $X_{i,j}\in\{0,1\}$ and $\E\big[X_{i,j}(k)\mid\pi(k-1)\big]=q_i(\pi(k-1))$,
\begin{align}
    &\begin{aligned}
        \frac1m\|\xi(k)\|_2^2
        &=\frac1m\sum_{i=1}^n\sum_{j=1}^m
            \bigl(X_{i,j}(k)-q_i(\pi(k-1))\bigr)^2\\
        &=\frac1m \|X(k)\|_1
          -\frac2m\sum_{i=1}^n q_i(\pi(k-1))
              \sum_{j=1}^m X_{i,j}(k)
          +\big\|q(\pi(k-1))\big\|_2^2.
    \end{aligned}\nonumber
\end{align}
Thus,
\begin{align}
        &\frac1m\E\Big|
        \|\xi(k)\|_2^2-\|X(k)\|_1
    \Big|
    \le 3\E\big\|q(\pi(k-1))\big\|_2^2.
    \label{eq:yxnfwe8v6}
\end{align}
By (\ref{eq:q bound}) and \eqref{eq:q tau bound},
\begin{align}
    \E \big\|q(\pi(k-1))\big\|_2^2
    \le \frac{k}{N} \left( n \mu \tau(k)
       +\frac{ k n \mu^2}{N} \right) \lesssim\tau(k)+\mu . \label{eq:yxnfwe8v7}
\end{align}
Lemma \ref{lem:migration-bound} together with \eqref{eq:gamma regime mig condition} implies the right-hand side of  \eqref{eq:yxnfwe8v7} tends to zero.  Moreover, writing $\xi_{i,j}(k)\coloneqq X_{i,j}(k)-q_i(\pi(k-1))$ for $i\in[n]$ and $j\in[N]$,
\begin{align}
    \E\left|\frac1m \|X(k)\|_1 - \|\pi(k)\|_1\right|^2
    &= \E\Bigg|
        \sum_{i=1}^n\sum_{j=1}^m
        \left(\frac1m-\frac1N\right)\xi_{i,j}(k)
        -\frac1N\sum_{i=1}^n\sum_{j=m+1}^N\xi_{i,j}(k)
    \Bigg|^2 \nonumber\\
    &= \sum_{i=1}^n
        \bigg(m\left(\frac1m-\frac1N\right)^2+\frac{N-m}{N^2}\bigg)\alpha_i(k) \nonumber\\
    &= \left(\frac1m-\frac1N\right)\sum_{i=1}^n\alpha_i(k) . \label{eq:yxnfwe8v8}
\end{align}
Here, the second equality follows from the conditional independence and centering of the coordinates of $\xi(k)$ given $\pi(k-1)$.
Combining \eqref{eq:yxnfwe8v6}--\eqref{eq:yxnfwe8v8} and using $n\mu\to\lambda>0$ completes the proof. 
\end{proof}

\begin{lemma}\label{lem:binomial-moments}
For any $i \in [n]$, integer $\ell\ge2$ and $N\ge\ell$,
\begin{align*}
    \E\big[\pi_i(k)^\ell \, \big|\, \pi(k-1)\big]
    &=
    q_i(\pi(k-1))^\ell
    +\frac{1}{N} \binom{\ell}{2}
        q_i(\pi(k-1))^{\ell-1}
        \bigl(1-q_i(\pi(k-1))\bigr)
    +R_{i, \ell}(k),
\end{align*}
where the remainder satisfies
\[
    |R_{i,\ell}(k)|
    \le \frac{C_\ell}{N^2}q_i(\pi(k-1)) . 
\]
Here, $C_\ell$ is a constant depending only on $\ell$.
\end{lemma}

\begin{proof}
The claim follows from the formula
\begin{align}
    \E\big[\pi_i(k)^\ell \, \big|\, \pi(k-1)\big]
    =
    \frac1{N^\ell}
    \sum_{j=1}^{\ell}
        S(\ell, j)
        (N)_j\,q_i(\pi(k-1))^j, \label{eq:binomial formula expansion}
\end{align}
where   $(N)_j \coloneqq N(N-1)\cdots(N-j+1)$ and $S(\ell,j)$ is the Stirling number of the second kind. The right-hand side is dominated by terms $j = \ell$ and $j = \ell-1$, for which we have
\begin{align*}
&(N)_\ell
    =N^\ell-\binom{\ell}{2}N^{\ell-1}
        +O_\ell(N^{\ell-2}),
&
    (N)_{\ell-1}
    =N^{\ell-1}+O_\ell(N^{\ell-2}) , 
\end{align*}
along with
\begin{align*}
    & S(\ell,\ell) = 1, && S(\ell,\ell-1) =  \binom{\ell}{2}  .
\end{align*}\end{proof}

\begin{proof}[Proof of Lemma \ref{lem:gamma moments}]
We show inductively that for any $\ell\in\mathbb N$,
\begin{align}
      \max_{j \in [k]} \bigg| \E \|\pi(j)\|_1^\ell  - \left(\frac{j}{N}\right)^\ell\prod_{r=0}^{\ell-1}\left(\lambda+\frac r2\right) \bigg| \longrightarrow 0 \label{eq:gamma moment} .\end{align}
Since $k/N\to t$, the result follows from
\eqref{eq:gamma moment} by the method of moments.

For $\ell = 1$, \eqref{eq:pi recursion} gives 
\begin{gather*}
    \E\|\pi(j)\|_1 =\frac n2\bigg(1-\left(1-\frac{2\mu}{N}\right)^j\bigg) , \qquad j \in [k] . \end{gather*}
Hence,
\begin{gather*}
\max_{j \in [k]} \left| \E\|\pi(j)\|_1 - \frac{\lambda j}{N} \right| \leq \frac{k}{N} \left( |n \mu - \lambda| + C n \mu^2  \frac{k}{N} \right) \longrightarrow 0 .  \end{gather*}
Now, let $\ell \geq 2$ and assume \eqref{eq:gamma moment} holds for all lower orders. 
For notational simplicity, we prove 
\begin{align} \label{eq:pi moment k}
    \E\|\pi(k)\|_1^\ell
    -\left(\frac{k}{N}\right)^\ell
    \prod_{r=0}^{\ell-1}\left(\lambda+\frac r2\right)
    \longrightarrow 0 . 
\end{align}
Since all bounds and error estimates below hold uniformly when $k$ is replaced by any $j\in[k]$, this argument establishes \eqref{eq:gamma moment}.

By conditional independence,
\begin{align}
    \E\big[\|\pi(k)\|_1^\ell \, \big| \, \pi(k-1)\big]
    &=
    \sum_{\substack{\ell_1,\ldots,\ell_n \geq 0\\
                    \ell_1+\cdots+\ell_n=\ell}}
    \frac{\ell!}{\ell_1!\cdots\ell_n!}
    \prod_{i=1}^n
    \E\big[\pi_i(k)^{\ell_i}\,\big|\, \pi(k-1)\big]. \nonumber 
\end{align}
Applying Lemma \ref{lem:binomial-moments}, we have
\begin{align}
    \prod_{i=1}^n\E\big [\pi_i(k)^{\ell_i}\, \big|\, \pi(k-1)\big]
    &=
    \prod_{i=1}^n q_i^{\ell_i}
    +\sum_{\substack{i\in[n] : \, \ell_i\ge2}} \Bigg[
    \frac1N \binom{\ell_i}{2}q_i^{\ell_i-1}(1-q_i)
    \prod_{j \ne i}q_j^{\ell_j} \Bigg]
    + R_{\boldsymbol \ell}(k), \label{b8qiwe}
\end{align}
where $q_i$  is shorthand for $q_i(\pi(k-1))$, $\boldsymbol{\ell} \coloneqq (\ell_1, \ldots, \ell_n)$, and the remainder satisfies
\[
|R_{\boldsymbol{\ell}}(k)| \leq \frac{C_\ell}{N^2} \prod_{i \in [n] : \, \ell_i \geq 1}  \hspace{-.2cm} q_i . 
\]
Summing the leading terms in \eqref{b8qiwe}, the multinomial theorem gives 
\[
\big( {\bf 1}_n^\top q(\pi(k-1)) \big)^\ell = \sum_{\substack{\ell_1,\ldots,\ell_n\geq 0\\
                    \ell_1+\cdots+\ell_n=\ell}}
    \frac{\ell!}{\ell_1!\cdots\ell_n!} \prod_{i=1}^n q_i^{\ell_i} .   
\]
Next, for each $i \in [n]$,
\begin{align*}
    \sum_{\substack{\ell_1,\ldots,\ell_n \geq 0\\
                     \ell_1+\cdots+\ell_n=\ell}} \hspace{-.15cm} \Bigg[  \frac{\ell!}{\ell_1!\cdots\ell_n!}
    \binom{\ell_i}{2}
    q_i^{\ell_i-1}(1-q_i) \prod_{j  \neq i } q_j^{\ell_j} \Bigg] 
   & =  \sum_{\substack{\ell_1,\ldots,\ell_n \geq 0 \\
                     \ell_1+\cdots+\ell_n=\ell-2}} \hspace{-.1cm} \Bigg[\binom{\ell}{2}q_i(1-q_i)  \frac{(\ell-2)!}{\ell_1!\cdots\ell_n!} \prod_{j=1}^n q_j^{\ell_j} \Bigg] \\
                     & = \binom{\ell}{2} q_i(1-q_i) \big( {\bf 1}_n^\top  q(\pi(k-1)) \big)^{\ell-2}   . 
\end{align*}
Therefore, 
\begin{align}
    \E\big[\|\pi(k)\|_1^\ell \, \big| \, \pi(k-1)\big]
    = &~\big\|q(\pi(k-1))\big\|_1^\ell 
    \nonumber\\
    &~ +\frac1N\binom{\ell}{2}\big\|q(\pi(k-1))\big\|_1^{\ell-2}
   \Big( \big\|q(\pi(k-1))\big\|_1  - \big\|q(\pi(k-1))\big\|_2^2 \Big) \nonumber \\
    &~ + O_\ell \left(\frac{1}{N^2} \left( \big\|q(\pi(k-1))\big\|_1 +  \big\|q(\pi(k-1))\big\|_1^\ell   \right) \right) .
    \label{eq:gamma conditional moments}
\end{align}

Taking expectations in \eqref{eq:gamma conditional moments} and using  the identity 
\begin{align}   \big\|q(\pi(k-1))\big\|_1
    =\left(1-\frac{2\mu}{N}\right) \|\pi(k-1)\|_1
    + \frac{n\mu}{N}, \label{eq:1'q identity}
\end{align}
which holds as $P$ is doubly stochastic, we obtain
\begin{align}
    \E \|\pi(k)\|_1^\ell ={}&
    \left(1-\frac{2\ell\mu}{N}\right)
    \E\|\pi(k-1)\|_1^\ell+\frac1N\left(\ell n\mu+\binom{\ell}{2}\right)
    \E\|\pi(k-1)\|_1^{\ell-1} \nonumber\\
    &-\frac1N\binom{\ell}{2}
    \E\left[
        \big\|q(\pi(k-1))\big\|_1^{\ell-2}
        \big\|q(\pi(k-1))\big\|_2^2
    \right] \nonumber\\
    &+ O_\ell \left( \frac{1}{N^2} \left( 
         \E\|\pi(k-1)\|_1+\E\|\pi(k-1)\|_1^\ell
    \right) \right).
    \label{eq:gamma moment recursion exact}
\end{align}
 Consequently, as $\E \|\pi(k-1)\|_1$ and $\E \|\pi(k-1)\|_1^{\ell-1}$ are bounded by the inductive hypothesis, 
\[
    \E\|\pi(k)\|_1^\ell \le \left(1+\frac{C_\ell}{N^2}\right)
    \E\|\pi(k-1)\|_1^\ell +\frac{C_\ell}{N}  .
\]
Since $\pi(0)=0$ and  $k \asymp N$, this recursion implies  
\begin{align}
&   \E\|\pi(k)\|_1^\ell\le C_\ell . 
    \label{eq:pi moment bound}
\end{align}

We claim that 
\begin{align} \E \Big[ \big\|q(\pi(k-1))\big\|_1^{\ell-2} \big\|q(\pi(k-1))\big\|_2^2 \Big]     \longrightarrow 0 , \label{eq:q^2 claim}
\end{align}
Then, \eqref{eq:gamma moment recursion exact} and \eqref{eq:pi moment bound} yield
\begin{align}
    \E\|\pi(k)\|_1^\ell
    ={}&
    \left(1-\frac{2\mu \ell}{N}\right)
    \E\|\pi(k-1)\|_1^\ell + \frac1N\left( n\mu \ell+\binom{\ell}{2}\right)     \E\|\pi(k-1)\|_1^{\ell-1} + o_\ell \bigg(\frac1N\bigg) . \nonumber 
\end{align}
As $\mu \rightarrow 0$, this reduces to
\begin{align}
    \E\|\pi(k)\|_1^\ell  - \E \|\pi(k-1)\|_1^\ell
    ={}& \frac1N\left( n\mu \ell+\binom{\ell}{2}\right)     \E\|\pi(k-1)\|_1^{\ell-1} + o_\ell \bigg(\frac1N\bigg) .  
\end{align}
Thus, by the induction hypothesis,
\begin{align}
    \E\|\pi(k)\|_1^\ell
    &= \sum_{j=1}^k \left( \E\|\pi(j)\|_1^\ell - \E\|\pi(j-1)\|_1^\ell \right) \nonumber \\ &=
    \frac1N\left(n \mu \ell+\binom{\ell}{2}\right) 
    \sum_{j=1}^{k-1}
    \E \|\pi(j)\|_1^{\ell-1}
    +o_\ell(1)   \nonumber  \\
    &=
    \frac{1}{N} \bigg( \lambda \ell+\binom{\ell}{2} \bigg)
    \sum_{j=1}^{k-1} 
    \left(\frac jN\right)^{\ell-1}
    \prod_{r=0}^{\ell-2}\left(\lambda+\frac r2\right)
    +o_\ell(1) . 
\end{align}
Finally, \eqref{eq:pi moment k} follows from the approximation
\begin{align} \label{eq:integral approx}
\frac1N \sum_{j=1}^{k-1} \left(\frac jN\right)^{\ell-1} = \int_{0}^{k/N} x^{\ell -1} \, dx + O_\ell\bigg(\frac1N\bigg) = \frac{1}{\ell} \bigg(\frac{k}{N}\bigg)^\ell +  O_\ell\bigg(\frac1N\bigg) . 
\end{align}

It remains to prove \eqref{eq:q^2 claim}. Using the bound $\big\|q(\pi(k-1))\big\|_2^2\le{\bf1}_n^\top q(\pi(k-1))$ and  H\"older's inequality,  
\begin{align*}
    \E \Big[ \big\|q(\pi(k-1))\big\|_1^{\ell-2} \big\|q(\pi(k-1))\big\|_2^2 \Big]  
    & \leq  \E \bigg[ \big\|q(\pi(k-1))\big\|_1^{\ell(\ell-2)/(\ell-1)} \big\|q(\pi(k-1))\big\|_2^{2/(\ell-1)} \bigg]   \\
    & \leq  \left( \E \big\|q(\pi(k-1))\big\|_1^\ell \right)^{(\ell-2)/(\ell-1)} \Big( \E  \|q(\pi(k-1))\big\|_2^2 \Big)^{1/(\ell-1)} .
\end{align*}
By \eqref{eq:1'q identity} and \eqref{eq:pi moment bound}, the first factor on the right-hand side is bounded (recall  all bounds hold uniformly when $k$ is replaced by any $j\in[k]$). Moreover, Lemma \ref{lem:migration-bound} and \eqref{eq:yxnfwe8v7}  imply
\begin{align}
        \E\big\|q(\pi(k-1))\big\|_2^2
    \longrightarrow0,\label{(v2rh27893}
\end{align}
establishing \eqref{eq:q^2 claim} and completing the proof.
\end{proof}

Lemma \ref{lem:gamma-quadratic-forms} is a consequence of the following result:

\begin{lemma}\label{lem:gamma-spatial-averaging}
Adopt the assumptions of Theorem \ref{thrm:gamma-bulk}. Let $b\in\mathbb R^n$ be deterministic with $\|b\|_\infty\le1$. Then,
\[
     \frac1{n\mu}\E\big|b^\top J_nV(k)\big| =  \frac1{n\mu} \E\left|
        \sum_{i=1}^n b_iV_i(k) - \frac1n \|V(k)\|_1 \sumin b_i \right|\longrightarrow0 ,
\]
where $J_n = I_n-n^{-1}{\bf 1}_n{\bf 1}_n^\top$. 
\end{lemma}

\begin{proof}
By the definition of $V(k)$ and the triangle inequality,
\begin{align}
    \frac1{n\mu} \E\big|b^\top J_nV(k)\big| & \leq \frac1{n\mu} \E \big|b^\top J_n q(\pi(k-1))\big| + \frac1{n\mu} \E \left|\sumin (J_n b)_i q_i(\pi(k-1))^2 \right| \nonumber  \\
    & \leq \frac1{n\mu} \left(   \E \big|b^\top J_n q(\pi(k-1))\big|^2 \right)^{1/2} + \frac2{n\mu}  \E \big\|q(\pi(k-1))\big\|_2^2 ,   \label{&SAH2}
\end{align}
where the second inequality uses Jensen's inequality and the bound $\|J_n b\|_\infty \leq 2$. The second term on the right-hand side tends to zero by \eqref{eq:mu->0 asymp} and \eqref{(v2rh27893}.

We bound the first term similarly to  \eqref{eq:q:var decomp A MDS}--\eqref{eq:q tau bound}:
\begin{align*}
    \E\big|b^\top J_nq(\pi(k-1))\big|^2
    &=\E\big|b^\top J_n\eta(k)\big|^2\\
    &=\frac1N\sum_{j=1}^{k-1}
        b^\top J_nA^{k-j}\operatorname{Diag}(\alpha(j))
        (A^{k-j})^\top J_nb\\
    &\leq\frac{k\mu}{N^2}\sum_{j=1}^{k-1}\big\|b^\top J_nA^j\big\|_2^2.
\end{align*}
Applying \eqref{`qd7y8`3wef2} and using $\|b\|_2^2\leq n$, we obtain
\begin{equation}
     \E\big|b^\top J_nq(\pi(k-1))\big|^2
    \lesssim \frac{k}{N} \cdot \frac{n\mu}{\mu-\lambda_2(\Omega+\Omega^\top)}
    \longrightarrow0. \label{eq:werty}
\end{equation}
Thus, the first term on the right-hand side of \eqref{&SAH2} also tends to zero, completing the proof.
\end{proof}

\begin{proof}[Proof of Lemma \ref{lem:gamma-quadratic-forms}] It suffices to consider real,  symmetric matrices $B$, as the general case follows by decomposing $B$ into its real and imaginary parts.

Let $B^{(i)}$ denote the $i$-th $m\times m$ diagonal block of $B$.
By \eqref{eq:xi_cond}, \eqref{eq:conditional-QF-variance},
and \eqref{eq:alpha->0},
\begin{align}
    \frac1{(mn\mu)^2}\E\left|
        \xi(k)^\top B\xi(k)-\sumin V_i(k)\mathrm{tr}B^{(i)}
    \right|^2
    \leq \frac1{mn^2\mu^2}\sumin\alpha_i(k)
    \leq \frac{k}{Nm n\mu}\longrightarrow0. \label{jkadx0}
\end{align}
Since $\big|\mathrm{tr}B^{(i)}\big|\leq m$ and
$\sumin\mathrm{tr}B^{(i)}=\mathrm{tr}B$, applying
Lemma \ref{lem:gamma-spatial-averaging} yields
\begin{align}
    \frac1{mn\mu}\E\left|
        \sumin V_i(k)\mathrm{tr}B^{(i)}
        -\frac{1}{n}\|V(k)\|_1 \mathrm{tr} B
    \right|\longrightarrow0.
\end{align}
Finally, taking $B=I_{mn}$ in \eqref{jkadx0} gives
\begin{align}
       \frac1{(mn\mu)^2}\E\left|
        \|\xi(k)\|_2^2-m\|V(k)\|_1
    \right|^2\longrightarrow0. \label{jkadx1}
\end{align}
Since $(mn)^{-1} |\mathrm{tr}B|\leq1$, the lemma follows from
\eqref{jkadx0}--\eqref{jkadx1} and Jensen's inequality.
\end{proof}

\section{Proof of Theorem \ref{thrm:uep-bulk}}

Theorem \ref{thrm:uep-bulk} follows from Lemmas \ref{lem:uep-moments2} and \ref{lem:uep-quadratic-forms}:

\begin{lemma}\label{lem:uep-moments2}
Under the assumptions of Theorem \ref{thrm:uep-bulk}, for any bounded, continuous $f: \mathbb{R}_{\geq 0}\to\mathbb R$,
\[
    \frac1{mn\mu}\E\left[
        \|\xi(k)\|_2^2 \hspace{.1em}
        f\left(\frac{1}{p\mu}\|\xi(k)\|_2^2\right)
    \right]
    \longrightarrow
    \frac2\gamma\int_0^\infty
        f(x)e^{-2x/(\gamma t)}\,dx.
\]    
\end{lemma}

\begin{lemma}\label{lem:uep-quadratic-forms}
The conclusion of Lemma \ref{lem:gamma-quadratic-forms}
also holds under the assumptions of Theorem \ref{thrm:uep-bulk}.
\end{lemma}

\begin{proof}[Proof of Theorem \ref{thrm:uep-bulk}]
By Lemma \ref{lem:within-deme-reduction}, it suffices to identify the LSD of $\mu^{-1}Q=(p\mu)^{-1}\Xi\Xi^\top$.

For $\ell \in [p]$, let $\mathcal{G}_\ell \coloneqq \sigma\big(\xi^{(1)},\ldots,\xi^{(\ell)}\big)$, $\E_\ell[\, \cdot \,] \coloneqq \E[\,\cdot\, | \mathcal{G}_\ell],$
and 
\[
    Z_\ell\coloneqq (\E_\ell - \E_{\ell-1}) s(z) = \frac{1}{mn} (\E_\ell - \E_{\ell-1})\left( \tr R(z) -  \tr R^{(\ell)}(z)\right) , 
\]
where $\mathcal G_0 \coloneqq \emptyset$ and $s(z)$, $R(z)$, and $R^{(\ell)}(z)$ are defined  as in the proof of Theorem \ref{thrm:gamma-bulk}.  Then, $\{Z_\ell\}_{\ell \in [p]}$ forms a martingale difference sequence with respect to $\{\mathcal{G}\}_{\ell \in [p]}$, and we have the decomposition
\begin{align}
    s(z) - \E s(z) = \sum_{\ell =1}^p Z_\ell . 
    \label{eq:uep mds}
\end{align}
By Lemma 2.6 of \cite{silverstein1995empirical}, 
\begin{align}
    |Z_\ell|  \leq \frac{2}{mn} \left|\tr R(z) -\tr R^{(\ell)}(z)\right|\leq  \frac{2}{m n \operatorname{Im} z} . \label{g0g1}
\end{align}
Moreover, by Jensen's inequality, the identity  
\[
    R(z)-R^{(\ell)}(z)
    =-\frac1{p\mu}
        R(z)\xi^{(\ell)}(k)\xi^{(\ell)}(k)^\top R^{(\ell)}(z) , 
\]
and the bounds $\|R(z)\|_2 \leq (\operatorname{Im} z)^{-1}$ and $\big\|R^{(\ell)}(z)\big\|_2 \leq (\operatorname{Im} z)^{-1}$ we obtain
\begin{align}
    \E_{\ell-1}| Z_\ell|^2 &\leq \frac{1}{(mn)^2}  \E_{\ell-1} \Big| \E_\ell \Big[ \tr R(z) -  \tr R^{(\ell)}(z) \Big] \Big|^2 \nonumber  \\ 
    & \leq \frac{1}{(mn)^2}  \E_{\ell-1}  \Big| \tr R(z) -  \tr R^{(\ell)}(z)\Big|^2  \nonumber \\
    &\leq \frac{1}{(mn p \mu )^2 (\operatorname{Im} z)^4} \E\big\|\xi^{(\ell)}(k)\big\|_2^4 \nonumber
   \\ &  \lesssim \frac{1}{m n p  (\operatorname{Im} z)^4} . \label{g0g}
\end{align}
Here, the final inequality follows from Lemma \ref{lem:uep-moments2} and \eqref{eq:uep asymp}.

Applying Freedman's inequality (Theorem 1.1 of \cite{tropp2011freedman}) to the real and imaginary parts of \eqref{eq:uep mds}, together with
\eqref{g0g1} and \eqref{g0g}, yields
\begin{align}
    \P\big(|s(z)-\E s(z)|>\varepsilon\big)
    \leq 4 \exp\Big(\hspace{-.2em}-c_{z} \min\big(\varepsilon, \varepsilon^2\big) m n \Big) . 
    \label{eq:uep-resolvent-concentration}
\end{align}
Thus,
\[
    s(z)-\E s(z)   \overset{\P}{\longrightarrow} 0.
\]
Furthermore, if $mn/\log p\to\infty$, the convergence holds almost surely
by the Borel--Cantelli lemma.

Next, we identify the limit of $\E s(z)$. Since $|s(z)|\leq(\operatorname{Im}z)^{-1}$,
\eqref{eq:uep-resolvent-concentration} implies
$s(z)-\E s(z)\to0$ in $L^1$. Hence, by \eqref{g0g-1},
\[
    \E\left|\frac1{mn}\tr R^{(1)}(z)-\E s(z)\right|
    \longrightarrow0.
\]
Since $R^{(1)}(z)$ is independent of $\xi^{(1)}(k)$ and
$\E\big\|\xi^{(1)}(k)\big\|_2^2 \lesssim mn\mu$, Lemma \ref{lem:uep-quadratic-forms}
gives
\begin{align}
    \frac1{mn\mu}\E\left|
        \xi^{(1)}(k)^\top R^{(1)}(z)\xi^{(1)}(k)
        -\big\|\xi^{(1)}(k)\big\|_2^2\,\E s(z)
    \right|\longrightarrow0. \nonumber
\end{align}
Combining this bound with \eqref{eq:trace identity} and
Lemma \ref{lem:resolvent-fraction} (stated below), we obtain
\begin{align}
    1 + z\E s(z)
    = \frac1{mn\mu}\E\left[
        \frac{\big\|\xi^{(1)}(k)\big\|_2^2 \, \E s(z)}
             {1+(p\mu)^{-1}\big\|\xi^{(1)}(k)\big\|_2^2\,\E s(z)}
    \right]+o(1).
    \label{eq:uep-mean-equation}
\end{align}

\begin{align}
    \operatorname{Im}\left(\frac{1}{\mu^{-1} \lambda_i(Q) - z}\right) = \frac{\operatorname{Im} z}{|\mu^{-1} \lambda_i(Q) - z|^2} \geq \frac{\operatorname{Im} z}{|\mu^{-1} \lambda_i(Q) - z|^2} 
\end{align}

Using Jensen's inequality,
\begin{align}
 \operatorname{Im} s(z) &= \int \frac{\operatorname{Im} z}{|\mu^{-1}\lambda - z|^2} d\nu_{ Q}(\lambda) \nonumber \geq  \operatorname{Im} z \left( \int \big| \mu^{-1} \lambda - z \big| d\nu_{ Q}(\lambda) \right)^{\raisebox{-0.2ex}{$\scriptstyle -2$}} \nonumber\\ 
 & \geq  \frac{\operatorname{Im}  z}{ \big(\mu^{-1} s(z) + |z| \big)^2 } . \nonumber
\end{align}
By a second application of Jensen's inequality, 
\begin{align}
 \operatorname{Im} \E s(z) &  \geq  \frac{\operatorname{Im} z}{ \big(\mu^{-1} \E s(z) + |z|\big)^2} \gtrsim  \frac{\operatorname{Im} z}{(1 + |z|)^2}, \label{g0g0g}
\end{align}
where the second inequality follows from Lemma \ref{lem:uep-moments2}, which implies
\[
\frac{1}{\mu}\E s(z) = \frac{1}{mn\mu} \E \tr Q =  \frac{1}{mn\mu} \E \big\|\xi^{(1)}(k)\big\|_2^2 \lesssim 1 . 
\]

 Since $|\E s(z)|$ is bounded,
consider any convergent subsequence: $\E s(z)\to u$.
By \eqref{g0g0g}, $u\in\mathbb C^+$.
The bound $|1+x\E s(z)|\geq\operatorname{Im}z/|z|$ from the proof
of Lemma \ref{lem:resolvent-fraction} passes to the limit for each
$x\geq0$. Hence, along this subsequence,
\[
    \sup_{x\geq0}
    \left|\frac{\E s(z)}{1+x\E s(z)}-\frac{u}{1+xu}\right|
    \leq
    \left(\frac{|z|}{\operatorname{Im}z}\right)^2
    |\E s(z)-u|
    \longrightarrow0.
\]
Since $\E\|\xi^{(1)}(k)\|_2^2/(mn\mu)\leq C$, replacing $\E s(z)$
by $u$ inside the expectation in \eqref{eq:uep-mean-equation}
incurs an $o(1)$ error. Applying Lemma \ref{lem:uep-moments2}
to the real and imaginary parts of $x\mapsto u/(1+xu)$ gives
\[
    1+zu=\frac2\gamma\int_0^\infty
        \frac{u}{1+xu}e^{-2x/(\gamma t)}\,dx.
\]
Dividing by $u$ shows that $u$ satisfies \eqref{eq:uep stieltjes}.

To establish uniqueness, take imaginary parts in
\eqref{eq:uep stieltjes}. Any solution $u\in\mathbb C^+$ satisfies
\[
    \frac2\gamma\int_0^\infty
        \frac{x|u|^2}{|1+xu|^2}e^{-2x/(\gamma t)}\,dx
    =1-\frac{|u|^2\operatorname{Im}z}{\operatorname{Im}u}<1.
\]
If $u_1$ and $u_2$ were distinct solutions in $\mathbb C^+$,
subtracting their equations and cancelling $u_1-u_2$ would give
\[
    1=\frac2\gamma\int_0^\infty
        \frac{x u_1u_2}{(1+xu_1)(1+xu_2)}
        e^{-2x/(\gamma t)}\,dx.
\]
By Cauchy--Schwarz and the preceding bound, the right-hand side
has modulus strictly less than one, a contradiction.
Thus $\E s(z)\to\bar s(z)$ for every $z\in\mathbb C^+$, where
$\bar s(z)$ is the unique solution of \eqref{eq:uep stieltjes}
in $\mathbb C^+$.

Finally, taking $z=iy$ in \eqref{g0g0g} gives
\[
    \frac{y^2}{(C+y)^2}
    \leq y\operatorname{Im}\bar s(iy)\leq1.
\]
Hence $y\operatorname{Im}\bar s(iy)\to1$ as $y\to\infty$.
The Stieltjes continuity theorem therefore identifies $\bar s$
as the transform of a probability measure on $[0,\infty)$.
Together with \eqref{eq:uep-resolvent-concentration} on a countable
dense subset of $\mathbb C^+$, this gives weak convergence of the
ESD in probability, and almost surely when $mn/\log p\to\infty$.
\end{proof}

\begin{lemma}\label{lem:resolvent-fraction}
Let $s_1(z)$ and $s_2(z)$ be Stieltjes transforms of finite, nonnegative
measures $\nu_1$ and $\nu_2$ on $[0,\infty)$. For any $z\in\mathbb C^+$,
\[
    \left|\frac{s_1(z)}{1+s_1(z)}-\frac{s_2(z)}{1+s_2(z)}\right|
    \leq \left(\frac{|z|}{\operatorname{Im}z}\right)^2 
    \big|s_1(z)-s_2(z)\big|.
\]
\end{lemma}

\begin{proof}
By definition of the Stieltjes transform, for $i \in \{1,2\}$, 
\begin{align*}
& z s_i(z)=\int_0^\infty \frac{z}{\lambda-z}\,d\nu_i(\lambda) = \int_0^\infty \frac{\lambda}{\lambda - z} d\nu_i(\lambda) - \nu_i([0,\infty)) .
\end{align*}
It follows that the imaginary part of $z s_i(z)$ is nonnegative: 
\begin{align*}
    &        \operatorname{Im}\big(zs_i(z)\big)
    =\int_0^\infty \frac{\lambda\operatorname{Im}z}{|\lambda-z|^2}\,d\nu_i(\lambda)
    \geq0 . 
\end{align*}
Consequently,
 \[ |1 + s_i(z)| = \frac{1}{|z|} \mathrm{Im}\big(z(1+s_i(z))\big)
\geq \frac{\operatorname{Im}z }{|z|},
\]
from which the claim follows.
\end{proof}

\begin{lemma}\label{lem:uep-moments}
Under the assumptions of Theorem \ref{thrm:uep-bulk},
for any bounded, continuous $f: \mathbb R_{\geq 0} \to\mathbb R$,
\[
    \frac1{n\mu}\E\left[
        \|\pi(k)\|_1
        f\left(\frac{m}{p\mu}\|\pi(k)\|_1\right)
    \right]
    \longrightarrow
    \frac2{\gamma}\int_0^\infty
        f(x)e^{-2x/(\gamma t)}\,dx.
\]
\end{lemma}

\begin{proof}[Proof of Lemma \ref{lem:uep-moments2}]
    Let
\[
    A=\frac1m\|\xi(k)\|_2^2,\qquad
    B=\frac1m\|X(k)\|_1,\qquad
    C=\|\pi(k)\|_1.
\]
It suffices to establish the result for
$f\in C_c^2([0,\infty))$ and $f\equiv1$, since these determine
weak convergence of finite measures. Set
\[
    g(x)=xf\left(\frac{m}{p\mu}x\right).
\]
Since $m/(p\mu)\to\gamma$, both $g'$ and $g''$ are uniformly
bounded. By \eqref{eq:yxnfwe8v6} and \eqref{eq:yxnfwe8v7},
\[
    \E|g(A)-g(B)|
    \lesssim \E\|q(\pi(k-1))\|_2^2
    \lesssim n\mu(\tau(k)+\mu)
    =o(n\mu).
\]
Moreover, since $\E[B\mid\pi(k)]=C$, Taylor's theorem,
\eqref{eq:yxnfwe8v8}, and \eqref{eq:alpha->0} give
\[
    |\E g(B)-\E g(C)|
    \lesssim \E|B-C|^2
    \lesssim \frac{n\mu}{m}
    =o(n\mu).
\]
Consequently,
\[
    \frac1{n\mu}|\E g(A)-\E g(C)|\longrightarrow0.
\]
The result follows from Lemma~\ref{lem:uep-moments}.
\end{proof}

\begin{proof}[Proof of Lemma \ref{lem:uep-moments}]
Analogous to the proof of Lemma \ref{lem:gamma moments}, we show inductively that for any $\ell\in\mathbb N$,
\begin{align}
    \max_{j \in [k]} \bigg|\frac1{n\mu}\E\|\pi(j)\|_1^\ell
    - \frac{(\ell-1)!}{2^{\ell-1}} \left(\frac jN\right)^\ell \bigg|
    \longrightarrow0.
    \label{eq:uep-moments}
\end{align}
For $\ell=1$, this follows from  \eqref{eq:pi recursion} and the bound
\[
 \max_{j \in [k]}   \left|
       \frac{1}{2\mu}\bigg(1-\left(1-\frac{2\mu}{N}\right)^j\bigg)  -\frac jN
    \right|
    \lesssim\frac{k^2}{N^2} \cdot \mu
    \longrightarrow0.
\]
Now, let $\ell\ge2$ and assume \eqref{eq:uep-moments}
holds for all lower orders. 

Under \eqref{eq:uep asymp}, the arguments establishing  \eqref{eq:pi moment bound} and  \eqref{eq:q^2 claim} yield 
\begin{align}
  &  \E\|\pi(k)\|_1^\ell
    \leq C_\ell \hspace{.1em}  n\mu , 
    && \frac1{n\mu}\E\left[
        \big\|q(\pi(k-1))\big\|_1^{\ell-2}
        \big\|q(\pi(k-1))\big\|_2^2
    \right]
    \longrightarrow0. \nonumber 
\end{align}
Combining these bounds with \eqref{eq:gamma moment recursion exact}, we obtain
\begin{align}
    \E\|\pi(k)\|_1^\ell
    ={}&
    \left(1-\frac{2\mu \ell}{N}\right)
    \E\|\pi(k-1)\|_1^\ell + \frac1N\left( n\mu \ell+\binom{\ell}{2}\right)     \E\|\pi(k-1)\|_1^{\ell-1} + o_\ell \bigg(\frac{n\mu}{N}\bigg) . \nonumber 
\end{align}
As $n \mu \rightarrow 0$, this reduces to
\begin{align}
    \frac1{n\mu}\left(
        \E\|\pi(k)\|_1^\ell
        -\E\|\pi(k-1)\|_1^\ell
    \right)
    =
    \frac{1}{Nn\mu}\binom{\ell}{2}
    \E\|\pi(k-1)\|_1^{\ell-1}
    +o_\ell\left(\frac1N\right).
    \label{eq:uep telescope}
\end{align}
Thus, by the induction
hypothesis, 
\begin{align}
    \frac1{n\mu}\E\|\pi(k)\|_1^\ell &=
    \frac1{Nn\mu}\binom{\ell}{2}
    \sum_{j=0}^{k-1}
    \E\|\pi(j)\|_1^{\ell-1}
    +o_\ell(1)      \nonumber \\
    &=
    \frac{(\ell-2)!}{ 2^{\ell-2}} \binom{\ell}{2} \cdot \frac1N
    \sum_{j=0}^{k-1}
    \left(\frac jN\right)^{\ell-1}
    +o_\ell(1) \nonumber \\
    &= \frac{(\ell-1)!}{2^{\ell-1}}  \left(\frac kN\right)^\ell + o_\ell(1) , 
\end{align}
where the last equality follows from \eqref{eq:integral approx}. Since all bounds and error estimates above hold uniformly when $k$ is replaced by any $j\in[k]$, this  establishes \eqref{eq:uep-moments}.

By \eqref{eq:uep-moments}, the $\ell$-th moment of the size-biased distribution
of $m(p \mu)^{-1} \|\pi(k)\|_1$ satisfies
\begin{align}
     \sum_{j=0}^{Nn} \left(\frac{m}{ p\mu} \right)^\ell \left( \frac{j}{N}\right)^{\ell+1} \frac{\P(\|\pi(k)\|_1 = j/N)}{\E \|\pi(k)\|_1} &=     \left(\frac{m}{p\mu}\right)^{\ell}
    \frac{\E\|\pi(k)\|_1^{\ell+1}}{\E\|\pi(k)\|_1}
    \longrightarrow
    \ell!\left(\frac{\gamma t}{2}\right)^{\ell}. 
\end{align}
The size-biased distribution therefore converges weakly to
$\operatorname{Exp}(2/(\gamma t))$ by the method of moments.
The Portmanteau theorem completes the proof.
\end{proof}

Lemma \ref{lem:uep-quadratic-forms} is a consequence of the
following result:

\begin{lemma}\label{lem:uep-spatial-averaging}
The conclusion of Lemma \ref{lem:gamma-spatial-averaging}
also holds under the assumptions of Theorem \ref{thrm:uep-bulk}.
\end{lemma}

\begin{proof}
Given Lemma \ref{lem:migration-bound}, \eqref{eq:yxnfwe8v7}, and \eqref{&SAH2},  it suffices to show that 
\begin{align}
    \frac1{n\mu}\E\big|b^\top J_nq(\pi(k-1))\big|
   \longrightarrow 0 . 
    \label{eq:uep-spatial-decomp}
\end{align}
Let $\delta > 0$ and define the event
\[ E_\delta \coloneqq  \big\{\big\|q(\pi(k-1))\big\|_1\leq\delta \big\} .\]
Using  $\|J_n b\|_\infty \leq 2$ and the Cauchy-Schwarz inequality, we obtain
\begin{align}
    \frac1{n\mu}\E\big|b^\top J_nq(\pi(k-1))\big|
    \leq{}&
    \frac2{n\mu}\E\Big[
        \big\|q(\pi(k-1))\big\|_1\,\mathrm{I}(E_\delta)
    \Big] \nonumber\\
    &+\frac1{n\mu}
    \left(
        \E\big|b^\top J_nq(\pi(k-1))\big|^2
        \hspace{.15em} \P(E_\delta^c)
    \right)^{1/2}.
    \label{eq:werty2}
\end{align}

Since $m/(p\mu)\to\gamma>0$, Lemma \ref{lem:uep-moments} and the Portmanteau theorem give 
\begin{align}
\lim_{\delta \rightarrow 0} \limsup_{p \rightarrow \infty} \frac1{n\mu}\E\left[
        \|\pi(k-1)\|_1\,
        \mathrm{I}\big(\|\pi(k-1)\|_1\leq\delta\big)
    \right]
     = 0 . \nonumber
\end{align}
By \eqref{eq:1'q identity}, this implies
\begin{align}
\lim_{\delta \rightarrow 0} \limsup_{p \rightarrow \infty} \frac1{n\mu}\E\Big[
        \big\|q(\pi(k-1))\big\|_1\,
        \mathrm{I}(E_\delta)
    \Big]
     = 0 . 
 \label{eq:uep-small-mass}
\end{align}
To bound the second term on the right-hand side of \eqref{eq:werty2}, we use Markov's inequality and \eqref{eq:uep-moments}:
\begin{align}
    \P(E_\delta^c) & \leq \frac{1}{\delta} \hspace{.1em} \E \big\|q(\pi(k-1))\big\|_1  \leq \frac{1}{\delta} \bigg( \E \|\pi(k-1)\|_1 + \frac{n \mu}{N} \bigg)  \lesssim \frac{n\mu}{\delta} . 
    \label{eq:E_deltac bound}
\end{align}
Together with \eqref{eq:werty}, this implies 
\begin{align}
        \frac1{(n\mu)^2}
   \E\big|b^\top J_nq(\pi(k-1))\big|^2  \hspace{.15em}  \P(E_\delta^c)
    \lesssim \frac{1}{\delta\big(\mu-\lambda_2(\Omega+\Omega^\top)\big)}
    \longrightarrow0. \label{eq:werty4}
\end{align}
Combining \eqref{eq:werty2}--\eqref{eq:werty4} establishes \eqref{eq:uep-spatial-decomp}, completing the proof.
\end{proof}

\begin{proof}[Proof of Lemma \ref{lem:uep-quadratic-forms}]
It suffices to consider real, symmetric matrices $B$, as the general
case follows by decomposing $B$ into its real and imaginary parts.

Let $B^{(i)}$ denote the $i$-th $m\times m$ diagonal block of $B$ and define 
\[
\mathcal{Q}(k) \coloneqq  \xi(k)^\top B\xi(k)
        -\sum_{i=1}^n   V_i(k) \mathrm{tr}  B^{(i)} . 
\]
 Since $\|B\|_2\leq1$ and
$\big|\mathrm{tr} B^{(i)} \big|\leq m$,
\[
  |\mathcal{Q}(k)|  \leq\|\xi(k)\|_2^2+m\|V(k)\|_1.
\]
Moreover, \eqref{eq:xi_cond} gives
\begin{align}
    \E\big[\|\xi(k)\|_2^2\mid\pi(k-1)\big]
    =m\|V(k)\|_1
    \leq m\big\|q(\pi(k-1))\big\|_1. \label{eq:p1276}
\end{align}
For $\delta>0$, define $E_\delta$ as in the proof of Lemma \ref{lem:uep-spatial-averaging}. Conditioning on $\pi(k-1)$ and applying the above bounds yields
\begin{align}
    &\frac1{mn\mu}\E\big[
        \left|\mathcal{Q}(k)
        \right|
        \mathrm{I}(E_\delta)
    \big] \leq
    \frac2{n\mu}\E\left[
        \big\|q(\pi(k-1))\big\|_1\,\mathrm{I}(E_\delta)
    \right]. \label{eq:h71}
\end{align}
By \eqref{eq:xi_cond}, Jensen's inequality, and
\eqref{eq:conditional-QF-bound},
\begin{align*}
    \E\big[|\mathcal Q(k)|\mid\pi(k-1)\big]
    &\leq \sqrt{\Var\big(\xi(k)^\top B\xi(k)\mid\pi(k-1)\big)}
    \leq \sqrt{m\|V(k)\|_1}.
\end{align*}
Thus,
\begin{align}
    \frac1{mn\mu}\E\big[ \left| \mathcal{Q}(k)\right| \mathrm{I}(E_\delta^c) \big] &=   \frac1{mn\mu}\E\Big[ \E \big[\left| \mathcal{Q}(k)\right| \, \big| \, \pi(k-1) \big] \mathrm{I}(E_\delta^c) \Big] \nonumber \\ &\leq
    \frac1{\sqrt m n\mu}\E\left[
        \sqrt{\big\|q(\pi(k-1))\big\|_1}\,
        \mathrm{I}(E_\delta^c)
    \right] \nonumber \\    &\leq 
    \frac1{\sqrt m n\mu} \Big( \E
        \big\|q(\pi(k-1))\big\|_1 \P(E_\delta^c) \Big)^{1/2} \nonumber  \\
    &
    \lesssim\frac1{\sqrt{m\delta}} , \label{eq:h72}
\end{align}
where the second inequality uses  \eqref{eq:p1276} and the final inequality follows from \eqref{eq:E_deltac bound}. 
Combining \eqref{eq:h71} and \eqref{eq:h72} with \eqref{eq:uep-small-mass} yields
\begin{align}
    \frac{1}{mn\mu} \E |\mathcal{Q}(k)| \longrightarrow 0  .  \label{eq:uep-conditional-QF}
\end{align}
The proof is completed analogously to the proof of
Lemma \ref{lem:gamma-quadratic-forms}, applying
Lemma \ref{lem:uep-spatial-averaging} in place of
Lemma \ref{lem:gamma-spatial-averaging}.
\end{proof}

\section{Proofs for Section \ref{sec:examples}}\label{sec:grid_proofs}


\begin{proof}[Proof of Theorem~\ref{thrm:grid-outliers}, \eqref{eq:grid-outlier-location}]
Write
\[
    b\coloneqq1-\frac{2\mu}{N},
    \qquad
    \rho_{\min}\coloneqq\min\{\rho_1,\rho_2\},
    \qquad
    \theta_j\coloneqq
    m\lambda_j(\widehat\Sigma(k)).
\]
Since $\kappa_{d^2}\le4(\rho_1+\rho_2)=o(N)$,
the eigenvalues of $A=bP$ are positive for all sufficiently
large parameters. Moreover,
\[
    b\left(1-\frac{\kappa_{ab}}N\right)
    \le
    \exp\left(-\frac{2\mu+\kappa_{ab}}N\right).
\]
Expanding in the eigenbasis from
Proposition~\ref{prop:grid-spectrum}, summing the geometric
series, and using $e^x-1\ge x$, we obtain
\begin{align*}
    \tau(k)
    &\le
    \max_{i\in[n]}
    \sum_{a,b=0}^{d-1}
    \frac{\varphi_{ab}(i)^2}
         {N\bigl(e^{(4\mu+2\kappa_{ab})/N}-1\bigr)}\\
    &\le
    \max_{i\in[n]}
    \sum_{a,b=0}^{d-1}
    \frac{\varphi_{ab}(i)^2}{4\mu+2\kappa_{ab}}\\
    &\le
    \frac1{4\mu d^2}
    +
    \frac1{2\rho_{\min}}
    \sum_{\substack{0\le a,b<d\\(a,b)\ne(0,0)}}
    \frac1{a^2+b^2}\\
    &\lesssim
    \frac1{d^2}+\frac{\log d}{\rho_{\min}}.
\end{align*}
Here we used
$\varphi_{00}(i)^2=d^{-2}$,
$\varphi_{ab}(i)^2\le4d^{-2}$, and
\[
    \kappa_{ab}
    \ge
    \frac{4\rho_{\min}}{d^2}(a^2+b^2).
\]
The final sum is $O(\log d)$, as follows by grouping the
pairs according to $\max\{a,b\}$.
The assumptions therefore give
\begin{align}
    \tau(k)\log d\,\log(d^2p)\longrightarrow0.
    \label{eq:grid-proof-tau}
\end{align}

We next compare the spatially varying variances with their
common approximation. Set
\[
    f_s\coloneqq\frac14(1-b^{2s}),
    \qquad
    D_s\coloneqq\operatorname{Diag}(\alpha(s)).
\]
By Lemma~\ref{lem:recursion},
\[
    \alpha_i(s)
    =
    f_s-\bigl(A\Sigma(s-1)A^\top\bigr)_{ii}.
\]
Iterating the covariance recursion gives
\[
    A\Sigma(s-1)A^\top
    =
    \frac1N\sum_{u=1}^{s-1}
        A^{s-u}D_uA^{s-u}.
\]
As $0\preceq D_u\preceq f_uI\preceq f_sI$ for $u\le s$,
\[
    0\le f_s-\alpha_i(s)
    \le
    \frac{f_s}{N}
    \sum_{h=1}^{s-1}\|e_i^\top A^h\|_2^2
    \le f_s\tau(k),
    \qquad s\le k.
\]
Consequently,
\begin{align}
    (1-\tau(k))f_sI
    \preceq D_s\preceq f_sI,
    \qquad 1\le s\le k.
    \label{eq:grid-proof-variance}
\end{align}

We next identify the comparison spikes.
Combining the covariance recursion with
\eqref{eq:sample-frequency-covariance}, we have
\[
    m\widehat\Sigma(k)
    =
    D_k+\frac mN\sum_{h=1}^{k-1}A^hD_{k-h}A^h.
\]
Define
\[
    B_N
    \coloneqq
    f_kI+\frac mN\sum_{h=1}^{k-1}f_{k-h}A^{2h}.
\]
By \eqref{eq:grid-proof-variance},
\begin{align}
    (1-\tau(k))B_N
    \preceq m\widehat\Sigma(k)\preceq B_N.
    \label{eq:grid-proof-discrete-comparison}
\end{align}
The eigenvectors of $B_N$ are $\varphi_j$, and its
eigenvalues, in decreasing order, are
\[
    d_{j,N}
    \coloneqq
    f_k+\frac mN\sum_{h=1}^{k-1}f_{k-h}
    \left[
        b\left(1-\frac{\kappa_j}N\right)
    \right]^{2h}.
\]

We show that $d_{j,N}$ approximates $\vartheta_j$
uniformly in $j$.
For $\beta>0$, $c\ge\beta$, and $T>0$, define
\[
    F_{\beta,c}(T)
    \coloneqq
    \frac14\int_0^T
        \bigl(1-e^{-\beta(T-u)}\bigr)e^{-cu}\,du,
    \qquad
    F_{\beta,c}(\infty)\coloneqq\frac1{4c}.
\]
Direct integration shows that
\[
    \vartheta_j
    =
    \alpha+
    mF_{4\mu,\,4\mu+2\kappa_j}(t),
\]
including $j=1$ and $t=\infty$.

Put
\[
    T_N\coloneqq\frac{k}{N},
    \qquad
    \beta_N\coloneqq-2N\log b,
    \qquad
    c_{j,N}\coloneqq
    \beta_N-2N\log\left(1-\frac{\kappa_j}N\right).
\]
Since $\kappa_{d^2}/N\to0$,
\[
    \frac{\beta_N}{4\mu}\longrightarrow1,
    \qquad
    \max_j\left|
        \frac{c_{j,N}}{4\mu+2\kappa_j}-1
    \right|\longrightarrow0,
    \qquad
    \max_j\frac{c_{j,N}}N\longrightarrow0.
\]
The quantity $(d_{j,N}-f_k)/m$ is the right Riemann sum
for $F_{\beta_N,c_{j,N}}(T_N)$.
The integrand is decreasing in $u$, and therefore
\[
    0\le
    F_{\beta_N,c_{j,N}}(T_N)
    -\frac{d_{j,N}-f_k}{m}
    \le\frac{f_k}{N}.
\]
For $T_N$ bounded away from zero, integrating over
$0\le u\le\min\{T_N/2,1/c_{j,N}\}$ gives
\[
    F_{\beta_N,c_{j,N}}(T_N)
    \ge C\frac{f_k}{c_{j,N}},
\]
where $C>0$ is independent of $j$.
Thus the Riemann-sum error is relatively $o(1)$,
uniformly in $j$.

Replacing the parameters by their continuous-time values
also introduces a uniform relative $o(1)$ error.
To see this, for $\beta'\ge\beta$ and $v>0$,
\[
    1\le
    \frac{1-e^{-\beta'v}}{1-e^{-\beta v}}
    \le\frac{\beta'}{\beta},
\]
while, for $c'\ge c$,
\[
    \frac c{c'}F_{\beta,c}(T)
    \le F_{\beta,c'}(T)\le F_{\beta,c}(T).
\]
For finite $t$, replacing $T_N$ by $t$ is uniform because,
on time intervals bounded away from zero,
\[
    \partial_TF_{\beta,c}(T)\le\frac{\beta}{4c},
    \qquad
    F_{\beta,c}(T)\ge\frac Cc.
\]
For $t=\infty$, the corresponding uniform estimate is
\[
    \left|4cF_{4\mu,c}(T)-1\right|
    \le C(1+T)e^{-4\mu T},
    \qquad c\ge4\mu.
\]
Together with $f_k\to\alpha$, these estimates give
\[
    \max_{j\in[d^2]}
    \left|\frac{d_{j,N}}{\vartheta_j}-1\right|
    \longrightarrow0.
\]

Define
\[
    B\coloneqq
    \sum_{j=1}^{d^2}
        \vartheta_j\varphi_j\varphi_j^\top.
\]
Since $B_N$ and $B$ have the same eigenvectors,
\eqref{eq:grid-proof-discrete-comparison} implies that,
for some deterministic $e_N\to0$,
\begin{align}
    (1-e_N)B
    \preceq m\widehat\Sigma(k)
    \preceq(1+e_N)B.
    \label{eq:grid-proof-relative-comparison}
\end{align}
The min--max principle therefore gives
\begin{align}
    \max_{j\in[d^2]}
    \left|\frac{\theta_j}{\vartheta_j}-1\right|
    \longrightarrow0.
    \label{eq:grid-proof-spike-comparison}
\end{align}
In particular, \eqref{eq:grid-spike-separation} implies,
for all sufficiently large parameters,
\[
    \theta_r
    \ge\alpha(1+\sqrt\gamma)+\frac{\varepsilon}{2},
    \qquad
    \theta_{r+1}
    \le\alpha(1+\sqrt\gamma)-\frac{\varepsilon}{2}.
\]
Theorem~\ref{thrm:outliers} now applies.
On the supercritical interval,
\[
    0<
    \psi_{\alpha,\gamma}'(\theta)
    =
    1-\frac{\gamma\alpha^2}
             {(\theta-\alpha)^2}
    <1.
\]
Finally, by \eqref{eq:grid-proof-tau} and
Theorem~\ref{thrm:migration-concentration},
$(1+\theta_r)\Delta_\eta\overset{\P}{\longrightarrow}0$.
Thus, \eqref{eq:first-bulk-eigenvalue} gives
\[
    \lambda_{r+1}(\mathbb S)
    \overset{\P}{\longrightarrow}\alpha(1+\sqrt\gamma)^2,
\]
completing the proof of \eqref{eq:grid-outlier-location}.
\end{proof}

\begin{proof}[Proof of Theorem \ref{thrm:grid-outliers}, \eqref{eq:grid-eigenvector-overlap}]
It remains to compare the population eigenspace indexed
by $J$ with the corresponding grid eigenspace.
Let $v_j$ be an orthonormal eigenbasis of
$\widehat\Sigma(k)$, ordered by decreasing eigenvalues,
and write
\[
    P_J\coloneqq\sum_{j\in J}v_jv_j^\top,
    \qquad
    P_J^0\coloneqq\sum_{j\in J}\varphi_j\varphi_j^\top.
\]
Set
\[
    D\coloneqq I+B,
    \qquad
    G\coloneqq I+m\widehat\Sigma(k).
\]
By \eqref{eq:grid-proof-relative-comparison},
\[
    (1-e_N)D\preceq G\preceq(1+e_N)D.
\]
Choose $j_0\in J$ and put
\[
    \zeta\coloneqq1+\vartheta_{j_0},
    \qquad
    \nu_N\coloneqq
    \max_{j\in J}
        \frac{|\vartheta_j-\vartheta_{j_0}|}{\zeta}.
\]
The cluster assumptions give $\nu_N\to0$, and
\eqref{eq:grid-proof-spike-comparison} gives
\[
    \max_{j\in J}|1+\theta_j-\zeta|
    \le C(e_N+\nu_N)\zeta.
\]

Define
\[
    R\coloneqq
    \sum_{\ell\notin J}
    \frac{\sqrt{1+\vartheta_\ell}}
         {\vartheta_\ell-\vartheta_{j_0}}
    \varphi_\ell\varphi_\ell^\top.
\]
The relative separation condition implies
\[
    \|R\|_2\le\frac{C_\delta}{\sqrt\zeta},
    \qquad
    RD^{-1/2}(D-\zeta I)=I-P_J^0.
\]
Hence
\[
    (I-P_J^0)P_J
    =
    RD^{-1/2}(D-G)P_J
    +
    RD^{-1/2}(G-\zeta I)P_J.
\]
The relative matrix bound gives
\[
    D-G=D^{1/2}KD^{1/2},
    \qquad \|K\|_2\le e_N.
\]
Since $D\preceq G/(1-e_N)$,
\[
    \|D^{-1/2}(D-G)P_J\|_2
    \le e_N\|D^{1/2}P_J\|_2
    \le Ce_N\sqrt\zeta.
\]
Also, $D^{-1}\preceq(1+e_N)G^{-1}$, so
\begin{align*}
    \|D^{-1/2}(G-\zeta I)P_J\|_2^2
    &\le
    (1+e_N)
    \max_{j\in J}
        \frac{(1+\theta_j-\zeta)^2}{1+\theta_j}\\
    &\le
    C(e_N+\nu_N)^2\zeta.
\end{align*}
It follows that
\[
    \|(I-P_J^0)P_J\|_2
    \le C_\delta(e_N+\nu_N)\longrightarrow0.
\]
As $P_J$ and $P_J^0$ have the same rank,
\begin{align}
    \|P_J-P_J^0\|_2\longrightarrow0.
    \label{eq:grid-proof-projectors}
\end{align}

Finally, \eqref{eq:grid-proof-spike-comparison}
transfers the cluster assumptions from $\vartheta_j$
to $\theta_j$.
The cluster extension of Theorem~2.6 therefore gives
\[
    \max_{j\in J}
    \left|
        \frac1m\sum_{\ell\in J}
            |u_j^\top H_{n,m}v_\ell|^2
        -c_{\alpha,\gamma}(\theta_j)
    \right|
    \overset{\P}{\longrightarrow}0.
\]
Since $H_{n,m}^\top H_{n,m}=mI$ and $\|u_j\|_2=1$,
\[
    \left|
        \frac1m\sum_{\ell\in J}
            |u_j^\top H_{n,m}v_\ell|^2
        -
        \frac1m\sum_{\ell\in J}
            |u_j^\top H_{n,m}\varphi_\ell|^2
    \right|
    \le\|P_J-P_J^0\|_2.
\]
Moreover, the uniform relative spike comparison and the fixed
supercritical gap imply
\[
    \max_{j\in J}
    \left|
        c_{\alpha,\gamma}(\theta_j)
        -c_{\alpha,\gamma}(\vartheta_j)
    \right|\longrightarrow0.
\]
Combining these bounds with
\eqref{eq:grid-proof-projectors} proves
\eqref{eq:grid-eigenvector-overlap}.
\end{proof}

\begin{lemma}\label{lem:vartheta remark}
Under \eqref{eq:scaling remark grid}, for each fixed $j\geq1$,
\[
    \frac{\kappa_j}{m}
    \longrightarrow
    \pi^2(\sigma_1a_j^2+\sigma_2b_j^2),
\]
where $(a_j,b_j)_{j\geq1}$ are ordered as in
Remark~\ref{rem:grid-comparison}.
Consequently, $\vartheta_1\asymp m$ and
\eqref{eq:grid outlier limit} holds for each fixed $j\geq2$.
\end{lemma}

\begin{proof}
By Proposition~\ref{prop:grid-spectrum}, for each fixed
$a,b\geq0$,
\[
    \frac{\kappa_{a,b}}{m}
    =\frac{4\rho_1}{m}\sin^2\!\left(\frac{\pi a}{2d}\right)
    +\frac{4\rho_2}{m}\sin^2\!\left(\frac{\pi b}{2d}\right)
    \longrightarrow
    \pi^2(\sigma_1a^2+\sigma_2b^2).
\]
Since $\kappa_{a,b}$ is strictly increasing in each coordinate,
the $j$ smallest eigenvalues are attained among the pairs
$0\leq a,b<j$. The same holds for the limiting values.
The first claim therefore follows by ordering these finitely
many quantities.

The claim for $\vartheta_1$ follows directly from its definition.
For each fixed $j\geq2$, $\kappa_j\asymp m$, so
\[
    \vartheta_j
    =\alpha\left(1+\frac{m}{2\kappa_j}\right)+o(1),
\]
which gives \eqref{eq:grid outlier limit}.
\end{proof}

\begin{proof}[Proof of Theorem~\ref{thrm:kernel-concentration}]
Fix the deme locations $x_1,\ldots,x_n$. By continuity and
strict positivity of $w$ and compactness of $\mathcal X$, there
exist constants $0<c<C<\infty$ such that
\[
    c\leq w(x,y)\leq C,
    \qquad x,y\in\mathcal X.
\]
For any $v\in\mathbb R^n$ orthogonal to $\mathbf1_n$, we have
\[
    \sum_{i<j}(v_i-v_j)^2=n\|v\|_2^2.
\]
Consequently, by \eqref{eq:kernel-migration},
\begin{align*}
    c\rho_n\|v\|_2^2
    \leq -v^\top\Omega v
    =\frac{\rho_n}{n}\sum_{i<j}w(x_i,x_j)(v_i-v_j)^2
    \leq C\rho_n\|v\|_2^2.
\end{align*}
Since $\Omega$ is symmetric and $\Omega\mathbf1_n=0$, it follows
that
\[
    -\lambda_2(\Omega)\geq c\rho_n,
    \qquad
    \|\Omega\|_2\leq C\rho_n=o(N).
\]
In particular, $P=I_n+\Omega/N$ is doubly stochastic for all
sufficiently large $N$. By Lemma~\ref{lem:migration-bound},
\[
    \tau(k)\lesssim \frac1n+\frac1{\rho_n}.
\]
Thus, by assumption,
\[
    \tau(k)\log(n)\log(np)\longrightarrow0,
\]
and Theorem~\ref{thrm:migration-concentration} gives
\eqref{eq:jot7} and \eqref{eq:jot8}.

It remains to verify \eqref{eq:Vassumption}. Since
$x\mapsto x(1-x)$ is $1$-Lipschitz on $[0,1]$, by
\eqref{eq:subG} we have
\begin{align*}
    \max_{i,j\in[n]}|\Cov(V_i(k),V_j(k))|
    &\leq \max_{i\in[n]}\Var(V_i(k)) \\
    &\leq \max_{i\in[n]}\E|\eta_i(k)|^2
    \leq \frac{\tau(k)}4
    \longrightarrow0.
\end{align*}
The result now follows from Theorems~\ref{thrm:MP-bulk},
\ref{thrm:outliers}, and~\ref{thrm:eigenvectors}.
\end{proof}

\section{Proof of Lemma \ref{lem:resolvent-quadratic-forms}} \label{appendix:res_quad_forms}

The following lemma is a slight modification of the proof of Theorem~2 in \citet{Delyon2010}.

\begin{lemma}
\label{lem:resolvent-concentration}
Suppose that $\widehat\gamma=mn/p$ is bounded.
Let $u,v\in\mathbb R^{mn-1}$ and
$w_1,w_2\in\mathbb R^{p-1}$ be $\mathcal F_{k-1}$-measurable unit vecotrs.
For every fixed $z\in\mathbb C^+$, there exists $c_z>0$ such that,
for every $\varepsilon>0$,
\begin{align}
        &\P\left(
        \left|
        u^\top R(z)v
        -
        \E[u^\top R(z)v\mid\mathcal F_{k-1}]
        \right|>\varepsilon
        \,\middle|\,\mathcal F_{k-1}
        \right)
        \leq4e^{-c_zp\varepsilon^2},
        \label{eq:left-resolvent-concentration}\\
        &\P\left(
        \left|
        w_1^\top\widetilde R(z)w_2
        -
        \E[w_1^\top\widetilde R(z)w_2\mid\mathcal F_{k-1}]
        \right|>\varepsilon
        \,\middle|\,\mathcal F_{k-1}
        \right)
        \leq4e^{-c_zp\varepsilon^2},
        \label{eq:right-resolvent-concentration}\\
        &\P\left(
        \frac1{\sqrt p}
        \left|
        u^\top R(z)\Xi w_1
        -
        \E[u^\top R(z)\Xi w_1\mid\mathcal F_{k-1}]
        \right|>\varepsilon
        \,\middle|\,\mathcal F_{k-1}
        \right)
        \leq4e^{-c_zp\varepsilon^2}.
        \label{eq:mixed-resolvent-concentration}
\end{align}
The constant depends only on $z$ and an upper bound for
$\widehat\gamma$, and is uniform over the unit vectors and the
realization of $\mathcal F_{k-1}$.
\end{lemma}

\begin{proof}
Condition on $\mathcal F_{k-1}$, so that the unit vectors are fixed
and the entries of $\Xi$ are independent, centered, and bounded by one.
Throughout the proof, constants denoted by $C_z$ may change from
line to line and depend only on $z$ and an upper bound for
$\widehat\gamma$. We suppress the argument $z$ in the resolvents.

Following the proof of Theorem~2 of
\citet{Delyon2010}, we bound the sum of squared changes
obtained by replacing individual entries.
Let $\Xi'$ be an independent copy of $\Xi$ under the conditional law,
and let $\Xi^{(a,\ell)}$ be obtained by replacing only entry
$(a,\ell)$ of $\Xi$ by the corresponding entry of $\Xi'$.
Write $Q^{(a,\ell)} \coloneqq p^{-1}\Xi^{(a,\ell)}
(\Xi^{(a,\ell)})^\top$ and
$R^{(a,\ell)}   \coloneqq  (Q^{(a,\ell)}-zI_{mn})^{-1}$.

We first consider $f(\Xi) \coloneqq u^\top Rv$.
If $h$ denotes the change in entry $(a,\ell)$, then $|h|\leq2$ and
\begin{align}
        Q^{(a,\ell)}-Q
        =
        \frac hp\left(
        e_a(\xi^{(\ell)})^\top+\xi^{(\ell)}e_a^\top
        \right)
        +
        \frac{h^2}{p}e_ae_a^\top.
        \label{eq:entry-replacement-covariance}
\end{align}
Since $\|\xi^{(\ell)}\|\leq\sqrt{mn}$ and
$\widehat\gamma$ is bounded,
\[
        \|Q^{(a,\ell)}-Q\|_2\leq Cp^{-1/2}.
\]
The resolvent identity and the deterministic bound
$\|R\|_2,\|R^{(a,\ell)}\|_2\leq(\operatorname{Im}z)^{-1}$
therefore give
\begin{align}
        R^{(a,\ell)}-R
        &=-R(Q^{(a,\ell)}-Q)R^{(a,\ell)},
        &
        \|R^{(a,\ell)}-R\|_2
        &\leq C_zp^{-1/2}.
        \label{eq:entry-replacement-resolvent}
\end{align}
In particular,
\begin{align*}
        f(\Xi^{(a,\ell)})-f(\Xi)
        ={}&
        -\frac hp(Ru)_a
        (\xi^{(\ell)})^\top R^{(a,\ell)}v\\
        &-\frac hp
        \bigl((\xi^{(\ell)})^\top Ru\bigr)
        (R^{(a,\ell)}v)_a
        -\frac{h^2}{p}(Ru)_a(R^{(a,\ell)}v)_a.
\end{align*}
Using (\ref{eq:entry-replacement-resolvent}),
\[
        \left|
        (\xi^{(\ell)})^\top R^{(a,\ell)}v
        \right|
        \leq
        \left|(\xi^{(\ell)})^\top Rv\right|+C_z,
        \qquad
        |(R^{(a,\ell)}v)_a|
        \leq |(Rv)_a|+C_zp^{-1/2}.
\]
Consequently,
\begin{align}
        |f(\Xi^{(a,\ell)})-f(\Xi)|
        \leq\frac{C_z}{p}\Big[
        &|(Ru)_a|
        \left(1+\left|(\xi^{(\ell)})^\top Rv\right|\right)
        \nonumber\\
        &+
        \left|(\xi^{(\ell)})^\top Ru\right|
        \left(|(Rv)_a|+p^{-1/2}\right)
        \Big].
        \label{eq:entry-replacement-bound}
\end{align}

The spectral theorem gives
\begin{align}
        \|\Xi^\top Rv\|^2
        =
        p\,v^*R^*QRv
        \leq
        p\sup_{x\geq0}\frac{x}{|x-z|^2}
        \leq C_zp,
        \label{eq:resolvent-linear-norm}
\end{align}
and the same bound holds with $v$ replaced by $u$.
Squaring (\ref{eq:entry-replacement-bound}) and summing yields
\begin{align}
        &\sum_{a=1}^{mn}\sum_{\ell=1}^p
        |f(\Xi^{(a,\ell)})-f(\Xi)|^2
        \nonumber\\
        &\qquad\leq
        \frac{C_z}{p^2}\left[
        \|Ru\|^2\left(p+\|\Xi^\top Rv\|^2\right)
        +
        \|\Xi^\top Ru\|^2
        \left(\|Rv\|^2+\frac{mn}{p}\right)
        \right]
        \leq\frac{C_z}{p}.
        \label{eq:resolvent-squared-differences}
\end{align}
This bound holds uniformly over $\Xi$ and all the entry replacements.

The same argument, applied to $\Xi^\top$ with the normalization
$p^{-1}$ unchanged, proves
(\ref{eq:resolvent-squared-differences}) for
$f(\Xi)=w_1^\top\widetilde Rw_2$.
Both matrix dimensions are $O(p)$, so the constant remains uniform.

For the mixed expression, take
$f(\Xi)=p^{-1/2}u^\top R\Xi w_1$.
The resolvent identity gives
\begin{align*}
        f(\Xi^{(a,\ell)})-f(\Xi)
        ={}&
        \frac h{\sqrt p}(Ru)_a(w_1)_\ell\\
        &-
        \frac1{\sqrt p}
        u^\top R(Q^{(a,\ell)}-Q)
        R^{(a,\ell)}\Xi^{(a,\ell)}w_1.
\end{align*}
The spectral theorem and
(\ref{eq:entry-replacement-resolvent}) imply
\[
        \frac1{\sqrt p}\|R\Xi\|_2\leq C_z,
        \qquad
        \frac1p\|\Xi^\top R\Xi\|_2\leq C_z,
        \qquad
        \frac1{\sqrt p}
        \|R^{(a,\ell)}\Xi^{(a,\ell)}-R\Xi\|_2
        \leq C_zp^{-1/2}.
\]
Substituting (\ref{eq:entry-replacement-covariance}) into the
mixed increment and estimating as in
(\ref{eq:entry-replacement-bound}), we obtain
\begin{align*}
        &\sum_{a=1}^{mn}\sum_{\ell=1}^p
        |f(\Xi^{(a,\ell)})-f(\Xi)|^2\\
        &\qquad\leq
        \frac{C_z}{p}\|Ru\|^2
        +
        \frac{C_z}{p^2}\Bigg[
        \|Ru\|^2
        \left(p+\frac1p\|\Xi^\top R\Xi w_1\|^2\right)\\
        &\hspace{4cm}+
        \|\Xi^\top Ru\|^2
        \left(
        \frac1p\|R\Xi w_1\|^2+\frac{mn}{p}
        \right)
        \Bigg]
        \leq\frac{C_z}{p}.
\end{align*}
Thus (\ref{eq:resolvent-squared-differences}) holds for each of
the three scalar expressions.

Apply Theorem~1 of \citet{Delyon2010}, in the form
of his inequality~(9), to $\lambda\operatorname{Re}f$ and
$\lambda\operatorname{Im}f$. The squared-difference bound gives
\[
        \E\left[
        \exp\left(
        \lambda\operatorname{Re}
        \bigl(f-\E[f\mid\mathcal F_{k-1}]\bigr)
        \right)
        \,\middle|\,\mathcal F_{k-1}
        \right]
        \leq
        \exp\left(\frac{C_z\lambda^2}{p}\right),
        \qquad\lambda\in\mathbb R,
\]
and likewise for the imaginary part.
Exponential Markov's inequality, applied to both signs of the
real and imaginary parts, proves
(\ref{eq:left-resolvent-concentration})--(\ref{eq:mixed-resolvent-concentration}).
\end{proof}

\begin{lemma}
\label{lem:mean-resolvent}
Under the assumptions of Theorem~\ref{thrm:outliers}, let
$u,v\in\mathbb S^{mn-1}$ and
$w_1,w_2\in\mathbb S^{p-1}$ be $\mathcal F_{k-1}$-measurable.
Then, for every fixed $z\in\mathbb C^+$,
\begin{align}
        &\E[u^\top R(z)v\mid\mathcal F_{k-1}]
        -
        m_{\alpha,\widehat\gamma}(z)u^\top v
        \xrightarrow{\mathbb P}0,
        \label{eq:left-mean-resolvent}\\
        &\E[w_1^\top\widetilde R(z)w_2\mid\mathcal F_{k-1}]
        -
        \widetilde m_{\alpha,\widehat\gamma}(z)
        w_1^\top w_2
        \xrightarrow{\mathbb P}0,
        \label{eq:right-mean-resolvent}\\
        &\frac1{\sqrt p}
        \E[u^\top R(z)\Xi w_1\mid\mathcal F_{k-1}]
        \xrightarrow{\mathbb P}0.
        \label{eq:mixed-mean-resolvent}
\end{align}
\end{lemma}

\begin{proof}
We adapt the conditional-mean resolvent argument in the proof of
Proposition~3.8 of \cite{hachem2013bilinear}.
Write $\E_0[\cdot]=\E[\cdot\mid\mathcal F_{k-1}]$ and
$M(z)=\E_0[R(z)]$.
We first regard the conditional frequency profiles as deterministic
and prove convergence along every sequence for which $\Delta_V\to0$.
The conclusions for random profiles will then follow by a subsequence
argument.

Fix $z\in\mathbb C^+$ and suppress its argument in the resolvents.
The identity $QR=I_{mn}+zR$ and the
Sherman--Morrison formula give
\begin{align}
        I_{mn}+zM
        =
        \frac1p\sum_{\ell=1}^p
        \E_0\left[
        \beta_\ell\xi^{(\ell)}(\xi^{(\ell)})^\top
        R^{(\ell)}
        \right],
        \label{eq:mean-resolvent-identity}
\end{align}
where
\[
        R^{(\ell)}
        =
        \left(
        Q-\frac1p\xi^{(\ell)}(\xi^{(\ell)})^\top
        -zI_{mn}
        \right)^{-1},
        \qquad
        \beta_\ell
        =
        \left(
        1+\frac1p(\xi^{(\ell)})^\top
        R^{(\ell)}\xi^{(\ell)}
        \right)^{-1}.
\]
We will replace the quadratic form in $\beta_\ell$ by its
conditional-mean approximation.

For $\ell\in[p]$, define
\[
        D_\ell
        \coloneqq
        \frac1p\E_0\left[
        \xi^{(\ell)}(\xi^{(\ell)})^\top
        \right]
        =
        \frac1p\bigoplus_{i\in[n]}
        V_i^{(\ell)}(k)I_m.
\]
Since $0\leq V_i^{(\ell)}(k)\leq1/4$,
\[
        \|D_\ell\|_2\leq\frac1{4p},
        \qquad
        \mathrm{tr}(D_\ell)\leq\frac{\widehat\gamma}{4},
        \qquad
        \left\|\sum_{\ell=1}^pD_\ell\right\|_2\leq\frac14.
\]
Conditional on the remaining columns, $R^{(\ell)}$ is independent
of $\xi^{(\ell)}$. The quadratic-form variance bound therefore gives
\[
        \E_0\left|
        \frac1p(\xi^{(\ell)})^\top R^{(\ell)}\xi^{(\ell)}
        -
        \mathrm{tr}(D_\ell R^{(\ell)})
        \right|^2
        \leq
        \frac{C}{p^2}\E_0\|R^{(\ell)}\|_F^2
        \leq\frac{C_z}{p}.
\]
Also, Lemma~\ref{lem:resolvent-concentration}, applied to the
diagonal entries of $R$, and
$\mathrm{tr}(D_\ell)\leq\widehat\gamma/4$ imply
\[
        \E_0\left|
        \mathrm{tr}\bigl(D_\ell(R-M)\bigr)
        \right|^2
        \leq\frac{C_z}{p}.
\]
Finally, $R-R^{(\ell)}$ has rank at most one and norm at most
$2/\operatorname{Im}z$, so
\[
        \left|
        \mathrm{tr}\bigl(D_\ell(R-R^{(\ell)})\bigr)
        \right|
        \leq\frac{C_z}{p}.
\]
Combining these three estimates,
\begin{align}
        \E_0\left|
        \frac1p(\xi^{(\ell)})^\top R^{(\ell)}\xi^{(\ell)}
        -
        \mathrm{tr}(D_\ell M)
        \right|^2
        \leq\frac{C_z}{p}.
        \label{eq:mean-resolvent-quadratic-form}
\end{align}

The usual Stieltjes-transform denominator bounds give
\[
        |\beta_\ell|,
        \quad
        \left|
        \frac1{1+\mathrm{tr}(D_\ell M)}
        \right|
        \leq\frac{|z|}{\operatorname{Im}z}.
\]
Indeed, both follow from the spectral theorem and
$\operatorname{Im}(zR)\succeq0$.
Taking the difference of the reciprocals in
(\ref{eq:mean-resolvent-quadratic-form}) consequently yields
\begin{align}
        \E_0\left|
        \beta_\ell
        -
        \frac1{1+\mathrm{tr}(D_\ell M)}
        \right|^2
        \leq\frac{C_z}{p}.
        \label{eq:mean-resolvent-denominator}
\end{align}

For conditional unit vectors $u,v$, the fourth-moment bounds for
linear forms give
\[
        \E_0\left[
        |u^\top\xi^{(\ell)}|^2
        |(\xi^{(\ell)})^\top R^{(\ell)}v|^2
        \right]\leq C_z.
\]
Thus, testing against unit vectors and applying Cauchy--Schwarz
with (\ref{eq:mean-resolvent-denominator}), we obtain
\begin{align}
        \left\|
        \frac1p\E_0\left[
        \beta_\ell\xi^{(\ell)}(\xi^{(\ell)})^\top R^{(\ell)}
        \right]
        -
        \frac{D_\ell\E_0[R^{(\ell)}]}
        {1+\mathrm{tr}(D_\ell M)}
        \right\|_2
        \leq\frac{C_z}{p^{3/2}}.
        \label{eq:mean-resolvent-summand}
\end{align}
Here we used
$\E_0[\xi^{(\ell)}(\xi^{(\ell)})^\top R^{(\ell)}]
=pD_\ell\E_0[R^{(\ell)}]$.

Similarly, Sherman--Morrison and the conditional second moments
of linear forms give
\[
        \|\E_0[R^{(\ell)}]-M\|_2\leq\frac{C_z}{p}.
\]
Substituting into (\ref{eq:mean-resolvent-identity}) and summing
(\ref{eq:mean-resolvent-summand}) over $\ell$ therefore gives
\begin{align}
        \left\|
        I_{mn}+zM
        -
        \sum_{\ell=1}^p
        \frac{D_\ell M}
        {1+\mathrm{tr}(D_\ell M)}
        \right\|_2
        \leq\frac{C_z}{\sqrt p}.
        \label{eq:mean-resolvent-equation}
\end{align}

We next identify the scalar approximation.
Assumption (\ref{cond:Delta_V}) gives
\begin{align}
        \left\|
        \sum_{\ell=1}^pD_\ell-\alpha I_{mn}
        \right\|_2
        &\leq\Delta_V,
        &
        \max_{\ell\in[p]}
        \left|
        \mathrm{tr}(D_\ell)-\widehat\gamma\alpha
        \right|
        &\leq\widehat\gamma\Delta_V.
        \label{eq:mean-resolvent-profile}
\end{align}
The Marchenko--Pastur transform satisfies
\[
        \frac1{m_{\alpha,\widehat\gamma}(z)}
        =
        -z+
        \frac{\alpha}
        {1+\widehat\gamma\alpha
        m_{\alpha,\widehat\gamma}(z)}.
\]
For sufficiently large $\operatorname{Im}z$, all denominators in
this equation and (\ref{eq:mean-resolvent-equation}) have absolute
value at least $1/2$, since
\[
        \|M(z)\|_2,\ 
        |m_{\alpha,\widehat\gamma}(z)|
        \leq\frac1{\operatorname{Im}z}.
\]
Using (\ref{eq:mean-resolvent-profile}), it follows that
\begin{align*}
        &\left\|
        \sum_{\ell=1}^p
        \frac{D_\ell}{1+\mathrm{tr}(D_\ell M)}
        -
        \frac{\alpha I_{mn}}
        {1+\widehat\gamma\alpha
        m_{\alpha,\widehat\gamma}(z)}
        \right\|_2\\
        &\qquad\leq
        C\left\|
        M-m_{\alpha,\widehat\gamma}(z)I_{mn}
        \right\|_2+C\Delta_V,
\end{align*}
where $C$ depends only on an upper bound for $\widehat\gamma$.

The diagonal matrix
\[
        -zI_{mn}
        +
        \sum_{\ell=1}^p
        \frac{D_\ell}{1+\mathrm{tr}(D_\ell M)}
\]
has imaginary part at most $-(\operatorname{Im}z)I_{mn}$,
so its inverse has norm at most $(\operatorname{Im}z)^{-1}$.
Subtracting the scalar equation from
(\ref{eq:mean-resolvent-equation}) consequently gives
\begin{align*}
        &\left\|
        M-m_{\alpha,\widehat\gamma}(z)I_{mn}
        \right\|_2\\
        &\qquad\leq
        \frac{C}{(\operatorname{Im}z)^2}
        \left\|
        M-m_{\alpha,\widehat\gamma}(z)I_{mn}
        \right\|_2
        +
        C_z\bigl(\Delta_V+p^{-1/2}\bigr).
\end{align*}
For sufficiently large $\operatorname{Im}z$, the first term can
be absorbed into the left-hand side. Hence
\begin{align}
        \left\|
        M(z)-m_{\alpha,\widehat\gamma}(z)I_{mn}
        \right\|_2
        \longrightarrow0.
        \label{eq:mean-resolvent-large-imaginary}
\end{align}

We extend this convergence to every fixed $z\in\mathbb C^+$ by
the normal-family argument used in the proof of Theorem~2.5 of
{hachem2007deterministic}.
For arbitrary sequences of unit vectors $u,v$, the functions
\[
        z\longmapsto
        u^\top\left(
        M(z)-m_{\alpha,\widehat\gamma}(z)I_{mn}
        \right)v
\]
are analytic and locally uniformly bounded by
$2/\operatorname{Im}z$.
They converge to zero on an open set by
(\ref{eq:mean-resolvent-large-imaginary}), and hence throughout
$\mathbb C^+$ by Vitali's theorem.
Because the vectors may vary along the sequence, this also gives
operator-norm convergence at every fixed $z$: otherwise, choosing
unit vectors witnessing a nonvanishing norm at that $z$ would
contradict the preceding conclusion.

For the companion resolvent, repeat the argument with the rows
of $\Xi$, retaining the normalization $p^{-1}$.
The sum of their conditional covariance matrices is
$\widehat\gamma\alpha I_p+O(\Delta_V)$ in operator norm,
while each has trace $\alpha+O(\Delta_V)$.
The corresponding scalar equation is therefore
\[
        \frac1{\widetilde m_{\alpha,\widehat\gamma}(z)}
        =
        -z+
        \frac{\widehat\gamma\alpha}
        {1+\alpha
        \widetilde m_{\alpha,\widehat\gamma}(z)}.
\]
The same proof gives
\[
        \left\|
        \E_0[\widetilde R(z)]
        -
        \widetilde m_{\alpha,\widehat\gamma}(z)I_p
        \right\|_2
        \longrightarrow0.
\]

Finally, Sherman--Morrison gives
$R\xi^{(\ell)}=\beta_\ell R^{(\ell)}\xi^{(\ell)}$.
Since $\E_0[R^{(\ell)}\xi^{(\ell)}]=0$,
\begin{align*}
        \frac1{\sqrt p}\E_0[R\xi^{(\ell)}]
        =
        \frac1{\sqrt p}\E_0\left[
        \left(
        \beta_\ell-
        \frac1{1+\mathrm{tr}(D_\ell M)}
        \right)R^{(\ell)}\xi^{(\ell)}
        \right].
\end{align*}
Testing against a unit vector, applying Cauchy--Schwarz, and using
(\ref{eq:mean-resolvent-denominator}) and the second-moment bound
for linear forms yields
\[
        \left\|
        \frac1{\sqrt p}\E_0[R\xi^{(\ell)}]
        \right\|
        \leq\frac{C_z}{p}.
\]
Summing the squared column norms, we obtain
\[
        \frac1{\sqrt p}\|\E_0[R\Xi]\|_2
        \leq
        \frac1{\sqrt p}\|\E_0[R\Xi]\|_F
        \leq\frac{C_z}{\sqrt p}
        \longrightarrow0.
\]

We have proved the three operator-norm conclusions for every
deterministic sequence of conditional profiles with $\Delta_V\to0$.
Since $\Delta_V\xrightarrow{\mathbb P}0$, every subsequence has
a further subsequence along which $\Delta_V\to0$ almost surely.
Applying the preceding argument along that subsequence proves
the operator-norm conclusions in probability.
Multiplication by the conditional unit vectors gives
(\ref{eq:left-mean-resolvent})--(\ref{eq:mixed-mean-resolvent}).
\end{proof}

\begin{proof}[Proof of Lemma \ref{lem:resolvent-quadratic-forms}]
Write $\E_0[\cdot]=\E[\cdot\mid\mathcal F_{k-1}]$.
We first combine Lemmas~\ref{lem:resolvent-concentration} and
\ref{lem:mean-resolvent} for a fixed $z\in\mathbb C^+$.

Let $\mathcal N$ be a $1/4$-net of $\mathbb S^{q-1}$ with
$|\mathcal N|\leq9^q$.
Conditional on $\mathcal F_{k-1}$, the matrices $U,W$ are fixed.
Applying Lemma~\ref{lem:resolvent-concentration} with
$u=Ua$ and $v=Ub$, for $a,b\in\mathcal N$, and using the
bilinear net bound for the real and imaginary parts, gives
\begin{align}
        &\P\left(
        \left\|
        U^\top\bigl(R(z)-\E_0[R(z)]\bigr)U
        \right\|_2>\delta
        \,\middle|\,\mathcal F_{k-1}
        \right)
        \nonumber\\
        &\qquad\leq
        4\cdot9^{2q}e^{-c_zp\delta^2},
        \qquad \delta>0,
        \label{eq:compressed-resolvent-concentration}
\end{align}
after adjusting $c_z$.
The same bound holds for the centered companion and mixed
expressions, using $Wa,Wb$ and $Ua,Wb$, respectively.
For every fixed $\delta>0$, the right-hand side tends to zero because
\[
        \frac qp
        \leq
        \frac{n}{p}
        =
        \frac{\widehat\gamma}{m}
        \longrightarrow0.
\]

For the conditional means, no net is needed.
Each conditional-mean error matrix is
$\mathcal F_{k-1}$-measurable, so
Lemma~\ref{lem:mean-resolvent} may be applied to unit vectors
maximizing the bilinear forms of its real and imaginary parts.
Since $\|B\|_2\leq\|\operatorname{Re}B\|_2+
\|\operatorname{Im}B\|_2$ for a complex matrix $B$, the lemma gives
\begin{align*}
        &\left\|
        \E_0[R(z)]
        -
        m_{\alpha,\widehat\gamma}(z)I_{mn}
        \right\|_2
        +
        \left\|
        \E_0[\widetilde R(z)]
        -
        \widetilde m_{\alpha,\widehat\gamma}(z)I_p
        \right\|_2\\
        &\qquad+
        \frac1{\sqrt p}
        \left\|\E_0[R(z)\Xi]\right\|_2
        \xrightarrow{\mathbb P}0.
\end{align*}
Multiplication by $U,W$ does not increase these norms.
Combining this observation with
(\ref{eq:compressed-resolvent-concentration}) and the triangle
inequality yields, for every fixed $z\in\mathbb C^+$,
\begin{align}
        &\left\|
        U^\top R(z)U
        -
        m_{\alpha,\widehat\gamma}(z)I_q
        \right\|_2
        +
        \left\|
        W^\top\widetilde R(z)W
        -
        \widetilde m_{\alpha,\widehat\gamma}(z)I_q
        \right\|_2
        \nonumber\\
        &\qquad+
        \frac1{\sqrt p}
        \left\|U^\top R(z)\Xi W\right\|_2
        \xrightarrow{\mathbb P}0.
        \label{eq:compressed-resolvents-fixed-z}
\end{align}

We next extend the convergence to bounded real intervals above
the bulk. Fix $\varepsilon>0$ as in the statement, and set
\[
        B\coloneqq
        \alpha(1+\sqrt\gamma)^2+\frac{\varepsilon}{4},
        \qquad
        K\coloneqq
        \left[
        \alpha(1+\sqrt\gamma)^2+\frac{\varepsilon}{2},
        M
        \right],
\]
where $M$ is sufficiently large and fixed.
Since $\widehat\gamma\to\gamma$, for all sufficiently large
parameters,
\[
        \left[
        \alpha(1+\sqrt{\widehat\gamma})^2+\varepsilon,
        M
        \right]\subset K,
\]
and both scalar reference measures are supported on $[0,B]$.
Moreover, Lemma~\ref{lem:no-noise-outliers} gives
$\P(\|Q\|_2\leq B)\to1$.
On this event, $\|\widetilde Q\|_2=\|Q\|_2\leq B$ and
$\|\Xi/\sqrt p\|_2\leq\sqrt B$.

For $x,y\in K$ and $\eta>0$, the resolvent identity gives
\[
        \|R(x)-R(y+i\eta)\|_2
        \leq
        \frac{|x-y|+\eta}{(\inf K-B)^2}.
\]
The same bound holds for $\widetilde R$ and for the differences
of the corresponding scalar transforms. Also,
\[
        \frac1{\sqrt p}
        \left\|
        \bigl(R(x)-R(y+i\eta)\bigr)\Xi
        \right\|_2
        \leq
        \frac{\sqrt B\,(|x-y|+\eta)}{(\inf K-B)^2}.
\]
Thus, for any prescribed error tolerance, choose $\eta>0$ and
a finite mesh of $K$ sufficiently small.
Applying (\ref{eq:compressed-resolvents-fixed-z}) at the finitely
many points $y+i\eta$ proves uniform convergence of all three
expressions on $K$.
The factor $1+z$ is bounded by $1+M$ there, so the weighted
conclusions also hold uniformly on $K$.

It remains to control unbounded $z$.
On $\{\|Q\|_2\leq B\}$, for real $z>B$,
\[
        R(z)+\frac1zI_{mn}
        =
        \frac1zQR(z),
        \qquad
        \left\|
        R(z)+\frac1zI_{mn}
        \right\|_2
        \leq
        \frac{B}{z(z-B)}.
\]
The same bound holds for $\widetilde R(z)+z^{-1}I_p$ and for
$m_{\alpha,\widehat\gamma}(z)+z^{-1}$ and
$\widetilde m_{\alpha,\widehat\gamma}(z)+z^{-1}$.
Consequently, for $M>2B+1$,
\begin{align*}
        &\sup_{z\geq M}(1+z)
        \left\|
        U^\top R(z)U
        -
        m_{\alpha,\widehat\gamma}(z)I_q
        \right\|_2
        \leq\frac{C_B}{M},\\
        &\sup_{z\geq M}(1+z)
        \left\|
        W^\top\widetilde R(z)W
        -
        \widetilde m_{\alpha,\widehat\gamma}(z)I_q
        \right\|_2
        \leq\frac{C_B}{M}.
\end{align*}

For the mixed term, conditional Hoeffding's inequality and the
same bilinear net argument give
\[
        \P\left(
        \frac1{\sqrt p}\|U^\top\Xi W\|_2>\delta
        \,\middle|\,\mathcal F_{k-1}
        \right)
        \leq
        2\cdot9^{2q}e^{-cp\delta^2}
        \longrightarrow0,
        \qquad \delta>0.
\]
Indeed, for unit vectors $a,b\in\mathbb R^q$, the coefficients
of the independent entries in
$p^{-1/2}(Ua)^\top\Xi(Wb)$ have squared sum $1/p$.
Using $zR(z)\Xi=QR(z)\Xi-\Xi$, we therefore obtain, on
$\{\|Q\|_2\leq B\}$,
\begin{align*}
        &\sup_{z\geq M}
        \frac{1+z}{\sqrt p}
        \|U^\top R(z)\Xi W\|_2\\
        &\qquad\leq
        \left(1+\frac1M\right)
        \left[
        \frac1{\sqrt p}\|U^\top\Xi W\|_2
        +
        \frac{B^{3/2}}{M-B}
        \right]
        =
        o_{\mathbb P}(1)+O_B(M^{-1}).
\end{align*}

Combining the bounded-interval convergence with these tail
estimates, first taking the asymptotic limit and then letting
$M\to\infty$, proves all three conclusions.
\end{proof}

\end{document}

%% file: wf_sampling.tex
\begin{figure}[tbp]
\centering
\definecolor{WFink}{HTML}{343A43}
\definecolor{WFancestry}{HTML}{ADB4BE}
\definecolor{WFmigration}{HTML}{277F95}
\definecolor{WFallele}{HTML}{E8746D}
\definecolor{WFpanel}{HTML}{F5F6F8}
\scalebox{1.22}{%
\begin{tikzpicture}[
    x=3.9mm, y=6.8mm, font=\scriptsize, text=WFink,
    individual/.style={circle, draw=WFink, fill=white, line width=.45pt,
        minimum size=1.55mm, inner sep=0pt},
    ancestry/.style={draw=WFancestry, line width=.42pt},
    migration/.style={draw=WFmigration, line width=.72pt}
]
    \foreach \deme in {1,2,3} {
        \pgfmathsetmacro{\offset}{6.5*(\deme-1)}
        \fill[WFpanel, rounded corners=1.3mm]
            ({\offset-.55},.30) rectangle ({\offset+4.55},-4.30);
        \node at ({\offset+2},.62) {Deme \deme};
        \foreach \slot in {1,...,5} {
            \pgfmathtruncatemacro{\id}{5*(\deme-1)+\slot}
            \foreach \gen in {0,...,4} {
                \coordinate (v-\gen-\id) at ({\offset+\slot-1},-\gen);
            }
        }
    }
    \node[rotate=90] at (-2.7,-2) {Generation};
    \foreach \gen in {0,...,4} {
        \node at (-1.25,-\gen) {$\gen$};
    }

    \foreach \layer in {0,1} {
        \foreach \gen in {1,...,4} {
            \ifcase\gen\relax
            \or \def\parents{5,1,3,5,4,6,8,8,9,11,11,12,14,13,15}
            \or \def\parents{1,3,8,4,1,10,7,9,8,10,11,13,13,15,13}
            \or \def\parents{2,2,3,2,5,7,5,8,10,9,15,11,13,14,14}
            \or \def\parents{1,5,4,4,2,7,6,14,9,10,10,12,11,15,11}
            \fi
            \pgfmathtruncatemacro{\previous}{\gen-1}
            \foreach \parent [count=\child] in \parents {
                \pgfmathtruncatemacro{\parentdeme}{int((\parent-1)/5)}
                \pgfmathtruncatemacro{\childdeme}{int((\child-1)/5)}
                \ifnum\parentdeme=\childdeme
                    \ifnum\layer=0
                        \draw[ancestry] (v-\previous-\parent) -- (v-\gen-\child);
                    \fi
                \else
                    \ifnum\layer=1
                        \draw[migration] (v-\previous-\parent) -- (v-\gen-\child);
                    \fi
                \fi
            }
        }
    }

    \foreach \gen in {0,...,4} {
        \foreach \id in {1,...,15} {
            \node[individual] at (v-\gen-\id) {};
        }
    }
    \foreach \gen/\id in {1/13,2/2,2/12,2/13,2/15,3/1,3/2,3/4,3/10,3/11,3/13,
                          4/1,4/3,4/5,4/10,4/11,4/12,4/13,4/15} {
        \node[individual, fill=WFallele] at (v-\gen-\id) {};
    }

\end{tikzpicture}%
}
\caption{A spatial Wright--Fisher model with three demes over five generations. White and red circles denote allelic states $0$ and $1$, respectively. Each line joins
an offspring to its parent. Teal lines indicate migrations across demes, and a
change in color between the two endpoints of a line indicates a mutation. In generation~4, we sample $m\leq N =5$ individuals uniformly without
replacement from each deme. After mean centering, the vector of sampled
states forms one column of the genotype matrix $\mathbb X$.}
\label{fig:wf-sampling}
\end{figure}